\documentclass[11pt,a4paper]{article}
\usepackage[margin=1in]{geometry}
\usepackage{amsmath,amssymb,amsthm,mathtools}
\usepackage{booktabs}
\usepackage{placeins}
\usepackage[hidelinks]{hyperref}
\newtheorem{Theorem}{Theorem}[section]
\newtheorem{proposition}[Theorem]{Proposition}
\newtheorem{corollary}[Theorem]{Corollary}
\newtheorem{Lemma}{Lemma}[subsection]
\newcommand{\E}{\mathbb E}
\newcommand{\Cov}{\operatorname{Cov}}
\newcommand{\Var}{\operatorname{Var}}
\newcommand{\R}{\mathbb R}
\newcommand{\Prob}{\mathbb P}
\newcommand{\dd}{\mathrm d}
\numberwithin{equation}{section}

\title{Large-gap asymptotics for $\beta$-ensembles}
\author{Junwen Liu\footnotemark[1], \quad Lun Zhang\footnotemark[2]}
\date{\today}
\begin{document}
\maketitle
{\renewcommand{\thefootnote}{\fnsymbol{footnote}}%
\footnotetext[1]{Department of Mathematics, The University of Hong Kong, Pokfulam Road, Hong Kong. E-mail: jwliu26@hku.hk}%
\footnotetext[2]{School of Mathematical Sciences, Center for Applied Mathematics and Shanghai Key Laboratory for Contemporary Applied Mathematics, Fudan University, Shanghai 200433, P. R. China. E-mail: lunzhang\symbol{'100}fudan.edu.cn}}

\begin{abstract}
For fixed $\beta>0$, we study the three universal local limits of
one-dimensional $\beta$-ensembles: the $\operatorname{Airy}_\beta$ point process near
the soft edge, the $\operatorname{Bessel}_\beta$ point process depending on a parameter $\alpha>-1$ near the hard edge, and the
$\operatorname{Sine}_\beta$ point process in the bulk. We derive explicit asymptotics for the probability of finding a fixed number $k\ge0$ of
particles in $(-a,\infty)$ at the soft edge, in $(0,s]$ at the hard edge, and
in $(0,L)$ in the bulk as $a$, $s$, and $L$ tend to infinity, respectively. For $k=0$,
we confirm the predictions of Borot, Eynard, Majumdar, and
Nadal~\cite{BEMN} for the subleading exponential factor, power-law factor, and
multiplicative constant in the Tracy--Widom $\beta$ left tail, as well as
Forrester's predictions for the hard-edge constant~\cite{ForresterHard} and
the bulk constant~\cite{ForresterBulk}. Conditional on the interval containing
$k\ge1$ particles, the joint law of their rescaled positions converges in total
variation to a $k$-particle Gaussian $\beta$-ensemble at the soft edge and in
the bulk, and to a $k$-particle Laguerre $\beta$-ensemble with weight exponent
$\alpha$ at the hard edge. Conditional on finding $k\ge0$ particles in the
interval, the rescaled distance to the nearest exterior particle below $-a$
at the soft edge or above $s$ at the hard edge converges in distribution
to the exponential law of the smallest particle in the $\alpha=0$ hard-edge
limit. Under the same conditioning in the bulk, the rescaled distances from
the two endpoints of $(0,L)$ to the nearest exterior particles converge
jointly to two independent random variables with this law.
\end{abstract}

\section{Introduction}

A $\beta$-ensemble on the real line consists of $N$ particles
$(\lambda_1,\lambda_2,\ldots,\lambda_N)\in \mathbb{R}^N$ with joint density proportional to
\begin{equation}\label{def:betaensemble}
    \prod_{1\le i<j\le N}|\lambda_i-\lambda_j|^\beta \prod_{i=1}^N w_{\beta}(\lambda_i), \qquad \beta>0,
\end{equation}
for a nonnegative weight function $w_{\beta}$ on $\mathbb{R}$. For $\beta=1,2,4$,
the particles are distributed as the eigenvalues of random matrices from
the orthogonal, unitary, and symplectic ensembles, respectively.
For general $\beta>0$, the density in \eqref{def:betaensemble} describes
a one-dimensional Coulomb gas at inverse temperature $\beta$~\cite{ForresterBook}.
See also~\cite{DE} for random matrix realizations with specific weights.

A fundamental issue in the study of $\beta$-ensembles is to establish the limiting distribution of the particles as $N\to \infty$ in different regimes. While the limiting mean distribution is characterized by the unique minimizer of logarithmic energy with an external field related to $w_{\beta}$, the local statistics exhibit universal behaviors that are of great interest. Generically, one encounters the $\operatorname{Airy}_\beta$ process near the soft edge, the $\operatorname{Bessel}_\beta$ process that depends on a parameter near the hard edge, and the $\operatorname{Sine}_\beta$ process in the bulk. Here, the soft edge refers to the neighbourhood of the largest or smallest eigenvalue, where the spectral density exhibits a square root profile, and the hard edge is the neighbourhood of the smallest eigenvalue with all eigenvalues non-negative, where the spectral density exhibits an inverse square root singularity profile.
Eigenvalue repulsion in these limiting processes is reflected in the rapid decay of the probability that a large interval contains no points. The study of the associated large-gap asymptotics goes back to Dyson's electrostatic analysis of bulk spacings~\cite{DysonSpacing} and the works of Tracy and Widom \cite{TracyWidomCounts,TracyWidomAiry,TracyWidomBessel} for $\beta=2$. For $\beta=1,2,4$, the ensemble \eqref{def:betaensemble} is `solvable' in the sense that all finite-dimensional correlation functions admit an explicit representation in terms of orthogonal polynomials. The determinantal and Pfaffian structures of these ensembles have been used to establish the asymptotics up to and including the constant term for $\beta=1,2,4$ in the bulk and at the soft edge, and for $\beta=2$ at the hard edge.
For general $\beta>0$, these determinantal and Pfaffian arguments no
longer apply. Stochastic operator and diffusion methods give the leading
logarithmic asymptotics at the soft edge, while at the hard edge and in
the bulk they leave the multiplicative constants undetermined.
Explicit formulas for these constants and for the
subleading terms at the soft edge were conjectured
in~\cite{BEMN,ForresterHard,ForresterBulk}, but apart from special parameter
values they have remained open. In what follows, we give a brief review of the relevant progresses for each limiting process. 

The Gaussian and Laguerre $\beta$-ensembles have weights
$e^{-\beta x^2/4}$ on $\R$ and $x^\alpha e^{-\beta x/2}$ on $(0,\infty)$,
respectively, with $\alpha>-1$ fixed. Edelman and Sutton~\cite{ES} used
finite difference approximations to explain heuristically why the
stochastic Airy operator arises at the soft edge of both ensembles.
Ram\'irez, Rider, and Vir\'ag~\cite{RRV} proved that the rescaled largest
eigenvalues converge to the $\operatorname{Airy}_\beta$ point process,
given by the negatives of the eigenvalues of this operator.
Soft-edge universality was subsequently extended to broader classes of
one-cut potentials~\cite{BFG,BEYEdge,KRV}.
For $s\in\R$, the Tracy--Widom $\beta$ distribution function $F_\beta(s)$ is
the probability that the largest $\operatorname{Airy}_\beta$ point is at most
$s$, or equivalently that $(s,\infty)$ contains no points. Beyond $\beta$-ensembles, the classical Tracy--Widom distributions also arise for $\beta=1,2$, at the spectral edge of
Wigner matrices~\cite{EYY,SoshnikovWigner} and sample covariance matrices~\cite{PillaiYin,SoshnikovCovariance}, and for $\beta=1,2,4$, in
combinatorial, percolation, and growth models in the Kardar--Parisi--Zhang
universality class~\cite{ACQ,BDJ,BaikRains,JohanssonShape}.
The left-tail expansion of $F_\beta(s)$, including the multiplicative
constant, was established for $\beta=2$ by Deift, Its, and
Krasovsky~\cite{DIKAiry} and for $\beta=1,2,4$ by Baik,
Buckingham, and DiFranco~\cite{BBD}. For general $\beta>0$,
Ram\'irez, Rider, and Vir\'ag~\cite{RRV} proved the leading
left-tail asymptotics
\begin{equation}\label{eq:prior-soft}
 \log F_\beta(s)\sim-\frac{\beta}{24}|s|^3,\qquad s\to-\infty .
\end{equation}
Borot, Eynard, Majumdar, and Nadal~\cite{BEMN} predicted the
coefficients of $|s|^{3/2}$ and $\log|s|$ and the constant term in
$\log F_\beta(s)$. When $\beta=6$, the conjectured constant was checked numerically by Li~\cite{LiSix}, while an associated
Calogero--Painlev\'e analysis was developed by Its and
Prokhorov~\cite{ItsProkhorovSix} without evaluating the
constant for $F_6$. Recently, Wang and Xu~\cite{WangXu} analyzed $F_{2n}$
for every integer $n\ge3$ via a $2n\times 2n$ Riemann--Hilbert problem
associated with the matrix Painlev\'e~II equation and proved the conjectured
left-tail expansion of $F_{2n}$, including the multiplicative constant.

Near the hard edge of the Laguerre $\beta$-ensemble, 
Ram\'irez and Rider~\cite{RR} proved that the
rescaled lowest eigenvalues converge to the spectrum of the stochastic
Bessel operator; the same limit arises in the Jacobi
$\beta$-ensemble~\cite{HMF} and for broader classes of
potentials~\cite{RW}. For $s\ge0$, let $H_{\beta,\alpha}(s)$ be the
probability that $(0,s]$ contains no points of this limiting process. If
$\beta=2$, Tracy and Widom~\cite{TracyWidomBessel} conjectured the
multiplicative constant in the large-$s$ asymptotics of $H_{2,\alpha}(s)$. Later, 
Ehrhardt~\cite{EhrhardtBessel} proved it for $-1<\alpha<1$, and Deift,
Krasovsky, and Vasilevska~\cite{DKV} proved it for all
$\alpha>-1$. For general $\beta>0$, Ram\'irez, Rider, and
Zeitouni~\cite{RRZ} proved that, for some $c_{\beta,\alpha}>0$,
\begin{equation}\label{eq:prior-hard}
 H_{\beta,\alpha}(s)\sim c_{\beta,\alpha}
 s^{-\alpha(\alpha+1-\beta/2)/(2\beta)}
 e^{-\beta s/8+\alpha\sqrt{s}},\qquad s\to\infty .
\end{equation}
Forrester~\cite{ForresterHard} evaluated the constant $c_{\beta,\alpha}$ as a finite gamma
product for nonnegative integer $\alpha$ and proposed its extension to all
$\alpha>-1$.

In the bulk, the universal scaling limit is the stationary
$\operatorname{Sine}_\beta$ point process, normalized here to have
intensity $1/(2\pi)$. It arises in the Gaussian
$\beta$-ensemble~\cite{VVCarousel,VVSine}, the circular
$\beta$-ensemble~\cite{KS,Nakano,CircularLimit}, and the Laguerre
$\beta$-ensemble~\cite{JV}, as well as for regular analytic one-cut
potentials~\cite{BEYBulk,BEYBulkConvex,ShcherbinaBulk}. For $L\ge0$, let
$E_\beta(L)$ be the probability that $(0,L)$ contains no points of this
$\operatorname{Sine}_\beta$ process. By the stationarity, the same probability applies to any interval of length $L$. Dyson's electrostatic
model~\cite{DysonSpacing} predicted the quadratic leading term in the
logarithm of the circular bulk gap probability; the
constant term in the asymptotics was later established for $\beta=2$ by
Krasovsky~\cite{KrasovskySine} and
Ehrhardt~\cite{EhrhardtSine}, and for $\beta=1,4$, by
Ehrhardt~\cite{EhrhardtSineParity}. For general $\beta>0$,
Valk\'o and Vir\'ag~\cite{VVGap} proved that, for some
$\tilde c_\beta>0$,
\begin{equation}\label{eq:prior-bulk}
 E_\beta(L)\sim \tilde c_\beta L^{(\beta/2+2/\beta-3)/4}
 e^{-\beta L^2/64+(\beta-2)L/8},\qquad L\to\infty .
\end{equation}
They expressed $\tilde c_\beta$ as the expectation of a diffusion functional and
asked for its explicit value. Forrester~\cite{ForresterBulk}
proposed an explicit formula for the corresponding constant.

Table~\ref{tab:known-tails} lists selected cases in which the constants
are known and gives references for the conjectured formulas.
\begin{table}[!ht]
\centering
\small
\caption{Prior large-gap asymptotics and predictions for the three scaling limits.}
\label{tab:known-tails}
\begin{tabular}{@{}l p{.27\linewidth}p{.33\linewidth}l@{}}
\toprule
Regime & Result for general\newline parameters & Known constants\newline (selected cases) & General prediction \\
\midrule
Soft edge & \raggedright Leading term of $\log F_\beta(s)$, see~\eqref{eq:prior-soft}
 & \raggedright $\beta=2$\quad\cite{DIKAiry}\newline
   $\beta=1,2,4$\quad\cite{BBD}\newline
   $\beta=2n$, $n\ge3$\quad\cite{WangXu}
 & \cite{BEMN} \\
\addlinespace
Hard edge & \raggedright Asymptotics with unknown constant, see~\eqref{eq:prior-hard}
 & \raggedright $\alpha\in\mathbb Z_{\ge0}$, all $\beta>0$\quad\cite{ForresterHard}\newline
   $\beta=2$, all $\alpha>-1$\quad\cite{DKV}
 & \cite{ForresterHard} \\
\addlinespace
Bulk & \raggedright Asymptotics with unknown constant, see~\eqref{eq:prior-bulk}
 & \raggedright $\beta=2$\quad\cite{EhrhardtSine,KrasovskySine}\newline
   $\beta=1,4$\quad\cite{EhrhardtSineParity}
 & \cite{ForresterBulk} \\
\bottomrule
\end{tabular}
\end{table}
\FloatBarrier

In all three regimes, excluding a large interval produces an inverse
square-root singularity in the equilibrium density where its support meets
the gap~\cite{DeanMajumdarPRL,DeanMajumdarPRE,DysonSpacing,VMBWishart}.
For fixed $k\ge1$, log-gas heuristics based on the electrostatic potential
drop in the gap predict the ratio of the probability of finding $k$
particles in the interval to the probability of finding
none~\cite{FoglerShklovskii,ForresterHard,ForresterBulk,ForresterWitteCounts}.
Determinantal and operator methods give the leading asymptotics of this
ratio for $\beta=2$ and, in the bulk, for
$\beta=1,4$~\cite{BothnerCounts,ForresterBulk,TracyWidomCounts,TracyWidomAiry,TracyWidomBessel}.
For general $\beta>0$, it remained to establish these asymptotics
up to and including the constant term and
determine the limiting conditional law of the $k$ particles.

For every fixed $\beta>0$ and hard-edge weight exponent $\alpha>-1$,
Theorem~\ref{thm:tails} determines the three constants in
Table~\ref{tab:known-tails} and the coefficients of $a^{3/2}$ and $\log a$
in $\log F_\beta(-a)$ as $a\to\infty$. For fixed $k\ge1$,
Theorem~\ref{thm:fixed-count} gives the asymptotics of the count ratios
with explicit multiplicative constants. The conditional law of the rescaled
positions converges in total variation to a $k$-particle $\beta$-ensemble,
Gaussian at the soft edge and in the bulk and Laguerre at the hard edge.
Corollary~\ref{cor:boundary-particle} gives the limiting distribution of the
rescaled distances to the nearest exterior particles, conditional on a fixed
count $k\ge0$. At the soft and hard edges, the limiting law is exponential
with rate $\beta/8$, as for the smallest particle in the $\alpha=0$
hard-edge limit. In the bulk, the rescaled distances from the left and
right endpoints converge jointly to two independent exponential random
variables of the same rate. For $k\ge1$, the distances are asymptotically
independent of the rescaled interior positions in all three regimes.

\subsection{Main results}\label{sec:main-results}

We express the three constants in the empty-interval asymptotics in terms of
the Barnes double gamma function, using the zeta normalization of
Ruijsenaars~\cite{RuijsenaarsBarnes},
\[
 \log\Gamma_2(z\mid1,\tau):=\partial_w\zeta_2(0,z\mid1,\tau),
 \qquad
 \zeta_2(w,z\mid1,\tau):=\sum_{j,m\ge0}(z+j+m\tau)^{-w},
\]
where $z,\tau>0$ and $\zeta_2$, initially defined by the series for
$\Re w>2$, is continued analytically to a neighborhood of $w=0$.
Throughout the paper, for $\beta>0$ and $\alpha>-1$, define $\tau:=2/\beta$ and
\begin{align}
 C_\beta
 &:=2^{17/8-25(\beta/2+2/\beta)/24}
       \Gamma_2(\tau\mid1,\tau),
 \label{eq:constant-soft}\\
 C_{\beta,\alpha}
 &:=2^{\alpha(2/\beta-1)}
       \frac{\Gamma_2(\tau\mid1,\tau)}
            {\Gamma_2((1+\alpha)\tau\mid1,\tau)},
 \label{eq:constant-hard}\\
 \mathcal C_\beta
 &:=2^{15/4-19(\beta/2+2/\beta)/12}
       \Gamma_2(\tau\mid1,\tau)^3.
 \label{eq:constant-bulk}
\end{align}

\begin{Theorem}\label{thm:tails}
Fix $\beta>0$ and $\alpha>-1$. We have 
\begin{align}
 \log F_\beta(-a)
 &= -\frac{\beta}{24}a^3+\frac{\sqrt2}{6}(\beta-2)a^{3/2}
    +\frac{\beta/2+2/\beta-3}{8}\log a+\log C_\beta+O(a^{-3/2}),
    \label{eq:tail-soft}\\
 \log H_{\beta,\alpha}(s)
 &= -\frac{\beta}{8}s+\alpha\sqrt s
    -\frac{\alpha(\alpha+1-\beta/2)}{2\beta}\log s
    +\log C_{\beta,\alpha}+O(s^{-1/2}),
    \label{eq:tail-hard}\\
 \log E_\beta(L)
 &= -\frac{\beta}{64}L^2+\frac{\beta-2}{8}L
    +\frac{\beta/2+2/\beta-3}{4}\log L+\log\mathcal C_\beta+O(L^{-1}),
    \label{eq:tail-bulk}
\end{align}
as $a$, $s$, and $L$ tend to infinity, respectively.
\end{Theorem}

The expansion of $\log F_\beta(-a)$ agrees with the prediction of Borot,
Eynard, Majumdar, and Nadal~\cite{BEMN} up to and including the constant term.
Theorem~\ref{thm:tails} also identifies $c_{\beta,\alpha}$ in
\eqref{eq:prior-hard} and $\tilde c_\beta$ in \eqref{eq:prior-bulk} as
$C_{\beta,\alpha}$ and $\mathcal C_\beta$, confirming Forrester's predictions
in~\cite{ForresterHard} and~\cite{ForresterBulk},
respectively.
Appendix~\ref{sec:constant-comparison}
compares the normalizations and recovers the classical constants at $\beta=2$.

For an integer $k\ge1$, let $F_{\beta,k}(-a)$, $H_{\beta,\alpha,k}(s)$, and
$E_{\beta,k}(L)$ denote the probabilities of finding $k$ points in
$(-a,\infty)$ at the soft edge, in $(0,s]$ at the hard edge, and in $(0,L)$
in the bulk, respectively.

\begin{Theorem}\label{thm:fixed-count}
Fix $\beta>0$, $\alpha>-1$, and an integer $k\ge1$. As $a$, $s$, and $L$ tend
to infinity, respectively, we have 
\begin{align*}
 \frac{F_{\beta,k}(-a)}{F_\beta(-a)}
 &= A_{\beta,k}\,(4\sqrt2\,\beta a^{3/2})^{p_{\beta,k}}
          e^{(\sqrt2/3)\beta k a^{3/2}}
          \bigl(1+O(a^{-3/2})\bigr),\\
 \frac{H_{\beta,\alpha,k}(s)}{H_{\beta,\alpha}(s)}
 &= A_{\beta,k}\!
       \left(\prod_{j=0}^{k-1}\frac{\Gamma(1+\alpha+j\beta/2)}{\sqrt{2\pi}}\right)
       (2\beta\sqrt s)^{-k(\alpha+\beta k/2)}e^{\beta k\sqrt s}
       \bigl(1+O(s^{-1/2})\bigr),\\
 \frac{E_{\beta,k}(L)}{E_\beta(L)}
 &= A_{\beta,k}\,(\beta L)^{p_{\beta,k}}e^{\beta kL/4}
       \bigl(1+O(L^{-1})\bigr),
\end{align*}
where
\[
 p_{\beta,k}:=\frac{k}{2}\bigl[1-\tfrac{\beta}{2}(k+1)\bigr],\qquad
 A_{\beta,k}:=\frac{1}{k!}\prod_{j=1}^{k}
       \frac{2\Gamma(1+j\beta/2)}{\beta\sqrt{2\pi}} .
\]

For sufficiently large $a$, $s$, and $L$, condition on finding $k$ particles
in $(-a,\infty)$ at the soft edge, in $(0,s]$ at the hard edge, or in $(0,L)$
in the bulk, and let $x_1,\ldots,x_k$ be their positions in uniformly random
order. Define the rescaled positions $u_1,\ldots,u_k$ by
$u_i:=(x_i+a/2)/(a/2)^{1/4}$ at the soft edge, $u_i:=x_i/\sqrt s$ at the hard
edge, and $u_i:=(x_i-L/2)/\sqrt L$ in the bulk. As $a$, $s$, and $L$ tend to
infinity, respectively, the joint law of $(u_1,\ldots,u_k)$ converges in total
variation as follows:
\begin{itemize}
 \item at the soft edge and in the bulk, to the $k$-particle Gaussian
 $\beta$-ensemble on $\R^k$, with density proportional to
 \[
  \prod_{1\le i<j\le k}|u_i-u_j|^\beta
  \exp\!\left(-\frac{\beta}{2}\sum_{i=1}^k u_i^2\right);
 \]
 \item at the hard edge, to the $k$-particle Laguerre $\beta$-ensemble on
 $(0,\infty)^k$, with density proportional to
 \[
  \prod_{1\le i<j\le k}|u_i-u_j|^\beta\prod_{i=1}^k u_i^\alpha e^{-\beta u_i/2}.
 \]
\end{itemize}
\end{Theorem}

For $\beta=2$, the leading terms of the three ratios agree with the
formulas of Tracy and Widom for the Airy, Bessel, and sine
kernels~\cite{TracyWidomCounts,TracyWidomAiry,TracyWidomBessel}, as well as
with the Fredholm-operator eigenvalue factorization of
Bothner~\cite{BothnerCounts} for the Airy and Bessel kernels.
For $\beta=1,4$, the leading term of the bulk ratio agrees with
Forrester's formula~\cite{ForresterBulk}, including the constant.
For general $\beta>0$, combining
Theorem~\ref{thm:fixed-count} with Theorem~\ref{thm:tails} confirms, for fixed
$k$, the logarithmic expansions through the $\log L$, $\log s$, and $\log a$
terms predicted in the bulk~\cite{ForresterBulk} and at the two
edges~\cite{ForresterWitteCounts}; those conjectures also allow
$k$ to grow. At the hard edge, the prefactor in our formula for the
ratio agrees with that in~\cite{ForresterHard}. A closely related
soft-edge problem replaces the deterministic interval $(-a,\infty)$ by the
random spacing between the $k$th and $(k+1)$st largest particles for fixed
$k\ge1$. For unitary ensembles with one-cut regular polynomial potentials and
for the $\operatorname{Airy}_2$ point process, logarithmic right-tail asymptotics
up to and including the constant term and total-variation convergence of the conditional
law of the leading $k$ particles were recently established
in~\cite{LiuGaps}. In the limit, the $k$th particle has Gaussian
fluctuations and, for $k\ge2$, the rescaled distances above it form
an independent $(k-1)$-particle Laguerre unitary ensemble.

Combining Theorems~\ref{thm:tails} and~\ref{thm:fixed-count} also yields the
asymptotic law of the nearest exterior particle at each gap boundary and its
decoupling from the interior configuration.

\begin{corollary}\label{cor:boundary-particle}
Fix $\beta>0$, $\alpha>-1$, and an integer $k\ge0$. For sufficiently large
$a$, $s$, and $L$, condition on finding $k$
particles in $(-a,\infty)$ at the soft edge, in $(0,s]$ at the hard edge, or
in $(0,L)$ in the bulk. Let $y_-$ denote the largest particle in
$(-\infty,-a]$ at the soft edge and in $(-\infty,0]$ in the bulk, and let
$y_+$ denote the smallest particle in $(s,\infty)$ at the hard edge and in
$[L,\infty)$ in the bulk. Define $Z_{\mathrm{ext}}:=a^2(-a-y_-)$ at the soft
edge, $Z_{\mathrm{ext}}:=y_+-s$ at the hard edge, and
\[
 Z_-:=\frac{L}{4}(-y_-),\qquad Z_+:=\frac{L}{4}(y_+-L)
\]
in the bulk. As  $a$, $s$, and $L$ tend to infinity, respectively, we have 
\begin{itemize}
 \item for $k=0$, $Z_{\mathrm{ext}}$ converges in distribution to an
 exponential law of rate $\beta/8$ at each edge, and $(Z_-,Z_+)$ converges in
 distribution to a pair of independent exponential random variables of rate
 $\beta/8$ in the bulk;
 \item for $k\ge1$, with $\mathbf u:=(u_1,\ldots,u_k)$ denoting the rescaled
 interior positions of Theorem~\ref{thm:fixed-count}, at each edge
 $(\mathbf u,Z_{\mathrm{ext}})$ converges in distribution to the product of
 the limiting $k$-particle law of Theorem~\ref{thm:fixed-count} and the
 exponential law of rate $\beta/8$, while in the bulk $(\mathbf u,Z_-,Z_+)$
 converges in distribution to the product of that $k$-particle law and two
 copies of the exponential law of rate $\beta/8$.
\end{itemize}
\end{corollary}

\subsection{Log-gas heuristics}\label{sec:log-gas-heuristics}

To motivate the results of Subsection~\ref{sec:main-results}, we consider the
constrained equilibrium problem of the one-dimensional
log-gas~\cite{DeanMajumdarPRL,DeanMajumdarPRE,DysonSpacing,FoglerShklovskii,ForresterWitteCounts,VMBWishart}.
Let $V:\R\to(-\infty,\infty]$ denote the
external field in the exponential factor $e^{-\beta V}$ of the weight
in~\eqref{def:betaensemble}. For the Laguerre ensemble~\eqref{eq:density},
we take $V(x)=x/2$ for $x\ge0$ and $V(x)=+\infty$ for $x<0$, treating
the factor $x^\alpha$ separately. For a density $\rho\ge0$ of total
mass $N$, we define the energy
\[
 \mathcal E(\rho)
 :=\int V(x)\rho(x)\,\dd x
   -\frac12\iint\log|x-y|\,\rho(x)\rho(y)\,\dd x\,\dd y,
\]
and the effective potential
\[
 \Phi_\rho(x):=V(x)-\int\log|x-y|\,\rho(y)\,\dd y.
\]
The unconstrained minimizer $\rho_0$ of $\mathcal E$ satisfies the
Euler--Lagrange conditions $\Phi_{\rho_0}=\ell_0$ on
$\operatorname{supp}(\rho_0)$ and $\Phi_{\rho_0}\ge\ell_0$ on $\R$ for a
constant $\ell_0$. Under the additional constraint $\rho=0$ on an excluded
interval $I$, the minimizer $\rho_1$ satisfies, for a constant $\ell_1$,
\[
 \Phi_{\rho_1}(x)=\ell_1\quad\text{for }x\in\operatorname{supp}(\rho_1),
 \qquad
 \Phi_{\rho_1}(x)\ge\ell_1\quad\text{for }x\in\R\setminus I.
\]
On $I$, $\Phi_{\rho_1}$ may drop below $\ell_1$, so we define the potential
drop $U(x):=\ell_1-\Phi_{\rho_1}(x)$, which vanishes on
$\operatorname{supp}(\rho_1)$.

Rescaling to the soft edge, the hard edge, or the bulk and letting
$N\to\infty$, we retain $\rho_0$, $\rho_1$, and $U$ for the limiting local
densities and potential drop. In these limits $\operatorname{supp}(\rho_1)$
becomes $(-\infty,-a]$, $[s,\infty)$, and $\R\setminus(0,L)$, respectively,
with $\int_\R(\rho_1-\rho_0)\,\dd x=0$. Subtracting $\Phi_{\rho_0}$ from
$\Phi_{\rho_1}$ cancels $V$, and $\ell_1-\ell_0\to0$ in each limit, giving
\[
 U(x)=\int_\R\log|x-y|\,\bigl(\rho_1(y)-\rho_0(y)\bigr)\,\dd y
 \qquad\text{for }x\in\operatorname{supp}(\rho_0),
\]
with an additional term $-\frac23 x^{3/2}$ for $x>0$ at the soft edge, where
$\Phi_{\rho_0}(x)-\ell_0\to\frac23 x^{3/2}$. With $w:=\operatorname{dist}(x,I)$
for $x\in\operatorname{supp}(\rho_1)$, Table~\ref{tab:log-gas-heuristics}
summarizes the three regimes; in particular, $U>0$ on $(-a,a/2)$ at the soft
edge, on $(0,s)$ at the hard edge, and on $(0,L)$ in the bulk.

\begin{table}[!ht]
\centering
\small
\setlength{\tabcolsep}{4.5pt}
\caption{Constrained equilibrium densities and potential drops in the three scaling limits.}
\label{tab:log-gas-heuristics}
\begin{tabular}{@{}lcccc@{}}
\toprule
Regime & Interval $I$ & Unconstrained $\rho_0$ & \shortstack{Constrained $\rho_1$\\and $w\to0^+$ behavior} & Potential drop $U$ on $I$ \\
\midrule
Soft edge & $(-a,\infty)$ & $\dfrac{\sqrt{|x|}}{\pi}\mathbf 1_{(-\infty,0)}(x)$ & $\dfrac{a+2w}{2\pi\sqrt w}\sim\dfrac{a}{2\pi\sqrt w}$ & $a\sqrt{x+a}-\dfrac23(x+a)^{3/2}$ \\
\addlinespace
Hard edge & $(0,s]$ & $\dfrac{1}{2\pi\sqrt x}\mathbf 1_{(0,\infty)}(x)$ & $\dfrac{1}{2\pi\sqrt w}$ & $\sqrt{s-x}$ \\
\addlinespace
Bulk & $(0,L)$ & $\dfrac{1}{2\pi}$ & $\dfrac{1}{2\pi}\dfrac{|x-L/2|}{\sqrt{x(x-L)}}\sim\dfrac{\sqrt L}{4\pi\sqrt w}$ & $\dfrac12\sqrt{x(L-x)}$ \\
\bottomrule
\end{tabular}
\end{table}
\FloatBarrier

By the symmetry of the logarithmic kernel and $\int(\rho_1-\rho_0)\,\dd x=0$,
the energy cost of keeping $I$ empty at finite $N$ is
\[
 \mathcal E(\rho_1)-\mathcal E(\rho_0)
 =\int\bigl(\Phi_{\rho_0}(x)-\ell_0\bigr)\bigl(\rho_1(x)-\rho_0(x)\bigr)\,\dd x
  +\frac12\int\bigl(\Phi_{\rho_1}(x)-\Phi_{\rho_0}(x)\bigr)
              \bigl(\rho_1(x)-\rho_0(x)\bigr)\,\dd x.
\]
In each scaling limit, $\Phi_{\rho_0}-\ell_0=0$ and
$\Phi_{\rho_1}-\Phi_{\rho_0}=-U$ on
$\operatorname{supp}(\rho_0)\supset\operatorname{supp}(\rho_1)$, so the first
integral vanishes and the energy cost reduces to
$-\frac12\int_{\operatorname{supp}(\rho_0)} U(x)\bigl(\rho_1(x)-\rho_0(x)\bigr)\,\dd x
=\frac12\int_I U(x)\rho_0(x)\,\dd x$,
since $U=0$ on $\operatorname{supp}(\rho_1)$, $\rho_1=0$ on $I$, and
$\operatorname{supp}(\rho_0)\setminus\operatorname{supp}(\rho_1)\subset\overline I$.
By the Boltzmann factor $e^{-\beta(\mathcal E(\rho_1)-\mathcal E(\rho_0))}$,
the leading exponents of Theorem~\ref{thm:tails} follow from
\[
 \begin{gathered}
  \frac{\beta}{2}\int_{-a}^0\left(a\sqrt{x+a}-\frac23(x+a)^{3/2}\right)\frac{\sqrt{-x}}{\pi}\,\dd x
  =\frac{\beta}{24}a^3,\\
  \frac{\beta}{2}\int_0^s\sqrt{s-x}\,\frac{\dd x}{2\pi\sqrt x}
  =\frac{\beta}{8}s,\qquad
  \frac{\beta}{2}\int_0^L\frac{\sqrt{x(L-x)}}{2}\,\frac{\dd x}{2\pi}
  =\frac{\beta}{64}L^2.
 \end{gathered}
\]

Moving a single particle from $\operatorname{supp}(\rho_1)$ to $x\in I$ changes
the energy by $\Phi_{\rho_1}(x)-\ell_1=-U(x)$, yielding a relative Boltzmann
weight $e^{\beta U(x)}$. Here $\beta U$ attains an interior maximum at $-a/2$
at the soft edge and at $L/2$ in the bulk, whereas at the hard edge it
increases to its supremum as $x\to0^+$. Expanding $\beta U$ around these points
for fixed $u$ in the rescaling of Theorem~\ref{thm:fixed-count} gives
\[
 \begin{aligned}
  \beta U(x)&=\frac{\sqrt2}{3}\beta a^{3/2}-\frac{\beta}{2}u^2+O(a^{-3/4}|u|^3),
   & u&=\frac{x+a/2}{(a/2)^{1/4}} &&\text{at the soft edge},\\
  \beta U(x)&=\beta\sqrt s-\frac{\beta}{2}u+O(s^{-1/2}u^2),
   & u&=\frac{x}{\sqrt s} &&\text{at the hard edge},\\
  \beta U(x)&=\frac{\beta L}{4}-\frac{\beta}{2}u^2+O(L^{-1}u^4),
   & u&=\frac{x-L/2}{\sqrt L} &&\text{in the bulk}.
 \end{aligned}
\]
For fixed $k\ge1$ interior particles, whose effect on $\rho_1$ is subleading,
$e^{k\sup_I(\beta U)}$ recovers the exponential factors in
Theorem~\ref{thm:fixed-count}. In $e^{\beta U(x)}$, the quadratic terms at the
soft edge and in the bulk produce the Gaussian weight $e^{-\beta u^2/2}$. At
the hard edge, the fixed weight factor $x^\alpha$ arising
from~\eqref{eq:density} does not enter $U$, and setting $x=\sqrt s\,u$ with
$u>0$ gives $x^\alpha e^{-\beta u/2}=s^{\alpha/2}u^\alpha e^{-\beta u/2}$.
Together with the Vandermonde factor $\prod_{1\le i<j\le k}|u_i-u_j|^\beta$,
these weights define the $k$-particle Gaussian and Laguerre $\beta$-ensembles,
respectively.

For $x\in\operatorname{supp}(\rho_1)$, define the rescaled distance from
$I$ by
\[
 z:=\begin{cases}
  a^2 w & \text{at the soft edge},\\
  w & \text{at the hard edge},\\
  \dfrac{L}{4}w & \text{in the bulk}.
 \end{cases}
\]
At the hard edge, Table~\ref{tab:log-gas-heuristics} gives
$\rho_1(x)\,\dd w=\dd z/(2\pi\sqrt z)$ for every $s>0$ and $z>0$.
At the soft edge and in the bulk, $w\to0^+$ for fixed $z>0$ as
$a\to\infty$ and $L\to\infty$, respectively, so
$\rho_1(x)\,\dd w\sim\dd z/(2\pi\sqrt z)$.
In all three regimes the resulting density matches the unconstrained
hard-edge density in
Table~\ref{tab:log-gas-heuristics}, with no power-law weight singularity at the
gap endpoint: at the hard edge,
$x^\alpha=(s+z)^\alpha=s^\alpha(1+O(s^{-1}z))$ for fixed $z\ge0$. The
comparison suggests the boundary scales in
Corollary~\ref{cor:boundary-particle} and the limiting law of the smallest
particle at the hard edge with $\alpha=0$, whose survival function is
$H_{\beta,0}(z)$. In the Laguerre $\beta$-ensemble~\eqref{eq:density} of
Section~\ref{sec:preliminaries} with $\alpha=0$, translating every particle by
$z/(4N)$ leaves the Vandermonde factor unchanged and pulls out
$\prod_{i=1}^N e^{-\beta z/(8N)}=e^{-\beta z/8}$; hence the probability that
all eigenvalues exceed $z/(4N)$ equals $e^{-\beta z/8}$ for every $N\ge1$ and
$z\ge0$, as in~\eqref{eq:hard-reference}, and letting $N\to\infty$ gives
$H_{\beta,0}(z)=e^{-\beta z/8}$.

The same rate also follows directly from the leading gap cost. Fix $z\ge0$ at
each edge and $z_-,z_+\ge0$ in the bulk, and define
\[
 I':=\bigl(-(a+z/a^2),\infty\bigr),\qquad
 I':=(0,s+z],\qquad\text{or}\qquad
 I':=\bigl(-4z_-/L,\,L+4z_+/L\bigr).
\]
Requiring $I'\setminus I$ to contain no particles is the event
$\{Z_{\mathrm{ext}}\ge z\}$ at the soft edge, $\{Z_{\mathrm{ext}}>z\}$ at the
hard edge, and $\{Z_-\ge z_-,\,Z_+\ge z_+\}$ in the bulk. Under $I\mapsto I'$,
the leading exponent $-\frac{\beta}{2}\int_I U(x)\rho_0(x)\,\dd x$
changes by
\[
 -\frac{\beta}{24}\bigl((a+z/a^2)^3-a^3\bigr)=-\frac{\beta}{8}z+O(a^{-3}),
 \qquad
 -\frac{\beta}{8}\bigl((s+z)-s\bigr)=-\frac{\beta}{8}z
\]
at the two edges and by
$-\frac{\beta}{64}\bigl((L+4(z_-+z_+)/L)^2-L^2\bigr)=-\frac{\beta}{8}(z_-+z_+)+O(L^{-2})$
in the bulk, while all subleading terms in Theorem~\ref{thm:tails} change by
$o(1)$. When $I$ contains $k\ge1$ particles, requiring $I'\setminus I$ to be
empty replaces the exterior constraint $I$ by $I'$. For each fixed rescaled
interior position $u$ of Theorem~\ref{thm:fixed-count} and its corresponding
point $x\in I$, Table~\ref{tab:log-gas-heuristics} shows that the corresponding
potential drops $U_I$ and $U_{I'}$ satisfy
$\beta\bigl(U_{I'}(x)-U_I(x)\bigr)=O(a^{-3/2})$, $O(s^{-1/2})$, and $O(L^{-1})$
in the three regimes, since $x$ lies at distance of order $a$, $s$, and $L$
from the gap endpoints in $\operatorname{supp}(\rho_1)$. Thus the $k$-particle
exponential factor, the rescaling prefactor, and the limiting law of
$\mathbf u$ are unaffected by $z$ or $(z_-,z_+)$, matching the asymptotic
independence in Corollary~\ref{cor:boundary-particle}.

Under the conditioning of Corollary~\ref{cor:boundary-particle}, if $\{y_j\}$
denotes the particles outside $I$, then $Z_{\mathrm{ext}}$ and $(Z_-,Z_+)$ are
the smallest points of the boundary point processes
\[
 \sum_j\delta_{a^2(-a-y_j)},\qquad
 \sum_j\delta_{y_j-s},\qquad\text{and}\qquad
 \Bigl(\sum_{y_j\le0}\delta_{L(-y_j)/4},\,\sum_{y_j\ge L}\delta_{L(y_j-L)/4}\Bigr)
\]
at the soft and hard edges and in the bulk, respectively. At $\beta=2$, the
local parametrix at each gap endpoint in the Riemann--Hilbert
analyses~\cite{DIKAiry,DKV,KrasovskySine} is constructed from the Bessel model
problem of order $0$, suggesting convergence to the $\alpha=0$ hard-edge point
process at each edge and to two independent copies in the bulk. For general
$\beta>0$, it remains open to establish this boundary point-process convergence
and a mesoscopic central limit theorem for exterior linear statistics
$\sum_j\varphi(y_j/R)$ with $\varphi\in C_c^\infty(\R)$ on the gap scale $R=a$,
$s$, or $L$, beyond the resolvent variance estimates of
Sections~\ref{sec:hard-edge}--\ref{sec:circular-bulk}.

\subsection{Proof strategy}

The log-gas calculation in Subsection~\ref{sec:log-gas-heuristics}
predicts the leading exponential decay of the gap probabilities.
To determine the multiplicative constants in Theorem~\ref{thm:tails},
we integrate the logarithmic derivatives of the finite-$N$ gap
probabilities.

In the circular $\beta$-ensemble, we start with a gap so large that
the $N$ particles are confined to a short arc. Rescaling this arc
allows us to fix the normalization using Selberg's and Dyson's integrals.
The angular Ward identities express the logarithmic derivative in terms
of the mean and covariance of the conditioned resolvent near the
midpoint of the gap. The main difficulty is to control the conditioned
resolvent uniformly as the gap shrinks to the microscopic scale.

At the soft edge we use the Laguerre $\beta$-ensemble~\eqref{eq:density}
with $\alpha=0$. Following Deift, Its, and Krasovsky~\cite{DIKAiry},
we fix the normalization by a Selberg integral as the upper wall tends
to zero. Away from the soft edge we use the one-cut expansion of
Borot and Guionnet~\cite{BGOneCut}. Near the edge, positive
association~\cite{BKMAssociation} supplies a priori bounds on the
conditioned resolvent. Here and in the bulk we differentiate the Ward
identity in the spectral variable and use Rouch\'e's theorem to
control the resulting constant of integration.

At the hard edge, shifting the wall to zero expresses the gap
probability as $e^{-\beta s/8}$ times a ratio of moments~\cite{ForresterHard}.
For fixed $\alpha>-1$, Ward identities and positive association give
uniform mean and variance bounds for the linear statistic governing
the logarithmic derivative of the shifted moment.

For Theorem~\ref{thm:fixed-count}, we integrate out the $N-k$ exterior
particles and divide the sub-probability density of the $k$ interior
positions by the empty-interval probability. We factor out the exterior
integral with all $k$ positions at the predicted point of concentration.
In the bulk we use reflection symmetry to integrate in the gap length.
At the soft edge we integrate the regularized logarithmic derivative
in the common position from infinity to $-a/2$ in soft-edge coordinates.
In both cases, positive association gives resolvent estimates for the
exterior particles uniformly in the interior positions. Integrating
the logarithmic derivatives with respect to these positions yields the
Gaussian weight locally. By Pr\'ekopa's theorem~\cite{Prekopa}, the
finite-$N$ weight is log-concave, so the local estimate implies
exponential decay along rays. At the hard edge, setting all $k$
positions to zero raises the weight exponent from $\alpha$ to
$\alpha+\beta k$. The mean and variance bounds yield the exponential
factor in the Laguerre weight, while positive association and the
weighted arithmetic--geometric mean inequality control the tails.
Integration with the prefactor restored gives the count ratios.
After normalization, the $L^1$ estimates imply convergence in total
variation.

For Corollary~\ref{cor:boundary-particle}, we compare count probabilities
before and after slightly enlarging the interval, which leaves the limiting
conditional law of the rescaled interior positions unchanged for $k\ge1$.

\subsection{Organization of the paper}

Section~\ref{sec:preliminaries} introduces the finite-$N$ ensembles and their
local scaling limits, together with the general tools for one-dimensional
$\beta$-ensembles: the Ward identities, positive association of ordered
particles, and a resulting stochastic comparison in the presence of fixed
external particles. Sections~\ref{sec:hard-edge}, \ref{sec:soft-edge},
and~\ref{sec:circular-bulk} prove Theorems~\ref{thm:tails}
and~\ref{thm:fixed-count} at the hard edge, at the soft edge, and in the bulk,
respectively, using the Laguerre $\beta$-ensemble at the edges and the
circular $\beta$-ensemble in the bulk. The fixed-count and conditional-law
results of Theorem~\ref{thm:fixed-count} appear in
Subsections~\ref{sec:hard-fixed-count}, \ref{sec:soft-fixed-count},
and~\ref{sec:bulk-fixed-count}, and Section~\ref{sec:boundary-particle}
proves Corollary~\ref{cor:boundary-particle}.
Appendix~\ref{sec:barnes-normalization} collects the Barnes double gamma and
Selberg integral formulas and compares our constants with the literature.

\subsection{Notation}\label{sec:notation}

We use the following notation throughout the paper.
\begin{itemize}
 \item The Stieltjes transform of a finite Borel measure $\mu$ on $\mathbb C$
 is $\int(z-x)^{-1}\,\dd\mu(x)$ for $z$ outside the support of $\mu$. For
 $\mathbf x=(x_1,\ldots,x_m)\in\R^m$, we write
 $|\mathbf x|:=(\sum_{i=1}^m x_i^2)^{1/2}$ for the Euclidean norm,
 $\dd\mathbf x:=\dd x_1\cdots\dd x_m$ for Lebesgue measure, and
 $\mathbf 0:=(0,\ldots,0)$ and $\mathbf 1:=(1,\ldots,1)$ when the dimension
 $m$ is clear from context. For $x\in\R$, set $x_\pm:=\max(\pm x,0)$, and write
 $\mathbf 1_A$ or $\mathbf 1_{\{\cdots\}}$ for the indicator of a set $A$ or
 an event.

 \item The total variation norm of a finite signed Borel measure $\sigma$ on
 $\R^m$ is
 \[
  \|\sigma\|_{\mathrm{TV}}:=\sup_{|g|\le1}\int g\,\dd\sigma ,
 \]
 where the supremum ranges over real-valued Borel measurable functions $g$
 with $|g|\le1$; this equals the $L^1$ norm of the density when $\sigma$ has a
 Lebesgue density. For two Borel probability measures $\mu$ and $\nu$ on
 $\R^m$, their total variation distance is
 $\sup_B|\mu(B)-\nu(B)|=\tfrac12\|\mu-\nu\|_{\mathrm{TV}}$ over Borel sets $B$.

 \item If $\mu$ is a probability measure with expectation $\E_\mu$, we write
 \[
  \|X\|_{r,\mu}:=(\E_\mu|X|^r)^{1/r},\quad 1\le r<\infty,
  \qquad
  \Cov_\mu(X,Y):=\E_\mu\bigl[(X-\E_\mu X)(Y-\E_\mu Y)\bigr],
 \]
 where $\Cov_\mu(X,Y)$ is the unconjugated bilinear covariance for complex
 random variables $X$ and $Y$, and $\Var_\mu(X):=\Cov_\mu(X,X)$ for real $X$.
 When $\mu$ is specified by a probability density $p$, we likewise write
 $\E_p$, $\Cov_p$, and $L^r(p)$. For a family of probability laws or
expectations indexed by a parameter or parameter tuple $\theta$, we use
the same subscript in $\Prob_\theta$, $\E_\theta$, $\Var_\theta$,
$\Cov_\theta$, and $\|\cdot\|_{r,\theta}$. We omit it when the law is clear
from the context.

 \item Apart from the named constants of Subsection~\ref{sec:main-results}, we
 write $c$ and $C$ for positive constants whose values may change from line to
 line and may depend on the parameters held fixed in the current statement or
 section; the same convention applies to unadorned $O(\cdot)$ bounds, while
 subscripts on $C$ or $O$ mark explicit or additional parameter dependence.
 For positive quantities $A$ and $B$, $A\asymp B$ means $cB\le A\le CB$.
 Finally, $o_N(1)$ denotes a quantity that tends to $0$ as $N\to\infty$ with
 all remaining parameters held fixed.

 \item In Sections~\ref{sec:hard-edge}--\ref{sec:circular-bulk}, $\beta>0$
 is held fixed and we suppress it from the subscripts of $H_{\beta,\alpha}$,
 $H_{\beta,\alpha,k}$, $C_{\beta,\alpha}$, $A_{\beta,k}$, and
 $p_{\beta,k}$, writing $H_\alpha$, $H_{\alpha,k}$, $C_\alpha$, $A_k$,
 and $p_k$.
\end{itemize}

\section{Preliminaries}\label{sec:preliminaries}
\subsection{Finite-\texorpdfstring{$N$}{N} ensembles and scaling limits}

At the soft and hard edges, we work in the Laguerre
$\beta$-ensemble~\cite{DE}, whose $N$ positive eigenvalues
$\lambda_1,\ldots,\lambda_N$ have joint density
\begin{equation}\label{eq:density}
 \frac{1}{Z_{N,\alpha}}
 \prod_{1\le i<j\le N}|\lambda_i-\lambda_j|^\beta
 \prod_{i=1}^{N}\lambda_i^\alpha e^{-\beta\lambda_i/2},
 \qquad \beta>0,\quad \alpha>-1,
\end{equation}
on $(0,\infty)^N$, where $Z_{N,\alpha}$ is the normalizing constant.
For fixed $\beta$ and $\alpha$, the empirical measure of $\lambda_i/N$
converges weakly almost surely to the Marchenko--Pastur
law~\cite{DumitriuThesis,DEGlobal}, with density
$(2\pi)^{-1}\sqrt{(4-x)/x}\,\mathbf 1_{(0,4)}(x)$. Write
$\lambda_{\max}:=\max_i\lambda_i$ and $\lambda_{\min}:=\min_i\lambda_i$.
By local convergence at the soft and hard edges~\cite{RR,RRV}, we have for
each fixed $\alpha>-1$,
\begin{align}
 F_\beta(s)
 &=\lim_{N\to\infty}
   \Prob\!\left(\frac{\lambda_{\max}-4N}{2^{4/3}N^{1/3}}\le s\right),
   \qquad s\in\R,\label{eq:soft}\\
 H_{\beta,\alpha}(s)
 &=\lim_{N\to\infty}\Prob(4N\lambda_{\min}>s),
   \qquad s\ge0,\label{eq:hard}
\end{align}
with $F_\beta$ independent of $\alpha$; the $k$-particle edge probabilities
in Theorem~\ref{thm:fixed-count} arise as the $N\to\infty$ limits of the
finite-$N$ Laguerre count probabilities. For the complementary problem of
finite-$N$ corrections at fixed $s$, full Edgeworth expansions of the
largest- and smallest-eigenvalue distributions for Gaussian- and
Laguerre-type unitary ensembles were established in~\cite{LMZ}, to which we
refer for earlier literature.

In the bulk, we work in the circular $\beta$-ensemble, whose $N$ particles
$t_j=e^{i\theta_j}$ have joint angular density proportional to
$\prod_{1\le j<l\le N}|t_j-t_l|^\beta$ on $[0,2\pi)^N$. Scaled by $N$, the
eigenangles converge to the stationary $\operatorname{Sine}_\beta$ process of
intensity $1/(2\pi)$~\cite[Theorem~1 and Corollary~2]{CircularLimit}, so for
every $L\ge0$,
\[
 E_\beta(L)
 =\lim_{N\to\infty}
  \Prob\!\left(\theta_j\in\left[\frac{L}{2N},2\pi-\frac{L}{2N}\right]
               \text{ for all }j\right),
\]
and $E_{\beta,k}(L)$ is the $N\to\infty$ limit of the corresponding
finite-$N$ count probability.

\subsection{Ward identities}

We recall the finite-$N$ Ward identities on a real interval and on the unit
circle; for related loop-equation formulations, see Borot and
Guionnet~\cite[proof of Theorem~3.1]{BGOneCut} and Forrester, Rahman, and
Witte~\cite[\S~3]{FRWLaguerre}.

\begin{Lemma}\label{lem:ward}
Fix $\beta>0$ and an integer $N\ge 1$. Let $I\subset\R$ be an interval with
nonempty interior, and let $w$ be a positive $C^1$ weight on the closure
$\overline I$; when $I$ is unbounded, suppose further that $w$ and $w'$ decay
exponentially at infinity. Denote by $p$ the probability density proportional
to $\prod_{1\le i<j\le N}(y_j-y_i)^\beta\prod_{i=1}^N w(y_i)$ on ordered
configurations $y_1<\cdots<y_N$ in $I$. Let $f$ be a complex-valued
$C^1$ function on $\overline I$ vanishing at every finite endpoint of $I$, and
define $\mathcal D_f:=p^{-1}\sum_{i=1}^N\partial_{y_i}\bigl(f(y_i)p\bigr)$.
Then
\begin{equation}\label{eq:pair-ward}
 \mathcal D_f
 =\sum_{i=1}^N\left(f'(y_i)+f(y_i)\frac{w'(y_i)}{w(y_i)}\right)
   +\beta\sum_{1\le i<j\le N}\frac{f(y_j)-f(y_i)}{y_j-y_i}.
\end{equation}
If $F$ is a complex-valued $C^1$ function on $\overline I^N$ and, when $I$ is
unbounded, $f$, $f'$, $F$, and each $\partial_{y_i}F$ grow at most polynomially
at infinity, then
\begin{equation}\label{eq:common-ward}
 \E_p[F\mathcal D_f]=-\E_p\sum_{i=1}^N f(y_i)\partial_{y_i}F .
\end{equation}
\end{Lemma}

\begin{proof}
For~\eqref{eq:pair-ward}, we expand $\partial_{y_i}\log p$ and symmetrize
the pair sum. By the definition of $\mathcal D_f$ and the product rule,
\[
 \sum_{i=1}^N\partial_{y_i}\bigl(Ff(y_i)p\bigr)
 =\left(F\mathcal D_f+\sum_{i=1}^N f(y_i)\,\partial_{y_i}F\right)p.
\]
Under our assumptions, every term above is integrable on
$\{y_1<\cdots<y_N,\ y_i\in I\}$. Writing $y_0$ and $y_{N+1}$ for the possibly
infinite left and right endpoints of $I$, we have for each $i$,
\[
 \int_{y_{i-1}}^{y_{i+1}}\partial_{y_i}\bigl(Ff(y_i)p\bigr)\,\dd y_i
 =\bigl[Ff(y_i)p\bigr]_{y_{i-1}}^{y_{i+1}}=0,
\]
since $Ff(y_i)p$ vanishes at adjacent particles and at the endpoints of $I$.
By Fubini's theorem, the left-hand side of the product-rule identity integrates
to zero over $\{y_1<\cdots<y_N,\ y_i\in I\}$, proving~\eqref{eq:common-ward}.
\end{proof}

\begin{Lemma}\label{lem:circular-ward}
Fix $\beta>0$ and an integer $N\ge 1$. For $t_j=e^{i\theta_j}$ with
$\boldsymbol\theta=(\theta_1,\ldots,\theta_N)\in[0,2\pi)^N$, let $p$ denote
the unweighted circular $\beta$-ensemble joint angular probability density,
proportional to $\prod_{1\le j<l\le N}|t_j-t_l|^\beta$. For a test function
$f$ holomorphic on an open neighborhood of the subset of the unit circle under
consideration, define its angular divergence
$\mathcal D_f:=p^{-1}\sum_{j=1}^N\partial_{\theta_j}\bigl(f(t_j)p\bigr)$ for
distinct particles; then $\mathcal D_f$ extends continuously across the
diagonals by
\begin{equation}\label{eq:circular-divergence}
 \mathcal D_f
 =i\sum_{j=1}^N t_j f'(t_j)
   +\frac{i\beta}{2}\sum_{1\le j<l\le N}(t_j+t_l)\frac{f(t_j)-f(t_l)}{t_j-t_l}.
\end{equation}
\begin{enumerate}
 \item[\emph{(i)}] If $f$ is holomorphic in a neighborhood of the unit circle
 and $F$ is smooth and $2\pi$-periodic in each angle, then under the
 full-circle expectation $\E$,
 \begin{equation}\label{eq:circular-ward}
  \E[F\mathcal D_f]=-\E\sum_{j=1}^N f(t_j)\partial_{\theta_j}F .
 \end{equation}
 \item[\emph{(ii)}] Fix $\phi\in(0,\pi)$. Let $\psi$ be a $\phi$-independent
 smooth positive function on an open neighborhood of the arc
 $\{e^{i\theta}:\phi\le\theta\le2\pi-\phi\}$ in the unit circle with
 $\psi(\bar t)=\psi(t)$. Denote by $p_\psi$ the probability density
 $Z(\phi)^{-1}p(\boldsymbol\theta)\prod_{j=1}^N\psi(t_j)$ on
 $[\phi,2\pi-\phi]^N$ and by $\E_\psi$ the corresponding expectation, where
 \[
  Z(\phi):=\int_{[\phi,2\pi-\phi]^N}p(\boldsymbol\theta)\prod_{j=1}^N\psi(t_j)\,\dd\boldsymbol\theta>0.
 \]
 If $f$ is holomorphic in a neighborhood of this arc and $f(e^{-i\phi})=0$,
 then
 \begin{equation}\label{eq:circular-boundary}
  \E_\psi\!\left[\mathcal D_f+\sum_{j=1}^N f(t_j)\,\partial_{\theta_j}\log\psi(t_j)\right]
  =\frac{f(e^{i\phi})}{2}\,\partial_\phi\log Z(\phi).
 \end{equation}
 If in addition $f(e^{i\phi})=0$ and $F$ is smooth on $[\phi,2\pi-\phi]^N$,
 then \eqref{eq:circular-ward} holds under $\E_\psi$ with $\mathcal D_f$
 replaced by $\mathcal D_f+\sum_{j=1}^N f(t_j)\,\partial_{\theta_j}\log\psi(t_j)$.
\end{enumerate}
\end{Lemma}

\begin{proof}
Since $\partial_{\theta_j}f(t_j)=it_j f'(t_j)$ and
$\cot((\theta_j-\theta_l)/2)=i(t_j+t_l)/(t_j-t_l)$, the product rule and
symmetrization of the pair sum give \eqref{eq:circular-divergence}. In
both~(i) and~(ii), $p$ vanishes on the diagonals, while its partial
derivatives have only locally integrable singularities of order
$|t_j-t_l|^{\beta-1}$ for $\beta>0$ on a compact domain; hence each
derivative term is integrable and integration by parts applies in each angle
$\theta_j$.

In~(i), the boundary terms at $0$ and $2\pi$ cancel by periodicity, proving
\eqref{eq:circular-ward}. In~(ii), each coordinate contributes equally to
$Z'(\phi)$ by permutation symmetry. The endpoint contributions agree since
$p$ is invariant under reflection and $\psi(\bar t)=\psi(t)$. Thus
\[
 N\int_{[\phi,2\pi-\phi]^{N-1}}p_\psi(\phi,\theta_2,\ldots,\theta_N)
  \,\dd\theta_2\cdots\dd\theta_N
 =-\frac12\partial_\phi\log Z(\phi).
\]
We integrate
\[
 \sum_{j=1}^N\partial_{\theta_j}(f(t_j)p_\psi)
 =\biggl(\mathcal D_f+\sum_{j=1}^N f(t_j)\,\partial_{\theta_j}\log\psi(t_j)\biggr)p_\psi
\]
over $[\phi,2\pi-\phi]^N$. Since $f(e^{-i\phi})=0$, only the boundary
term at $\theta_j=\phi$ remains, and \eqref{eq:circular-boundary} follows.
When $f(e^{i\phi})=f(e^{-i\phi})=0$, both boundary terms vanish in the
integral of $\sum_{j=1}^N\partial_{\theta_j}(Ff(t_j)p_\psi)$, which proves
the weighted form of \eqref{eq:circular-ward}.
\end{proof}

\subsection{Positive association and stochastic comparison}

We next recall positive association for the ordered particles of a
one-dimensional $\beta$-ensemble, used directly in
Sections~\ref{sec:hard-edge} and~\ref{sec:soft-edge} and through
Lemma~\ref{lem:external-comparison} below.

\begin{Lemma}\label{lem:association}
Fix $\beta>0$ and an integer $N\ge 1$. Let $I\subset\R$ be a nonempty open
interval, and let $w$ be a positive continuous weight on $I$ such that
$\prod_{1\le i<j\le N}(y_j-y_i)^\beta\prod_{i=1}^N w(y_i)$ is integrable on
$\Omega:=\{\mathbf y=(y_1,\ldots,y_N)\in I^N : y_1<\cdots<y_N\}$. Denote by $p$
the resulting probability density on $\Omega$. If real-valued functions
$A,B\in L^2(p)$ are both nondecreasing, or both nonincreasing, in each
coordinate on $\Omega$, then $\Cov_p(A,B)\ge 0$.
\end{Lemma}

\begin{proof}
Replacing $(A,B)$ by $(-A,-B)$ if necessary, we assume that $A$ and $B$ are
coordinatewise nondecreasing. Their truncations to $[-M,M]$ retain this
monotonicity and converge in $L^2(p)$ as $M\to\infty$. We may therefore
assume that $A$ and $B$ are bounded, and also nonnegative since adding
constants leaves $\Cov_p(A,B)$ unchanged.

Extend $p$, $pA$, $pB$, and $pAB$ by zero to $\R^N\setminus\Omega$. For
$\mathbf x=(x_1,\ldots,x_N)$ and $\mathbf y=(y_1,\ldots,y_N)$ in $\R^N$, write
$\mathbf x\vee\mathbf y$ and $\mathbf x\wedge\mathbf y$ for their
coordinatewise maximum and minimum; then $\Omega$ is closed under $\vee$ and
$\wedge$. We claim that for all $\mathbf x,\mathbf y\in\R^N$,
\[
 (pA)(\mathbf x)(pB)(\mathbf y)
 \le (pAB)(\mathbf x\vee\mathbf y)\,p(\mathbf x\wedge\mathbf y).
\]
Since the left-hand side vanishes outside $\Omega\times\Omega$, fix
$\mathbf x,\mathbf y\in\Omega$.

Following Baslingker, Krishnapur, and
Madiman~\cite[Theorem~8]{BKMAssociation}, we note that
$w(x_i)w(y_i)=w(x_i\vee y_i)\,w(x_i\wedge y_i)$ for each $i$, while for every
$1\le i<j\le N$,
\[
 (x_j-x_i)(y_j-y_i)
 \le (x_j\vee y_j-x_i\vee y_i)(x_j\wedge y_j-x_i\wedge y_i),
\]
since the right-hand side minus the left-hand side equals $0$ when
$(x_j-y_j)(x_i-y_i)\ge 0$ and $|x_j-y_j|\,|x_i-y_i|>0$ otherwise. Raising
each pair inequality to the power $\beta>0$ and multiplying over all pairs
and coordinates yields
$p(\mathbf x)p(\mathbf y)\le p(\mathbf x\vee\mathbf y)\,p(\mathbf x\wedge\mathbf y)$.

Next, set $\mathbf z=(z_1,\ldots,z_N):=\mathbf x\vee\mathbf y\in\Omega$ and
$\mathbf x^{(m)}:=(x_1,\ldots,x_m,z_{m+1},\ldots,z_N)$ for $0\le m\le N$.
Since $x_m\le z_m<z_{m+1}$ for $1\le m\le N-1$, each $\mathbf x^{(m)}$ lies
in $\Omega$, so
\[
 A(\mathbf x)=A(\mathbf x^{(N)})\le A(\mathbf x^{(N-1)})\le\cdots\le A(\mathbf x^{(0)})=A(\mathbf x\vee\mathbf y),
\]
and similarly $B(\mathbf y)\le B(\mathbf x\vee\mathbf y)$. Combining these
bounds with the density inequality proves the claim. Applying Karlin and
Rinott~\cite[Theorem~2.1]{KarlinRinott} to the nonnegative integrable
functions $pA$, $pB$, $pAB$, and $p$ on $\R^N$ then yields
$\E_p[A]\E_p[B]\le\E_p[AB]$, that is, $\Cov_p(A,B)\ge 0$.
\end{proof}

In Subsections~\ref{sec:soft-fixed-count} and~\ref{sec:bulk-fixed-count}
we use the following consequence of Lemma~\ref{lem:association} to compare
ensembles with and without fixed external particles.

\begin{Lemma}\label{lem:external-comparison}
Fix $\beta>0$, integers $n,k\ge1$, and a bounded open interval $I$ with a
positive continuous integrable weight $w$. Let $(X_1,\ldots,X_{n+k})$ have the
ordered density of Lemma~\ref{lem:association} on $I$ with weight $w$. For
$v_1,\ldots,v_k\in(\R\cup\{\infty\})\setminus\overline I$, let $Y$ have the
corresponding ordered $n$-particle density with weight
$w(y)\prod_{i=1}^k|v_i-y|^\beta$, where a factor with $v_i=\infty$ is
interpreted as $1$. Then for every bounded coordinatewise nondecreasing
function $A$ on the ordered $n$-particle configurations in $I$,
\[
 \E[A(X_1,\ldots,X_n)]
 \le\E[A(Y)]
 \le\E[A(X_{k+1},\ldots,X_{n+k})].
\]
\end{Lemma}

\begin{proof}
For the first inequality, fix $\boldsymbol\xi=(\xi_1,\ldots,\xi_k)$ with
$\xi_1<\cdots<\xi_k$ in $I$.
Conditioned on $(X_{n+1},\ldots,X_{n+k})=\boldsymbol\xi$, the particles
$(X_1,\ldots,X_n)$ have density on
$\{\mathbf y=(y_1,\ldots,y_n)\in I^n : y_1<\cdots<y_n\}$ proportional to
$\prod_{1\le j<l\le n}(y_l-y_j)^\beta\prod_{j=1}^n w(y_j)
\prod_{i=1}^k\prod_{j=1}^n(\xi_i-y_j)_+^\beta$, which is proportional to
$R(\mathbf y)$ times the density of $Y$, where
\[
 R(\mathbf y):=\prod_{i=1}^k\prod_{j=1}^n
 \left(\frac{(\xi_i-y_j)_+}{|v_i-y_j|}\right)^\beta,
\]
with $|v_i-y_j|$ replaced by $1$ when $v_i=\infty$.

For $y,\xi\in I$ and finite $v\notin\overline I$, we have
$\partial_y\bigl((\xi-y)/|v-y|\bigr)=-|v-\xi|/|v-y|^2<0$, while $\xi-y$ is
decreasing when $v=\infty$. Hence $R$ is coordinatewise nonincreasing on $\{y_1<\cdots<y_n,\ y_j\in I\}$,
and since $I$ is bounded and every finite $v_i$ lies outside $\overline I$,
it is also bounded there. Applying
Lemma~\ref{lem:association} to $(A,-R)$ under the law of $Y$ gives
\[
 \E\bigl[A(X_1,\ldots,X_n)\mid (X_{n+1},\ldots,X_{n+k})=\boldsymbol\xi\bigr]
 =\frac{\E[A(Y)R(Y)]}{\E[R(Y)]}
 \le\E[A(Y)],
\]
and the first inequality follows on averaging over $(X_{n+1},\ldots,X_{n+k})$.

For the second inequality, conditioning instead on
$(X_1,\ldots,X_k)=\boldsymbol\xi$ replaces $R(\mathbf y)$ by
\[
 \prod_{i=1}^k\prod_{j=1}^n
 \left(\frac{(y_j-\xi_i)_+}{|v_i-y_j|}\right)^\beta,
\]
which is bounded and coordinatewise nondecreasing on
$\{y_1<\cdots<y_n,\ y_j\in I\}$. Applying Lemma~\ref{lem:association} under
the law of $Y$ and taking expectations over $(X_1,\ldots,X_k)$ completes the
proof.
\end{proof}

\section{Large-gap asymptotics at the hard edge}\label{sec:hard-edge}
\subsection{Shifted moment representation and Ward identity}\label{sec:hard-ward}

For any integer $N\ge 1$, $\alpha>-1$, and $s\ge 0$, define
$H_\alpha^{(N)}(s):=\Prob(4N\lambda_{\min}>s)$ under the $N$-particle Laguerre
$\beta$-ensemble~\eqref{eq:density} with exponent $\alpha$. For $h>0$, let
$\nu_{N,h}$ be the probability law on
$\{\mathbf y=(y_1,\ldots,y_N)\in(0,\infty)^N : y_1<\cdots<y_N\}$ given by
\begin{equation}\label{eq:def-nu-h}
 \dd\nu_{N,h}(\mathbf y)
 \propto\prod_{1\le i<j\le N}(y_j-y_i)^\beta
        \prod_{i=1}^N e^{-2\beta Nhy_i}\,\dd\mathbf y;
\end{equation}
we take $h=1$ in this section and general $h>0$ in Section~\ref{sec:soft-edge}.
Throughout the rest of this section, fix $\alpha>-1$. For $t\ge 0$, define
\begin{equation}\label{eq:def-MN}
 M_N(\alpha,t):=\E_{\nu_{N,1}}\!\left[\prod_{i=1}^N(t+y_i)^\alpha\right].
\end{equation}
By Forrester~\cite[\S~4.2, Lemma~1]{ForresterHard}, we have
\begin{equation}\label{eq:hard-reference}
 H_\alpha^{(N)}(s)=e^{-\beta s/8}
                  \frac{M_N\bigl(\alpha,s/(16N^2)\bigr)}{M_N(\alpha,0)} .
\end{equation}

For $t>0$, define the tilted expectation $\E_t$ on $\{0<y_1<\cdots<y_N\}$ by
\[
 \E_t[F]
 :=\frac{1}{M_N(\alpha,t)}\,
   \E_{\nu_{N,1}}\!\left[F\prod_{i=1}^N(t+y_i)^\alpha\right],
\]
and set
\[
 Y_t:=\sum_{i=1}^N\frac{t}{t+y_i},\qquad
 m_t:=\E_t[Y_t],\qquad
 Z_t:=\sum_{i=1}^N\left(\frac{t}{t+y_i}\right)^2.
\]
Differentiating \eqref{eq:def-MN} with respect to $t$ yields
\[
 \partial_t\log M_N(\alpha,t)=\frac{\alpha m_t}{t}.
\]
We apply Lemma~\ref{lem:ward} on $(0,\infty)$ with weight
$(t+y)^\alpha e^{-2\beta Ny}$ and $f(y):=y/(t+y)$. Multiplying
\eqref{eq:pair-ward} by $t$, we obtain
\[
 \begin{aligned}
 t\mathcal D_f
 &=Z_t+\alpha(Y_t-Z_t)-2\beta Nt(N-Y_t)+\tfrac{\beta}{2}(Y_t^2-Z_t)\\
 &=\tfrac{\beta}{2}Y_t^2+(2\beta Nt+\alpha)Y_t+\kappa_\alpha Z_t-2\beta N^2t,
 \end{aligned}
\]
where $\kappa_\alpha:=1-\alpha-\beta/2$. By \eqref{eq:common-ward}
with $F=1$, the left-hand side has mean zero. Thus
\begin{equation}\label{eq:hard-ward-mean}
 \frac{\beta}{2}\E_t[Y_t^2]+(2\beta Nt+\alpha)m_t+\kappa_\alpha\E_t[Z_t]=2\beta N^2t .
\end{equation}

\subsection{Mean and variance bounds}

\begin{Lemma}\label{lem:hard-mean-variance}
Fix $\beta>0$ and $\alpha>-1$, and let $Y_t$ and $m_t$ be as in
Subsection~\ref{sec:hard-ward}. There exist constants $K,C>0$ such that for
every integer $N\ge1$ and every $t>0$ with $N\sqrt t\ge K$,
\[
 |m_t-\overline m(t)|\le C,\qquad
 \Var_t(Y_t)\le\frac{4}{\beta},
\]
where $\overline m(t):=2N\bigl(\sqrt{t(t+1)}-t\bigr)$.
\end{Lemma}

\begin{proof}
Taking $F=Y_t-m_t$ in \eqref{eq:common-ward} with $f(y)=y/(t+y)$ and
multiplying by $t$ gives
\begin{equation}\label{eq:hard-ward-centered}
 \frac{\beta}{2}\Cov_t(Y_t^2,Y_t)+(2\beta Nt+\alpha)\Var_t(Y_t)
   +\kappa_\alpha\Cov_t(Y_t,Z_t)
 =\E_t\!\left[\sum_{i=1}^N\frac{t^2y_i}{(t+y_i)^3}\right]\le m_t .
\end{equation}
To bound the mixed covariance, we apply Lemma~\ref{lem:association} to the
pairs $(Y_t,Z_t)$ and $(Y_t,2Y_t-Z_t)$. All three functions are coordinatewise
nonincreasing, with $\partial_{y_i}(2Y_t-Z_t)=-2ty_i/(t+y_i)^3<0$. Thus
\begin{equation}\label{eq:association-hard}
 0\le\Cov_t(Y_t,Z_t)\le 2\Var_t(Y_t).
\end{equation}
For the other covariance, since $Y_t>0$ and hence $m_t>0$, the Cauchy--Schwarz
inequality implies $m_t\E_t[Y_t^3]\ge(\E_t[Y_t^2])^2$, so
\[
 \Cov_t(Y_t^2,Y_t)
 \ge\frac{(\E_t[Y_t^2])^2}{m_t}-m_t\E_t[Y_t^2]
 =\frac{\E_t[Y_t^2]}{m_t}\Var_t(Y_t).
\]
With this lower bound and \eqref{eq:association-hard}, the variance
in \eqref{eq:hard-ward-centered} satisfies
\begin{equation}\label{eq:hard-var-ineq}
 \bigl(\tfrac{\beta}{2}D_t-|\alpha|-2|\kappa_\alpha|\bigr)\Var_t(Y_t)\le m_t ,
\end{equation}
where $D_t:=\E_t[Y_t^2]/m_t+4Nt\ge m_t>0$. By \eqref{eq:hard-ward-mean} and
$0\le Z_t\le Y_t$,
\[
 2\beta N^2t
 =\tfrac{\beta}{2}m_t D_t+\alpha m_t+\kappa_\alpha\E_t[Z_t]
 \le m_t\bigl(\tfrac{\beta}{2}D_t+|\alpha|+|\kappa_\alpha|\bigr)
 \le D_t\bigl(\tfrac{\beta}{2}D_t+|\alpha|+|\kappa_\alpha|\bigr).
\]
Hence there exists $K>0$ such that
$\beta D_t\ge 4(|\alpha|+2|\kappa_\alpha|)$ whenever $N\sqrt t\ge K$.
In this range, by \eqref{eq:hard-var-ineq},
$\Var_t(Y_t)\le 4m_t/(\beta D_t)\le 4/\beta$.

For the mean, subtracting
$\tfrac{\beta}{2}\overline m(t)^2+2\beta Nt\,\overline m(t)=2\beta N^2t$
from \eqref{eq:hard-ward-mean} leaves
\[
 \frac{\beta}{2}\bigl(m_t+\overline m(t)+4Nt\bigr)\bigl(m_t-\overline m(t)\bigr)
 =-\frac{\beta}{2}\Var_t(Y_t)-\alpha m_t-\kappa_\alpha\E_t[Z_t] .
\]
Since $\Var_t(Y_t)\le 4/\beta$, $0\le Z_t\le Y_t$, and
$\overline m(t)+4Nt\ge 2N\sqrt t$,
\[
 |m_t-\overline m(t)|
 \le\frac{4+2(|\alpha|+|\kappa_\alpha|)m_t}{\beta\bigl(m_t+\overline m(t)+4Nt\bigr)}
 \le\frac{2}{\beta N\sqrt t}+\frac{2(|\alpha|+|\kappa_\alpha|)}{\beta}
 \le C
\]
for all $N\sqrt t\ge K$.
\end{proof}

\subsection{Proof of the hard-edge gap asymptotics}

We use Lemma~\ref{lem:hard-mean-variance} to bound the remainder in
the expansion of $\log M_N(\alpha,t)$ uniformly for $N\sqrt t\ge K$.
Forrester~\cite[\S~4.2]{ForresterHard} derived the expansion formally
for fixed $t$.

\begin{proposition}\label{prop:hard-log-moment}
Fix $\beta>0$ and $\alpha>-1$, and let $K>0$ be as in
Lemma~\ref{lem:hard-mean-variance}. Uniformly for all integers $N\ge1$ and all
$t>0$ with $N\sqrt t\ge K$,
\begin{equation}\label{eq:hard-log-moment}
 \log M_N(\alpha,t)
   =\Phi_N(t)+O\bigl((N\sqrt t)^{-1}\bigr),
\end{equation}
where $\kappa_\alpha=1-\alpha-\beta/2$ and, for $N\ge1$ and $t>0$,
\[
 \begin{aligned}
 \Phi_N(t)
 :={}&2\alpha N\left[\sqrt{t(t+1)}-t+\operatorname{arsinh}\sqrt t
                    -\log 2-\tfrac12\right]\\
    &+\frac{\alpha \kappa_\alpha}{2\beta}\log(1+t^{-1})
     +\frac{2\alpha^2}{\beta}\log\left(\frac{1+\sqrt{1+t^{-1}}}{2}\right).
 \end{aligned}
\]
\end{proposition}

\begin{proof}
Define $\Delta(t):=(m_t-\overline m(t))/t$, so that
$\partial_t\log M_N(\alpha,t)=\alpha\bigl(\overline m(t)/t+\Delta(t)\bigr)$. To
eliminate $\E_t[Z_t]$ from \eqref{eq:hard-ward-mean}, we differentiate
\[
 \frac{m_t}{t}
 =\frac{1}{M_N(\alpha,t)}\,
  \E_{\nu_{N,1}}\!\left[\left(\sum_{i=1}^N\frac{1}{t+y_i}\right)
                    \prod_{i=1}^N(t+y_i)^\alpha\right]
\]
with respect to $t$, obtaining
\[
 \partial_t\!\left(\frac{m_t}{t}\right)
 =-\frac{\E_t[Z_t]}{t^2}+\frac{\alpha\Var_t(Y_t)}{t^2},
\]
and hence
\[
 \E_t[Z_t]
 =\alpha\Var_t(Y_t)-t^2\partial_t\!\left(\frac{\overline m(t)}{t}\right)-t^2\Delta'(t).
\]
We divide \eqref{eq:hard-ward-mean} by $t$ and substitute for $\E_t[Z_t]$.
Subtracting $\tfrac{\beta}{2}\overline m(t)^2/t+2\beta N\overline m(t)=2\beta N^2$
leaves
\begin{equation}\label{eq:hard-correction}
 \begin{aligned}
 &2\beta N\sqrt{t(t+1)}\,\Delta(t)
  -\kappa_\alpha t\,\partial_t\!\left(\frac{\overline m(t)}{t}\right)
  +\frac{\alpha\overline m(t)}{t}\\
 &\qquad=\kappa_\alpha t\Delta'(t)-\frac{\beta}{2}t\Delta(t)^2-\alpha\Delta(t)
  -\frac{\beta/2+\alpha\kappa_\alpha}{t}\Var_t(Y_t).
 \end{aligned}
\end{equation}

Differentiating $\Phi_N(t)$ gives
\[
 \Phi_N'(t)
 =\frac{\alpha\overline m(t)}{t}
  -\frac{\alpha^2}{\beta}\left(\frac1t-\frac1{\sqrt{t(t+1)}}\right)
  -\frac{\alpha\kappa_\alpha}{2\beta t(t+1)}
 =\frac{\alpha\overline m(t)}{t}
  +\alpha\,\frac{\kappa_\alpha t\,\partial_t(\overline m(t)/t)-\alpha\overline m(t)/t}
                {2\beta N\sqrt{t(t+1)}}.
\]
For fixed $N$, as $t\to\infty$ we have $\Phi_N(t)-\alpha N\log t\to0$ and, by
dominated convergence,
\[
 t^{-N\alpha}M_N(\alpha,t)
 =\E_{\nu_{N,1}}\!\left[\prod_{i=1}^N\left(1+\frac{y_i}{t}\right)^\alpha\right]
 \longrightarrow 1,
\]
so $\log M_N(\alpha,t)-\Phi_N(t)\to0$.

We multiply \eqref{eq:hard-correction} at $u>0$ by
$\alpha/\bigl(2\beta N\sqrt{u(u+1)}\bigr)$. In view of the formula for
$\Phi_N'(u)$,
\[
 \begin{aligned}
 &\partial_u\bigl(\log M_N(\alpha,u)-\Phi_N(u)\bigr)\\
 &\quad=\frac{\alpha}{2\beta N\sqrt{u(u+1)}}
  \left(\kappa_\alpha u\Delta'(u)-\frac{\beta}{2}u\Delta(u)^2-\alpha\Delta(u)
        -\frac{\beta/2+\alpha\kappa_\alpha}{u}\Var_u(Y_u)\right).
 \end{aligned}
\]
For $N\sqrt t\ge K$ and $u\ge t$, Lemma~\ref{lem:hard-mean-variance}
ensures that $\Delta(u)=O(u^{-1})$ and $\Var_u(Y_u)\le 4/\beta$.
The last three terms in
parentheses contribute $O((Nu^{3/2})^{-1})$ after division by
$2\beta N\sqrt{u(u+1)}$, while
$\Delta(u)\,\partial_u\sqrt{u/(u+1)}
=\Delta(u)/(2\sqrt u\,(u+1)^{3/2})=O(u^{-3/2})$.
We integrate over $[t,U]$, integrating
$\sqrt{u/(u+1)}\,\Delta'(u)$ by parts. Both boundary terms at $U$ vanish
as $U\to\infty$, so
\[
 \bigl|\log M_N(\alpha,t)-\Phi_N(t)\bigr|
 \le\frac{|\alpha\kappa_\alpha|}{2\beta N}\sqrt{\frac{t}{t+1}}\,|\Delta(t)|
    +C\int_t^\infty\frac{\dd u}{Nu^{3/2}}
 =O\bigl((N\sqrt t)^{-1}\bigr).
\]
\end{proof}

For the denominator in \eqref{eq:hard-reference}, we set
$y_i=\lambda_i/(4N)$ in \eqref{eq:def-nu-h}--\eqref{eq:def-MN}.
By \eqref{eq:selberg-laguerre} as in~\cite[(4.11)]{ForresterHard} and
repeated use of \eqref{eq:barnes-shift},
\begin{align*}
 M_N(\alpha,0)^{-1}
 &=(4N)^{N\alpha}\frac{Z_{N,0}}{Z_{N,\alpha}}
  =(2\beta N)^{N\alpha}
   \prod_{j=0}^{N-1}\frac{\Gamma(1+j\beta/2)}{\Gamma(1+\alpha+j\beta/2)}\\
 &=(4N)^{N\alpha}
 \frac{\Gamma_2(\tau\mid1,\tau)}{\Gamma_2((1+\alpha)\tau\mid1,\tau)}
 \frac{\Gamma_2(N+(1+\alpha)\tau\mid1,\tau)}{\Gamma_2(N+\tau\mid1,\tau)} .
\end{align*}
Applying \eqref{eq:barnes-large} to the two Barnes double gamma functions
with $N$-dependent arguments, we find
\[
 \log M_N(\alpha,0)^{-1}
 =\alpha N(2\log2+1)-\frac{\alpha(\alpha+1-\beta/2)}{\beta}\log N
  +\log\frac{\Gamma_2(\tau\mid1,\tau)}{\Gamma_2((1+\alpha)\tau\mid1,\tau)}
  +o_N(1).
\]

For $s\ge16K^2$ and $t=s/(16N^2)$, the remainder in \eqref{eq:hard-log-moment}
is $O(s^{-1/2})$ uniformly in $N\ge1$ and $s$. Expanding $\Phi_N(t)$ at
fixed $s$ as $N\to\infty$ gives
\[
 \begin{aligned}
 \log M_N(\alpha,t)
 ={}&-\alpha N(2\log2+1)+\frac{\alpha(\alpha+1-\beta/2)}{\beta}\log N
     +\alpha\sqrt s-\frac{\alpha(\alpha+1-\beta/2)}{2\beta}\log s\\
    &+\alpha(2/\beta-1)\log2+O(s^{-1/2})+o_N(1).
 \end{aligned}
\]
When we add this expansion to that of $\log M_N(\alpha,0)^{-1}$, the $N$
and $\log N$ terms cancel. Hence by
\eqref{eq:hard-reference}, with $C_\alpha$ as in \eqref{eq:constant-hard},
\[
 \log H_\alpha^{(N)}(s)
 =-\frac{\beta}{8}s+\alpha\sqrt s-\frac{\alpha(\alpha+1-\beta/2)}{2\beta}\log s
  +\log C_\alpha+O(s^{-1/2})+o_N(1).
\]
Since the $O(s^{-1/2})$ bound is uniform in $N$, we can let $N\to\infty$
using~\cite[Theorem~1]{RR} to conclude that
\[
 \log H_\alpha(s)
 =-\frac{\beta}{8}s+\alpha\sqrt s-\frac{\alpha(\alpha+1-\beta/2)}{2\beta}\log s
  +\log C_\alpha+O(s^{-1/2})
\]
at every continuity point $s\ge16K^2$ of $H_\alpha$. By monotonicity
and density of the continuity points, this holds for all $s>16K^2$,
proving \eqref{eq:tail-hard}.

\subsection{Fixed counts and conditional positions at the hard edge}\label{sec:hard-fixed-count}

Fix an integer $k\ge1$. For $s>0$ and $N>k$, order the eigenvalues in
\eqref{eq:density} as $\lambda_{(1)}<\cdots<\lambda_{(N)}$. Let $\sigma$ be a
uniform permutation of $\{1,\ldots,k\}$ independent of the eigenvalues, and define
$\mathbf u_N:=(4N\lambda_{(\sigma(1))}/\sqrt s,\ldots,4N\lambda_{(\sigma(k))}/\sqrt s)$.
For $\mathbf u=(u_1,\ldots,u_k)\in(0,\sqrt s]^k$, integrating out the $N-k$
largest eigenvalues in \eqref{eq:density} gives
\[
 \Prob\bigl(4N\lambda_{(k)}\le s<4N\lambda_{(k+1)},\ \mathbf u_N\in\dd\mathbf u\bigr)
 =\frac{\binom{N}{k}}{Z_{N,\alpha}}
  \left(\frac{\sqrt s}{4N}\right)^{d_k}
  w(\mathbf u)\,e^{-\beta\sqrt s\,T/(8N)}\,I_{N,s}(\mathbf u)\,\dd\mathbf u,
\]
where $T:=\sum_{i=1}^k u_i$,
\[
 w(\mathbf u):=\prod_{1\le i<j\le k}|u_j-u_i|^\beta\prod_{i=1}^k u_i^\alpha,
 \qquad
 d_k:=k(1+\alpha)+\tfrac{\beta}{2}k(k-1),
\]
and, for $\mathbf u\in[0,\sqrt s]^k$,
\[
 I_{N,s}(\mathbf u)
 :=\int_{(s/(4N),\infty)^{N-k}}
   \prod_{1\le j<l\le N-k}|\lambda_l-\lambda_j|^\beta
   \prod_{j=1}^{N-k}\left[\lambda_j^\alpha e^{-\beta\lambda_j/2}
     \prod_{i=1}^k\left(\lambda_j-\frac{\sqrt s\,u_i}{4N}\right)^\beta\right]
   \dd\boldsymbol\lambda .
\]
At $\mathbf u=\mathbf 0$,
$I_{N,s}(\mathbf 0)=Z_{N-k,\alpha+\beta k}H_{\alpha+\beta k}^{(N-k)}\bigl((N-k)s/N\bigr)>0$.
Define $R_{N,s}(\mathbf u):=I_{N,s}(\mathbf u)/I_{N,s}(\mathbf 0)$ on
$(0,\sqrt s]^k$, extended by $0$ outside $(0,\sqrt s]^k$. Then, on
$(0,\infty)^k$,
\[
 \frac{\Prob\bigl(4N\lambda_{(k)}\le s<4N\lambda_{(k+1)},\ \mathbf u_N\in\dd\mathbf u\bigr)}
      {H_\alpha^{(N)}(s)K_{N,s}}
 =f_{N,s}(\mathbf u)\,\dd\mathbf u,
\]
where
$f_{N,s}(\mathbf u):=w(\mathbf u)\,e^{-\beta\sqrt{s}\,T/(8N)}\,R_{N,s}(\mathbf u)$
and
\begin{equation}\label{eq:hard-sector-origin}
 K_{N,s}:=s^{d_k/2}\binom Nk(4N)^{-d_k}
          \frac{Z_{N-k,\alpha+\beta k}}{Z_{N,\alpha}}
          \frac{H_{\alpha+\beta k}^{(N-k)}\bigl((N-k)s/N\bigr)}{H_\alpha^{(N)}(s)} .
\end{equation}

For $b>-1$ and $v>0$, define the $(N-k)$-particle tilted expectation
$\E_{b,v}$ on $\{0<y_1<\cdots<y_{N-k}\}$ by
\[
 \E_{b,v}[F]
 :=\frac{1}{M_{N-k}(b,v)}\,
   \E_{\nu_{N-k,1}}\!\left[F\prod_{j=1}^{N-k}(v+y_j)^b\right].
\]
Set $v_0:=s/\bigl(16(N-k)N\bigr)$ and $U_j:=v_0/(v_0+y_j)$.
In the exterior integrals we substitute $\lambda_j=s/(4N)+4(N-k)y_j$.
Then for $\mathbf u\in(0,\sqrt s]^k$,
\[
 R_{N,s}(\mathbf u)
 =\frac{I_{N,s}(\mathbf u)}{I_{N,s}(\mathbf 0)}
 =\E_{\alpha+\beta k,v_0}[G],
 \qquad
 G:=\prod_{i=1}^k\prod_{j=1}^{N-k}\left(1-\frac{u_i}{\sqrt s}U_j\right)^\beta.
\]

We claim that for all sufficiently large $s$ and all $N\ge\max(s,2k)$,
\begin{equation}\label{eq:hard-l1-approx}
 \int_{(0,\infty)^k}\bigl|f_{N,s}(\mathbf u)-w(\mathbf u)e^{-\beta T/2}\bigr|\,\dd\mathbf u
 \le Cs^{-1/2}.
\end{equation}

Fix $N\ge\max(s,2k)$. For large $s$,
$(N-k)\sqrt{v_0}=\tfrac14\sqrt{(1-k/N)s}\ge\sqrt s/(4\sqrt 2)$,
so Lemma~\ref{lem:hard-mean-variance} applies with $N-k$ particles and
exponent $\alpha+\beta k$. In particular,
\[
 \E_{\alpha+\beta k,v_0}\!\left[\sum_{j=1}^{N-k} U_j\right]
 =2(N-k)\bigl(\sqrt{v_0(v_0+1)}-v_0\bigr)+O(1),
 \qquad
 \Var_{\alpha+\beta k,v_0}\!\left(\sum_{j=1}^{N-k} U_j\right)=O(1).
\]
Since $N\ge s$,
\[
 2(N-k)v_0=\frac{s}{8N}\le\frac18,
 \qquad
 2(N-k)\sqrt{v_0}=\frac12\sqrt{s\left(1-\frac{k}{N}\right)}
 =\frac{\sqrt s}{2}+O(1),
\]
which, together with
$|\sqrt{v_0(v_0+1)}-v_0-\sqrt{v_0}|\le v_0$, implies
$\bigl\|\sum_{j=1}^{N-k} U_j-\sqrt s/2\bigr\|_{2,\alpha+\beta k,v_0}=O(1)$
and $\bigl\|\sum_{j=1}^{N-k} U_j\bigr\|_{2,\alpha+\beta k,v_0}\le C\sqrt s$.
For $\max_{1\le i\le k} u_i\le\sqrt s/2$, each $u_i/\sqrt s$ lies in
$(0,1/2]$ and $0<U_j<1$. Expanding $\log\bigl(1-(u_i/\sqrt s)U_j\bigr)$
and bounding $U_j^2$ by $U_j$, we find
\[
 \log G+\tfrac{\beta}{2}T
 =-\frac{\beta T}{\sqrt s}\!\left(\sum_{j=1}^{N-k} U_j-\frac{\sqrt s}{2}\right)
  +O\!\left(\frac{T^2}{s}\sum_{j=1}^{N-k} U_j\right),
\]
and hence
\[
 \|\log G+\tfrac{\beta}{2}T\|_{2,\alpha+\beta k,v_0}
 \le\frac{C}{\sqrt s}(T+T^2).
\]

Next we bound $R_{N,s}(\mathbf u)$ exponentially on $(0,\sqrt{s}]^k$. Set
$\tilde\alpha:=\alpha+\beta k+1$. Since both $G$ and
$\prod_{j=1}^{N-k}(v_0+y_j)$ are nondecreasing in each $y_j$,
Lemma~\ref{lem:association} under $\E_{\alpha+\beta k,v_0}$ gives
$\E_{\alpha+\beta k,v_0}[G]\le\E_{\tilde\alpha,v_0}[G]$.
By the weighted arithmetic--geometric mean inequality, for each
$j=1,\ldots,N-k$,
\[
 (v_0+y_j)^{\tilde\alpha}\prod_{i=1}^k\left(1-\frac{u_i}{\sqrt s}U_j\right)^\beta
 =(v_0+y_j)^{\alpha+1}\prod_{i=1}^k\left(\left(1-\frac{u_i}{\sqrt s}\right)v_0+y_j\right)^\beta
 \le\bigl((1-\delta)v_0+y_j\bigr)^{\tilde\alpha},
\]
where $\delta:=\beta T/(\tilde\alpha\sqrt s)$ satisfies
$0<\delta\le\beta k/\tilde\alpha<1$ on $(0,\sqrt s]^k$.
We multiply these inequalities over $j=1,\ldots,N-k$ and integrate
against $\nu_{N-k,1}$. In terms of the shifted moments,
\[
 \E_{\tilde\alpha,v_0}[G]
 =\frac{1}{M_{N-k}(\tilde\alpha,v_0)}\,
  \E_{\nu_{N-k,1}}\!\left[G\prod_{j=1}^{N-k}(v_0+y_j)^{\tilde\alpha}\right]
 \le\frac{M_{N-k}(\tilde\alpha,(1-\delta)v_0)}{M_{N-k}(\tilde\alpha,v_0)}.
\]
Since $1-\delta\ge(\alpha+1)/\tilde\alpha>0$, the mean estimate in
Lemma~\ref{lem:hard-mean-variance} applies throughout
$[(1-\delta)v_0,v_0]$ for all sufficiently large $s$. On this interval,
\[
 \partial_v\log M_{N-k}(\tilde\alpha,v)
 =\frac{\tilde\alpha}{v}\,\E_{\tilde\alpha,v}\!\left[\sum_{j=1}^{N-k}\frac{v}{v+y_j}\right]
 \ge\frac{c(N-k)}{\sqrt v}.
\]
We integrate this bound over $[(1-\delta)v_0,v_0]$. Since
$2(1-\sqrt{1-\delta})\ge\delta$,
\[
 \begin{aligned}
 R_{N,s}(\mathbf u)
 &\le\frac{M_{N-k}(\tilde\alpha,(1-\delta)v_0)}{M_{N-k}(\tilde\alpha,v_0)}
 =\exp\!\left(-\int_{(1-\delta)v_0}^{v_0}\partial_v\log M_{N-k}(\tilde\alpha,v)\,\dd v\right)\\
 &\le e^{-c(N-k)\sqrt{v_0}\,\delta}\le e^{-cT}
 \end{aligned}
\]
for all sufficiently large $s$ and all $N\ge\max(s,2k)$; by the zero extension
outside $(0,\sqrt s]^k$, this bound holds on all of $(0,\infty)^k$.

Since $0\le G\le1$ and $R_{N,s}(\mathbf u)\le e^{-cT}$, we have
$\|G\|_{2,\alpha+\beta k,v_0}\le(\E_{\alpha+\beta k,v_0}[G])^{1/2}\le e^{-cT/2}$
on $(0,\sqrt s]^k$. When $\max_{1\le i\le k} u_i\le\sqrt s/2$,
$|G-e^{-\beta T/2}|\le(G+e^{-\beta T/2})|\log G+\tfrac{\beta}{2}T|$.
By Cauchy--Schwarz, for a smaller constant $c>0$,
\[
 |R_{N,s}(\mathbf u)-e^{-\beta T/2}|
 \le\bigl(\|G\|_{2,\alpha+\beta k,v_0}+e^{-\beta T/2}\bigr)
    \|\log G+\tfrac{\beta}{2}T\|_{2,\alpha+\beta k,v_0}
 \le\frac{C}{\sqrt s}(T+T^2)e^{-cT}.
\]
If $\max_{1\le i\le k} u_i>\sqrt s/2$, then $T>\sqrt s/2$, so
$|R_{N,s}(\mathbf u)-e^{-\beta T/2}|\le 2e^{-cT}\le 4s^{-1/2}Te^{-cT}$.
In both cases,
$|R_{N,s}(\mathbf u)-e^{-\beta T/2}|\le Cs^{-1/2}(T+T^2)e^{-cT}$
for all $\mathbf u\in(0,\infty)^k$. Since $N\ge s$, we also have
$|e^{-\beta\sqrt s\,T/(8N)}-1|\le\beta T/(8\sqrt s)$, and therefore
\[
 \begin{aligned}
 \bigl|f_{N,s}(\mathbf u)-w(\mathbf u)e^{-\beta T/2}\bigr|
 &\le w(\mathbf u)\Bigl(|e^{-\beta\sqrt s\,T/(8N)}-1|\,R_{N,s}(\mathbf u)
                       +|R_{N,s}(\mathbf u)-e^{-\beta T/2}|\Bigr)\\
 &\le\frac{C}{\sqrt s}(T+T^2)w(\mathbf u)e^{-cT}.
 \end{aligned}
\]
Integrating over $(0,\infty)^k$ proves \eqref{eq:hard-l1-approx}.

Let $0<\xi_1<\xi_2<\cdots$ denote the ordered particles of the limiting
hard-edge process. We next show that this process has no fixed atoms.

\begin{Lemma}\label{lem:hard-no-atom}
For every $\beta>0$, $\alpha>-1$, and $s>0$, the limiting hard-edge point
process almost surely has no particle at $s$.
\end{Lemma}

\begin{proof}
Order the eigenvalues in \eqref{eq:density} as
$\lambda_{(1)}<\cdots<\lambda_{(N)}$. The joint density of
$(\log(4N\lambda_{(i)}))_{i=1}^N$ on
$\{x_1<\cdots<x_N\}$ is proportional to
\[
 \prod_{1\le i<j\le N}(e^{x_j}-e^{x_i})^\beta
 \prod_{i=1}^N\exp\!\left((\alpha+1)x_i-\frac{\beta}{8N}e^{x_i}\right).
\]
This density is log-concave since
$\log(e^{x_j}-e^{x_i})=x_j+\log(1-e^{x_i-x_j})$ is concave on $\{x_i<x_j\}$.
Hence $\log(4N\lambda_{(i)})$ has a log-concave density for each
$1\le i\le N$ by Pr\'ekopa's theorem~\cite[Theorem~6]{Prekopa}.

Fix $i\ge1$. By~\cite[Theorem~1]{RR}, $4N\lambda_{(i)}\to\xi_i$ in law on
$(0,\infty)$ as $N\to\infty$ with $N\ge i$, so
$\log(4N\lambda_{(i)})\to\log\xi_i$ in law. The law of $\log\xi_i$ is therefore
log-concave~\cite[Proposition~3.6]{SaumardWellner}, and it is nondegenerate
since $\Prob(\xi_i>r)\ge H_\alpha(r)>0$ for all sufficiently large $r$ by
\eqref{eq:tail-hard}. By~\cite[Theorem~2.7]{SaumardWellner}, $\log\xi_i$
admits a Lebesgue density, whence $\Prob(\xi_i=s)=0$; taking the union over
$i\ge1$ proves the claim.
\end{proof}

For the ratio of partition functions in \eqref{eq:hard-sector-origin}, we
use Selberg's formula \eqref{eq:selberg-laguerre} in the form
\[
 \frac{Z_{N-k,\alpha+\beta k}}{Z_{N,\alpha}}
 =(\beta/2)^{d_k}
  \frac{\Gamma(1+\beta/2)^k}{\prod_{j=0}^{2k-1}\Gamma(1+\alpha+j\beta/2)}
  \prod_{j=0}^{k-1}
  \frac{\Gamma(1+\alpha+(N+j)\beta/2)}
       {\Gamma(1+(N-k+1+j)\beta/2)}.
\]
By Stirling's formula, the last product is asymptotic to
$(\beta N/2)^{d_k-k}$ as $N\to\infty$. This cancels the power of $N$
in $\binom{N}{k}(4N)^{-d_k}$, so
\begin{equation}\label{eq:hard-selberg-D}
 \gamma_k:=\lim_{N\to\infty}\binom{N}{k}(4N)^{-d_k}
    \frac{Z_{N-k,\alpha+\beta k}}{Z_{N,\alpha}}
  =\frac{4^{-d_k}(\beta/2)^{2d_k-k}\Gamma(1+\beta/2)^k}
        {k!\prod_{j=0}^{2k-1}\Gamma(1+\alpha+j\beta/2)} .
\end{equation}
By Lemma~\ref{lem:hard-no-atom}, $H_\alpha$ and $H_{\alpha+\beta k}$ are
continuous on $(0,\infty)$, whence $H_\alpha^{(N)}(s)\to H_\alpha(s)$ and,
by monotonicity, $H_{\alpha+\beta k}^{(N-k)}((N-k)s/N)\to H_{\alpha+\beta k}(s)$
as $N\to\infty$. Both limits are positive for large $s$ by \eqref{eq:tail-hard}.
Substitution of these limits and \eqref{eq:hard-selberg-D} into
\eqref{eq:hard-sector-origin} shows that
\[
 K_{N,s}\longrightarrow
 K_s:=\gamma_k s^{d_k/2}\frac{H_{\alpha+\beta k}(s)}{H_\alpha(s)}>0.
\]

For such $s$, set
$\mathbf u_\infty:=(\xi_{\sigma(1)}/\sqrt s,\ldots,\xi_{\sigma(k)}/\sqrt s)$
with the uniform permutation $\sigma$ above, and define the finite measure
$\mu_s$ on $(0,\infty)^k$ by
\[
 \mu_s(\dd\mathbf u)
 :=\frac{\Prob\bigl(\xi_k\le s<\xi_{k+1},\ \mathbf u_\infty\in\dd\mathbf u\bigr)}
        {H_\alpha(s)K_s},
 \qquad
 \mu_s((0,\infty)^k)=\frac{H_{\alpha,k}(s)}{H_\alpha(s)K_s}.
\]
By~\cite[Theorem~1]{RR},
$(4N\lambda_{(1)},\ldots,4N\lambda_{(k+1)})\to(\xi_1,\ldots,\xi_{k+1})$ in law
on $(0,\infty)^{k+1}$, so
\[
 (\mathbf u_N,4N\lambda_{(k)},4N\lambda_{(k+1)})
 \longrightarrow(\mathbf u_\infty,\xi_k,\xi_{k+1})
 \qquad\text{in law on }(0,\infty)^{k+2}.
\]
By Lemma~\ref{lem:hard-no-atom},
$\Prob(\xi_k=s)=\Prob(\xi_{k+1}=s)=0$, so the continuous mapping theorem
applies to the indicator of the count event. Since
$H_\alpha^{(N)}(s)K_{N,s}\to H_\alpha(s)K_s>0$, for every bounded continuous
$g$ on $(0,\infty)^k$,
\[
 \int_{(0,\infty)^k}g(\mathbf u)\,f_{N,s}(\mathbf u)\,\dd\mathbf u
 =\frac{\E\bigl[g(\mathbf u_N)\,\mathbf 1_{\{4N\lambda_{(k)}\le s<4N\lambda_{(k+1)}\}}\bigr]}
       {H_\alpha^{(N)}(s)K_{N,s}}
 \longrightarrow\int_{(0,\infty)^k}g(\mathbf u)\,\mu_s(\dd\mathbf u)
\]
as $N\to\infty$.

Define the $k$-particle Laguerre $\beta$-ensemble law $\Prob_{\mathrm L}$ on
$(0,\infty)^k$ by
\[
 \dd\Prob_{\mathrm L}(\mathbf u)
 :=Z_{k,\alpha}^{-1}w(\mathbf u)e^{-\beta T/2}\,\dd\mathbf u.
\]
By regularity of finite Borel measures, continuous $g$ on $(0,\infty)^k$
with $|g|\le1$ suffice in the definition of the total variation norm.
Taking the supremum after passing to the limit for each $g$, we deduce
from \eqref{eq:hard-l1-approx} that for all sufficiently large $s$,
\begin{equation}\label{eq:fixed-count-tv-limit}
 \|\mu_s-Z_{k,\alpha}\Prob_{\mathrm L}\|_{\mathrm{TV}}
 \le\liminf_{N\to\infty}\int_{(0,\infty)^k}
    \bigl|f_{N,s}(\mathbf u)-w(\mathbf u)e^{-\beta T/2}\bigr|\,\dd\mathbf u
 \le Cs^{-1/2}.
\end{equation}
In particular, $\mu_s((0,\infty)^k)=Z_{k,\alpha}+O(s^{-1/2})$.
By the definition of $\mu_s$,
\begin{equation}\label{eq:hard-count-ratio-Ks}
 \frac{H_{\alpha,k}(s)}{H_\alpha(s)}
 =K_s Z_{k,\alpha}\bigl(1+O(s^{-1/2})\bigr).
\end{equation}
The conditional law of $\mathbf u_\infty$ given $\{\xi_k\le s<\xi_{k+1}\}$
is $\mu_s/\mu_s((0,\infty)^k)$, and normalizing $\mu_s$ in
\eqref{eq:fixed-count-tv-limit} shows that
$\|\mu_s/\mu_s((0,\infty)^k)-\Prob_{\mathrm L}\|_{\mathrm{TV}}=O(s^{-1/2})$.

Iterating \eqref{eq:barnes-shift} in \eqref{eq:constant-hard} gives
\[
 \begin{aligned}
 \frac{C_{\alpha+\beta k}}{C_\alpha}
 &=2^{k(2-\beta)}
   \frac{\Gamma_2((1+\alpha)\tau\mid1,\tau)}
        {\Gamma_2((1+\alpha)\tau+2k\mid1,\tau)}\\
 &=2^{k(2-\beta)}(2\pi)^{-k}(\beta/2)^{-k-2k\alpha-\beta k(2k-1)/2}
   \prod_{j=0}^{2k-1}\Gamma(1+\alpha+j\beta/2).
 \end{aligned}
\]
The product of gamma functions cancels the corresponding denominator in
\eqref{eq:hard-selberg-D}, so
\[
 \gamma_k\frac{C_{\alpha+\beta k}}{C_\alpha}
 =\frac{4^{-k(\alpha+\beta k/2)}}{k!}
  \left(\frac{\Gamma(1+\beta/2)}{2\pi(\beta/2)^{\beta/2}}\right)^k .
\]
By \eqref{eq:tail-hard}, the exponent of $s$ in $K_s$ simplifies to
\[
 \frac{d_k}{2}
 -\frac{(\alpha+\beta k)(\alpha+\beta k+1-\beta/2)-\alpha(\alpha+1-\beta/2)}{2\beta}
 =-\frac{k(\alpha+\beta k/2)}{2},
\]
and therefore
\[
 K_s
 =\gamma_k\frac{C_{\alpha+\beta k}}{C_\alpha}\,
  s^{-k(\alpha+\beta k/2)/2}e^{\beta k\sqrt{s}}
  \bigl(1+O(s^{-1/2})\bigr).
\]
Substituting these formulas and \eqref{eq:selberg-laguerre} into
\eqref{eq:hard-count-ratio-Ks} yields
\[
 \frac{H_{\alpha,k}(s)}{H_\alpha(s)}
 =A_k
  \left(\prod_{j=0}^{k-1}\frac{\Gamma(1+\alpha+j\beta/2)}{\sqrt{2\pi}}\right)
  (2\beta\sqrt{s})^{-k(\alpha+\beta k/2)}e^{\beta k\sqrt{s}}
  \bigl(1+O(s^{-1/2})\bigr),
\]
completing the proof of the hard-edge part of Theorem~\ref{thm:fixed-count}.

\section{Large-gap asymptotics at the soft edge}\label{sec:soft-edge}

Since the limiting soft-edge process is independent of $\alpha>-1$, we take
$\alpha=0$ in the $N$-particle Laguerre law \eqref{eq:density} to prove the
soft-edge assertions of Theorems~\ref{thm:tails} and~\ref{thm:fixed-count}.
For $N\ge1$ and $0<q<1$, write $F_N(q):=\Prob(\lambda_{\max}\le4Nq)$.
At the soft-edge threshold $4Nq=4N-2^{4/3}N^{1/3}a$, we have
$N(1-q)^{3/2}=a^{3/2}/2$. We integrate the logarithmic derivative of $F_N$
up to this threshold, using the Selberg limit at $q\downarrow0$ to fix the
constant of integration and Proposition~\ref{prop:soft-pressure} near $q=1$.
The soft-edge asymptotics \eqref{eq:tail-soft} then follow from
\eqref{eq:soft} by letting $N\to\infty$ at fixed large $a$.

\subsection{Logarithmic derivative and Ward identities}\label{sec:soft-log-deriv}

Rescaling $\lambda_i=4Nqy_i$ maps $(0,4Nq]^N$ to $(0,1]^N$, and ordering the
variables gives
\[
 F_N(q)
 =\frac{N!(4Nq)^{D_N}}{Z_{N,0}}
  \int_{0<y_1<\cdots<y_N\le1}
  \prod_{1\le i<j\le N}(y_j-y_i)^\beta\prod_{i=1}^N e^{-2\beta Nqy_i}\,\dd\mathbf y,
\]
where $D_N:=N+\tfrac{\beta}{2}N(N-1)$. Let
$\mathcal E_1:=\{y_N\le1\}$. For $h>0$, define the conditional law
of the particles under $\nu_{N,h}$ in \eqref{eq:def-nu-h} by
\begin{equation}\label{eq:def-mu-h}
 \mu_{N,h}:=\nu_{N,h}(\,\cdot\mid\mathcal E_1).
\end{equation}
For $h=0$, we define $\mu_{N,0}$ directly by the density proportional to
$\prod_{i<j}(y_j-y_i)^\beta$ on $0<y_1<\cdots<y_N\le1$.
The rescaling above identifies $F_N(q)$ with $\nu_{N,q}(\mathcal E_1)$.
Logarithmic differentiation of the formula for $F_N(q)$ gives
\begin{equation}\label{eq:soft-regularized-deriv}
 \partial_q\log F_N(q)
 =\frac{D_N}{q}-2\beta N\,\E_{\mu_{N,q}}T ,
\end{equation}
where $T:=\sum_{i=1}^N y_i$.

To express $\E_{\mu_{N,q}}T$ through the resolvent, write
\[
 S(z):=\sum_{i=1}^N\frac{1}{z-y_i},\qquad
 s(z):=\frac{S(z)}{N},\qquad -S'(z)=\sum_{i=1}^N\frac{1}{(z-y_i)^2},
\]
and set $d(z):=z(z-1)$ and $u_q(z):=1+q-2qz$. We take the branch of
$\sqrt{d(z)}$ on $\mathbb C\setminus[0,1]$ that is positive for $z>1$.
For $0\le q\le1$, the constrained Wishart equilibrium density of
Vivo, Majumdar, and Bohigas~\cite{VMBWishart} for the potential $4qy$ on
$[0,1]$ and its Stieltjes transform are
\[
 \rho_q(y):=\frac{u_q(y)}{\pi\sqrt{y(1-y)}},\quad 0<y<1,
 \qquad m_q(z)=2q+\frac{u_q(z)}{\sqrt{d(z)}}.
\]
Indeed, $\rho_q$ has mass one and $\Re m_q(y+i0)=2q$ on $(0,1)$, so the
effective potential $4qy-2\int_0^1\log|y-x|\,\rho_q(x)\,\dd x$ is constant
there. For $0<q<1$, the zero $z_*:=(1+q)/(2q)$ of $u_q$ lies to the right
of $1$ and satisfies $m_q(z_*)=2q$. The relation
$d(z)(m_q(z)-2q)^2=u_q(z)^2$ leads us to define
\[
 Q(z):=d(z)\bigl(s(z)-2q\bigr)^2-u_q(z)^2 .
\]

As in Borot and Guionnet~\cite[proof of Theorem~3.1]{BGOneCut}, we apply
Lemma~\ref{lem:ward} under $\mu_{N,q}$ to $f_z(y):=y(1-y)/(z-y)$ for
$z\in\mathbb C\setminus[0,1]$. This function vanishes at both endpoints of
$[0,1]$. Substituting $f_z(y)=y+z-1-d(z)/(z-y)$ into \eqref{eq:pair-ward},
we complete the square in $S(z)-2Nq$ to write
\begin{equation}\label{eq:soft-square}
 \begin{aligned}
 \frac{2\mathcal D_{f_z}}{\beta}
 &=N^2-d(z)S(z)^2-4Nq\bigl(T+N(z-1)-d(z)S(z)\bigr)
   +(2/\beta-1)\bigl(N+d(z)S'(z)\bigr)\\
 &=-N^2 Q(z)-4Nq\bigl(T-N(\tfrac12-\tfrac q4)\bigr)
   +(2/\beta-1)\bigl(N+d(z)S'(z)\bigr).
 \end{aligned}
\end{equation}
At $z=z_*$, the linear term in $S-Nm_q$ vanishes since $u_q(z_*)=0$.
Taking expectations in \eqref{eq:soft-square} at this point and using
\eqref{eq:common-ward} with $F=1$ expresses $\E_{\mu_{N,q}}T$ in terms of
the resolvent. On substitution in \eqref{eq:soft-regularized-deriv},
the terms $(1-\beta/2)N/q$ cancel, leaving
\begin{equation}\label{eq:soft-pressure-from-resolvent}
 \partial_q\log F_N(q)
 =\frac{\beta N^2(1-q)^2}{2q}
  +\frac{\beta d(z_*)}{2q}\,
     \E_{\mu_{N,q}}\!\left[(S(z_*)-2Nq)^2-(2/\beta-1)S'(z_*)\right].
\end{equation}

To estimate the resolvent near $z_*$, we eliminate $T$ by differentiating
\eqref{eq:soft-square} in $z$. Since
$\partial_z\mathcal D_{f_z}=\mathcal D_{\partial_z f_z}$ and $\partial_z f_z$
vanishes at both endpoints, Lemma~\ref{lem:ward} applies.
For every complex-valued $C^1$ function $F$ on $[0,1]^N$,
\begin{equation}\label{eq:soft-derived-ward}
 \E_{\mu_{N,q}}[Q'(z)F]
 =\frac{2-\beta}{\beta N^2}\E_{\mu_{N,q}}[(dS')'(z)F]
  +\frac{2}{\beta N^2}\E_{\mu_{N,q}}
        \sum_i \partial_z f_z(y_i)\,\partial_{y_i}F .
\end{equation}

\subsection{Unrestricted and coarse conditioned bounds}

For coordinatewise nondecreasing functions, positive association bounds
expectations under $\mu_{N,q}$ between those under $\mu_{N,2-q}$ and
$\nu_{N,q}$. Under $\nu_{N,h}$ the variables $4Nhy_1,\ldots,4Nhy_N$ have the
law of the ordered eigenvalues in \eqref{eq:density} with $\alpha=0$.
The limiting empirical law of the
$y_i$ is the image of the Marchenko--Pastur law on $[0,4]$ under
$x\mapsto x/(4h)$, with support $[0,1/h]$ and Stieltjes transform
\[
 2h-\sqrt{B_h(z)},\qquad B_h(z):=4h^2-\frac{4h}{z},
\]
where $\Im\sqrt{B_h(z)}>0$ for $\Im z>0$. For $h=2-q$ the right endpoint
is below $1$, and $\nu_{N,2-q}(\mathcal E_1)\ge1/2$ in the regime below.
Fix $t_0>0$ as an upper bound on the distance scale $t$ from the wall.

\begin{Lemma}\label{lem:soft-free}
Fix a compact subset $\mathcal K\subset\{\Im\omega>0\}$. For $q\in(1/2,1)$,
$h\in\{q,2-q\}$, $1-q\le t\le t_0$, $z=1+t\omega$ with $\omega\in\mathcal K$,
$Nt^{3/2}\ge1$, and every fixed $r\ge1$,
\begin{equation}\label{eq:soft-free-resolvent}
 \left\|s(z)-\bigl(2h-\sqrt{B_h(z)}\bigr)\right\|_{r,\nu_{N,h}}
 \le \frac{C_{r,\mathcal K}}{Nt}.
\end{equation}
For all $N\ge1$, $q\in(1/2,1)$, and $h\in\{q,2-q\}$,
\begin{equation}\label{eq:soft-free-right-tail}
 \nu_{N,h}\{y_N\ge h^{-1}+u\}\le C e^{-cN^{2/3}u},\qquad u\ge0 .
\end{equation}
If $q$ is sufficiently close to $1$ and $N(1-q)^{3/2}$ is sufficiently
large, then $\nu_{N,2-q}(\mathcal E_1)\ge1/2$ and, for $h\in\{q,2-q\}$ and
every fixed $r\ge1$,
\begin{equation}\label{eq:soft-free-count}
 \bigl\|\#\{i:y_i>1\}\bigr\|_{r,\nu_{N,h}}\le C_r N(1-q)^{3/2}.
\end{equation}
\end{Lemma}

\begin{proof}
Since $|h-1|=1-q\le t\le t_0$ and $\omega\in\mathcal K$, we have
\[
 |z|\asymp1,\qquad
 \Im z\asymp t,\qquad
 |B_h(z)|=\left|\frac{4h(h-1+ht\omega)}{z}\right|\le Ct,\qquad
 \Im B_h(z)=\frac{4h\Im z}{|z|^2}\asymp t,
\]
whence $\Im\sqrt{B_h(z)}\ge c\sqrt t$. Define
$J:=\bigl((s(z)-2h)^2-B_h(z)\bigr)/t$ and $v_z(y):=y/(z-y)=z/(z-y)-1$.
Applying \eqref{eq:pair-ward} to $v_z$ under $\nu_{N,h}$ yields
\[
 \begin{aligned}
 \frac{2\mathcal D_{v_z}}{\beta}
 &=z\bigl(S(z)^2-(2/\beta-1)S'(z)\bigr)-4Nh\bigl(zS(z)-N\bigr)\\
 &=N^2z\bigl((s(z)-2h)^2-B_h(z)\bigr)-(2/\beta-1)zS'(z)
  =N^2ztJ-(2/\beta-1)zS'(z).
 \end{aligned}
\]
Since $v_z(0)=0$ and both $v_z$ and $v_z'$ are bounded on $[0,\infty)$,
\eqref{eq:common-ward} applies and takes the form
\begin{equation}\label{eq:soft-free-ward}
 \E_{\nu_{N,h}}[JF]
 =\frac{2-\beta}{\beta N^2t}\E_{\nu_{N,h}}[S'(z)F]
  -\frac{2}{\beta N^2zt}\E_{\nu_{N,h}}\sum_i v_z(y_i)\partial_{y_i}F .
\end{equation}
Take $F=\overline J|J|^{2m-2}$ for an integer $m\ge1$ as in
\cite[(2.13)]{BMP}. Since $(s(z)-2h)^2=tJ+B_h(z)$ and $|B_h(z)|\le Ct$,
we have $|s(z)-2h|\le C\sqrt t(1+|J|)^{1/2}$. In particular,
\[
 |S'(z)|\le\sum_i|z-y_i|^{-2}
 =-\frac{N\Im s(z)}{\Im z}\le \frac{CN}{\sqrt t}(1+|J|)^{1/2}.
\]
Since $\partial_{y_i}J=2(s(z)-2h)/(Nt(z-y_i)^2)$ and
$|v_z(y_i)|\le C/t$,
\[
 \sum_i|v_z(y_i)\partial_{y_i}J|
 \le\frac{C|s(z)-2h|}{Nt^2}\sum_i|z-y_i|^{-2}
 \le\frac{C}{t^2}(1+|J|).
\]
In \eqref{eq:soft-free-ward} we bound
$|\partial_{y_i}F|$ by $(2m-1)|J|^{2m-2}|\partial_{y_i}J|$ and apply
H\"older's inequality. Dividing by $\|J\|_{2m,\nu_{N,h}}^{2m-2}$
when $\|J\|_{2m,\nu_{N,h}}>0$, and noting that the bound is trivial
otherwise, we obtain
\[
 \|J\|_{2m,\nu_{N,h}}^2
 \le\frac{C_m(\|J\|_{2m,\nu_{N,h}}+\|J\|_{2m,\nu_{N,h}}^{3/2})}{Nt^{3/2}}
    +\frac{C_m(1+\|J\|_{2m,\nu_{N,h}})}{N^2t^3}.
\]
As $Nt^{3/2}\ge1$, Young's inequality gives $\|J\|_{2m,\nu_{N,h}}\le C_m/(Nt^{3/2})$.
In the factorization
$tJ=(s(z)-2h-\sqrt{B_h(z)})(s(z)-2h+\sqrt{B_h(z)})$,
the first factor has imaginary part at most $-c\sqrt t$ since
$\Im s(z)<0$ and $\Im\sqrt{B_h(z)}\ge c\sqrt t$. Thus
\[
 \bigl|s(z)-\bigl(2h-\sqrt{B_h(z)}\bigr)\bigr|
 =\frac{t|J|}{\bigl|s(z)-2h-\sqrt{B_h(z)}\bigr|}
 \le\frac{t|J|}{\Im\sqrt{B_h(z)}}
 \le C\sqrt t\,|J|.
\]
Taking $2m\ge r$ proves \eqref{eq:soft-free-resolvent}. In particular,
$\|s(z)-2h\|_{r,\nu_{N,h}}\le C_{r,\mathcal K}\sqrt t$, since
$|B_h(z)|\le Ct$ and $Nt^{3/2}\ge1$.

For the upper tail of $y_N$, write
\[
 \overline F_N(x):=\Prob\!\left(
   \frac{\lambda_{\max}-4N}{2^{4/3}N^{1/3}}\ge x\right),\qquad x\in\R.
\]
The ordered Laguerre density on the convex cone
$\{0<\lambda_{(1)}<\cdots<\lambda_{(N)}\}$ is log-concave, and the constraint
$\lambda_{(N)}\ge4N+2^{4/3}N^{1/3}x$ defines a half-space in
$(\lambda_{(1)},\ldots,\lambda_{(N)},x)$. By Pr\'ekopa's
theorem~\cite[Theorem~6]{Prekopa}, the upper tail function $\overline F_N$
is log-concave. The soft-edge limit~\eqref{eq:soft} at
$\alpha=0$ implies that $\overline F_N(-M)\ge3/4$ and $\overline F_N(M)\le1/4$
for some $M>0$ independent of $N$, enlarging $M$ for finitely many $N$ if
necessary. Concavity bounds the slope of $\log\overline F_N$ beyond $M$
by the chord slope on $[-M,M]$, which is at most $-(\log3)/(2M)$. Thus
$\overline F_N(x)\le Ce^{-cx}$ for $x\ge0$. With
$x=2^{2/3}hN^{2/3}u$ and $h\ge1/2$, this implies \eqref{eq:soft-free-right-tail}.
For $h=2-q$ and $u=1-(2-q)^{-1}\ge(1-q)/2$, the right-hand side is
at most $1/2$ once $N(1-q)^{3/2}$ is sufficiently large. Hence
$\nu_{N,2-q}(\mathcal E_1)\ge1/2$.

To prove \eqref{eq:soft-free-count}, take $t=1-q$. Since the particles are
ordered,
\[
 -N\Im s(1+it)=\sum_{i=1}^N\frac{t}{(y_i-1)^2+t^2}
 \ge\frac{t\,\#\{i:y_i>1\}}{(y_N-1)_+^2+t^2}.
\]
For $h\in\{q,2-q\}$, we have $h^{-1}-1\le2t$ and $N^{2/3}t\ge1$.
Hence $\nu_{N,h}(y_N>1+(2+x)t)\le Ce^{-cx}$ for $x\ge0$ by
\eqref{eq:soft-free-right-tail}, so
$\|(y_N-1)_+\|_{4r,\nu_{N,h}}\le C_r t$. By H\"older's inequality and the
bound on $s(1+it)-2h$ proved above,
\[
 \bigl\|\#\{i:y_i>1\}\bigr\|_{r,\nu_{N,h}}
 \le Nt\,\|\Im s(1+it)\|_{2r,\nu_{N,h}}
 \left(1+\frac{\|(y_N-1)_+\|_{4r,\nu_{N,h}}^2}{t^2}\right)
 \le C_r Nt^{3/2}.
\]
\end{proof}

We use positive association to transfer these bounds to $\mu_{N,q}$.
Near the wall, the resulting estimate on $Q'$ will determine the resolvent
around $z_*$. The estimates at larger distances will also be used in
Subsection~\ref{sec:soft-fixed-count}.

\begin{Lemma}\label{lem:soft-ward-derivative}
For all $q\in(1/2,1)$ and every bounded coordinatewise nondecreasing function
$A$ on $\{0<y_1<\cdots<y_N\}$,
\begin{equation}\label{eq:association-soft}
 \E_{\mu_{N,2-q}}A\le\E_{\mu_{N,q}}A\le\E_{\nu_{N,q}}A .
\end{equation}
Let $\Omega\subset\{\Re\omega>0\}$ be a fixed compact rectangle and define
$\Omega_t:=1+t\Omega$. For $q\in(1/2,1)$ sufficiently close to $1$,
$N(1-q)^{3/2}$ sufficiently large, and every fixed $r\ge1$, uniformly for
$1-q\le t\le t_0$,
\begin{equation}\label{eq:soft-ward-derivative-bound}
 \bigl\|\sup_{\Omega_t}|Q'|\bigr\|_{r,\mu_{N,q}}\le\frac{C_{r,\Omega}}{N\sqrt t},
 \qquad
 \bigl\|\sup_{\Omega_t}|s-2q|\bigr\|_{r,\mu_{N,q}}\le C_{r,\Omega}\sqrt t .
\end{equation}
For any fixed compact $\Omega'\subset\mathbb C\setminus[0,1]$ we also have
$\|\sup_{\Omega'}|Q'|\|_{r,\mu_{N,q}}\le C_{r,\Omega'}/N$.
\end{Lemma}

\begin{proof}
Since $\mathbf 1_{\mathcal E_1}$ is coordinatewise nonincreasing,
Lemma~\ref{lem:association} gives
\[
 \E_{\mu_{N,q}}A-\E_{\nu_{N,q}}A
 =\frac{\Cov_{\nu_{N,q}}(A,\mathbf 1_{\mathcal E_1})}{\nu_{N,q}(\mathcal E_1)}\le0.
\]
On $\mathcal E_1$, $\dd\mu_{N,q}/\dd\mu_{N,2-q}\propto e^{4\beta N(1-q)\sum_i y_i}$
is bounded and coordinatewise nondecreasing. Hence by Lemma~\ref{lem:association},
\[
 \E_{\mu_{N,q}}A-\E_{\mu_{N,2-q}}A
 =\Cov_{\mu_{N,2-q}}\!\left(A,\frac{\dd\mu_{N,q}}{\dd\mu_{N,2-q}}\right)\ge0.
\]

Fix $1-q\le t\le t_0$ and a real $z_0>1$ with $(z_0-1)/t$ in a fixed
compact subinterval of $(0,\infty)$. To apply \eqref{eq:association-soft},
extend $(z_0-y)^{-1}$ from $y\le1$ to the bounded nondecreasing function
$\psi_{z_0}(y):=(z_0-\min(y,1))^{-1}$. We compare it with the resolvent at
$z_t:=1+it$, where \eqref{eq:soft-free-resolvent} applies. For $y\le1$,
$z_0-y\asymp|z_t-y|$, so
\[
 \left|\psi_{z_0}(y)-\Re\frac{1}{z_t-y}\right|
 \le Ct|z_t-y|^{-2},\qquad
 \psi_{z_0}(y)^2\le C|z_t-y|^{-2},
\]
while for $y>1$ these two quantities are bounded by $C/t$ and $C/t^2$,
respectively. Since $t|z_t-y|^{-2}=-\Im(z_t-y)^{-1}$, it follows that
\[
 \begin{aligned}
 \left|\frac1N\sum_i\psi_{z_0}(y_i)-\Re s(z_t)\right|
 &\le C|\Im s(z_t)|+\frac{C}{Nt}\#\{i:y_i>1\},\\
 \frac1N\sum_i\psi_{z_0}(y_i)^2
 &\le\frac{C}{t}|\Im s(z_t)|+\frac{C}{Nt^2}\#\{i:y_i>1\}.
 \end{aligned}
\]
Using $\|s(z_t)-2h\|_{r,\nu_{N,h}}\le C_r\sqrt t$,
\eqref{eq:soft-free-count} and $1-q\le t$, we obtain for $h\in\{q,2-q\}$
\[
 \left\|\frac1N\sum_i\psi_{z_0}(y_i)-2h\right\|_{r,\nu_{N,h}}
 \le C_r\sqrt t,\qquad
 \left\|\frac1N\sum_i\psi_{z_0}(y_i)^2\right\|_{r,\nu_{N,h}}
 \le C_r t^{-1/2}.
\]

For the average $N^{-1}\sum_i\psi_{z_0}(y_i)$ we apply the two inequalities
in \eqref{eq:association-soft} to the nondecreasing functions
$x\mapsto-(2q-x)_+^r$ and $x\mapsto(x-2q)_+^r$, respectively.
Since $(2q-x)_+\le|x-2(2-q)|$ and $\nu_{N,2-q}(\mathcal E_1)\ge1/2$,
\[
 \begin{aligned}
 \E_{\mu_{N,q}}|s(z_0)-2q|^r
 &\le \E_{\nu_{N,q}}\left|\frac1N\sum_i\psi_{z_0}(y_i)-2q\right|^r\\
 &\quad+2\E_{\nu_{N,2-q}}\left|\frac1N\sum_i\psi_{z_0}(y_i)-2(2-q)\right|^r
 \le C_r t^{r/2}.
 \end{aligned}
\]
The right-hand inequality in \eqref{eq:association-soft}, applied to
$\bigl(N^{-1}\sum_i\psi_{z_0}(y_i)^2\bigr)^r$, also implies
$\bigl\|N^{-1}\sum_i(z_0-y_i)^{-2}\bigr\|_{r,\mu_{N,q}}\le C_r t^{-1/2}$.
For $\Re z=z_0$, we have $|z-y_i|\ge z_0-y_i$ on $\mathcal E_1$, and the
resolvent identity gives
\[
 |s(z)-s(z_0)|\le\frac{|\Im z|}{N}\sum_i(z_0-y_i)^{-2}.
\]
Hence, uniformly for $1-q\le t\le t_0$, $(\Re z-1)/t$ in a fixed compact subset
of $(0,\infty)$, and $|\Im z|/t$ bounded,
\begin{equation}\label{eq:soft-conditioned-resolvent}
 \|s(z)-2q\|_{r,\mu_{N,q}}\le C_r\sqrt t,\qquad
 \left\|\frac1N\sum_i|z-y_i|^{-2}\right\|_{r,\mu_{N,q}}
 \le C_r t^{-1/2}.
\end{equation}

Choose a compact rectangle $\widetilde\Omega\subset\{\Re\omega>0\}$ with
$\Omega$ in its interior. For $z\in1+t\widetilde\Omega$ we have
$|d(z)|\le Ct$, $|d'(z)|\le C$ and $|z-y_i|\asymp1+t-y_i\ge ct$.
By \eqref{eq:soft-conditioned-resolvent},
$\|s'(z)\|_{r,\mu_{N,q}}\le C_r t^{-1/2}$. Differentiating $dS'$ and
using the distance comparison above for the first bound and
\eqref{eq:soft-conditioned-resolvent} at $1+t$ for the second, we find
\[
 |(dS')'(z)|\le C\sum_i(1+t-y_i)^{-2},\qquad
 \|(dS')'(z)\|_{r,\mu_{N,q}}\le C_rNt^{-1/2}.
\]
We also have $|\partial_z f_z(y_i)|\le C/t$ because $1-y_i\le|z-y_i|$.
In the identity
\[
 Q'(z)=d'(z)(s(z)-2q)^2+2d(z)(s(z)-2q)s'(z)-(u_q^2)'(z),
\]
differentiation of $s'$ in $y_i$ introduces an extra factor
$(z-y_i)^{-1}$, but $|d(z)|/|z-y_i|\le C$. Hence
\[
 \sum_i\bigl|\partial_z f_z(y_i)\,\partial_{y_i}Q'(z)\bigr|
 \le\frac{C}{t}\bigl(|s(z)-2q|+t|s'(z)|\bigr)
     \frac1N\sum_i(1+t-y_i)^{-2}.
\]
By the Cauchy--Schwarz inequality and \eqref{eq:soft-conditioned-resolvent} at
$z$ and $1+t$, this sum has $L^r(\mu_{N,q})$ norm at most $C_r/t$.

For any integer $m\ge1$, take $F=\overline{Q'(z)}|Q'(z)|^{2m-2}$ in
\eqref{eq:soft-derived-ward}. H\"older's inequality and the preceding bounds give
\[
 \|Q'(z)\|_{2m,\mu_{N,q}}^{2m}
 \le\frac{C_m\|Q'(z)\|_{2m,\mu_{N,q}}^{2m-1}}{N\sqrt t}
   +\frac{C_m\|Q'(z)\|_{2m,\mu_{N,q}}^{2m-2}}{N^2t},
\]
so $\|Q'(z)\|_{2m,\mu_{N,q}}\le C_m/(N\sqrt t)$. The boundary of
$1+t\widetilde\Omega$ has length $O(t)$ and distance $\asymp t$ from
$\Omega_t$. Cauchy's formula gives
\[
 \sup_{\Omega_t}|Q'|\le\frac{C}{t}
 \int_{\partial(1+t\widetilde\Omega)}|Q'(\zeta)|\,|\dd\zeta|,
\]
and likewise for $s-2q$. For $2m\ge r$, the pointwise bounds and
Minkowski's integral inequality imply \eqref{eq:soft-ward-derivative-bound}.

On a compact neighborhood of $\Omega'$ disjoint from $[0,1]$, the distance
to $[0,1]$ bounds $|s|$ and $|s'|$ deterministically. There
$|(dS')'|\le C_{\Omega'}N$ and
$\sum_i|\partial_z f_z(y_i)\,\partial_{y_i}Q'|\le C_{\Omega'}$.
With these bounds in \eqref{eq:soft-derived-ward}, the same argument
shows that $\|Q'(z)\|_{2m,\mu_{N,q}}\le C_{m,\Omega'}/N$.
To pass to the supremum, we cover $\Omega'$ by finitely many disks and
apply Cauchy's formula on slightly larger disks in the same neighborhood.
\end{proof}

\subsection{Conditioned resolvent near the upper wall}

Differentiating the Ward identity eliminated $T$ and left the integration
constant $Q(z_*)$ undetermined. Since $u_q(z_*)=0$, the value $Q(z_*)$ is
the square of $\sqrt{d(z_*)}(s(z_*)-2q)$. The next lemma bounds this constant
and recovers the square root near $z_*$ from its sign at another point.

\begin{Lemma}\label{lem:inversion}
Fix $K\ge0$, $\rho_0>0$, and $\rho>0$. Let $D$ be a closed rectangle
containing $\{|\zeta|\le\rho\}$ and the closed $\rho_0$-neighborhood of
$[0,iK]$. For $q\in[1/2,1]$ and $b\in D$ with $|b|\ge\rho$, let $Y$ be
holomorphic in a neighborhood of $D$ with $Y(0)\in[-K,K]$ and
$\Re(Y(b)/b)\le0$. Set
\[
 \varepsilon:=\sup_D\bigl|(Y^2-4q^2\zeta^2)'\bigr|.
\]
If $\varepsilon$ is sufficiently small, then
\[
 \sup_{|\zeta|\le\rho}|Y(\zeta)+2q\zeta|\le C\varepsilon,
\]
uniformly in $q$ and $b$, with $C$ and the smallness condition depending only
on $D,K,\rho_0,\rho$.
\end{Lemma}

\begin{proof}
Integrating $(Y^2-4q^2\zeta^2)'$ along line segments from $0$ in $D$ yields
\[
 \sup_{\zeta\in D}\bigl|Y(\zeta)^2-(4q^2\zeta^2+A)\bigr|
 \le\operatorname{diam}(D)\varepsilon,
\]
where $A:=Y(0)^2$.
Suppose $A>0$ and put $y:=\sqrt A/(2q)$. Since $q\ge1/2$ and $|Y(0)|\le K$,
we have $0<y\le K$. The circle $|\zeta-iy|=\min(y/2,\rho_0/2)$ lies in $D$,
encloses only the root $iy$ of $4q^2\zeta^2+A$, and satisfies
\[
 |4q^2\zeta^2+A|=4q^2|\zeta-iy|\,|\zeta+iy|\ge 6q^2y\min(y/2,\rho_0/2)\ge cA.
\]
Here $\min(y/2,\rho_0/2)\ge \tfrac12\min(1,\rho_0/K)y$. If
$cA>\operatorname{diam}(D)\varepsilon$, then by Rouch\'e's theorem $Y^2$
would have a simple zero inside the circle, whereas all zeros of the square
of a holomorphic function have even order. Thus $A\le C\varepsilon$, including
the case $A=0$, and $\sup_D|Y^2-4q^2\zeta^2|\le C\varepsilon$.

Define $V(\zeta):=-Y(\zeta)/(2q\zeta)$ on the union of the circle
$|\zeta|=\rho$ and the radial segment $[\rho b/|b|,b]$. This connected set
lies in $D$ by convexity, and $|\zeta|\ge\rho$ there. For small $\varepsilon$,
$|V^2-1|<1/2$, so $\Re V$ never vanishes. It is therefore positive
throughout the set by continuity and the sign condition $\Re V(b)\ge0$.
Hence $|V+1|\ge1$ and
\[
 |Y(\zeta)+2q\zeta|
 =\frac{|Y(\zeta)^2-4q^2\zeta^2|}{2q|\zeta|\,|V(\zeta)+1|}
 \le C\varepsilon
\]
on $|\zeta|=\rho$. The maximum principle extends this bound to
$|\zeta|\le\rho$.
\end{proof}

Applying Lemma~\ref{lem:inversion} to the rescaled resolvent near $z_*$ with
Lemmas~\ref{lem:soft-free} and~\ref{lem:soft-ward-derivative} yields the
following bound on $S-Nm_q$.

\begin{Lemma}\label{lem:soft-disk-resolvent}
For $q\in(1/2,1)$ sufficiently close to $1$, $N(1-q)^{3/2}$ sufficiently
large, and every fixed $r\ge1$,
\[
 \left\|\sup_{|z-z_*|\le(1-q)/8}|S(z)-Nm_q(z)|\right\|_{r,\mu_{N,q}}
 \le\frac{C_r}{1-q}.
\]
\end{Lemma}

\begin{proof}
Put $z=z_*+(1-q)\zeta$. Since
$\sqrt{d(z)}(m_q(z)-2q)/(1-q)=-2q\zeta$, define
\[
 Y(\zeta):=\frac{\sqrt{d(z)}}{1-q}\bigl(s(z)-2q\bigr),\qquad
 H(\zeta):=Y(\zeta)^2-4q^2\zeta^2=\frac{Q(z)}{(1-q)^2}.
\]
To determine the sign in Lemma~\ref{lem:inversion}, take a point to the
right of the unrestricted spectral edge $1/q$,
\[
 z_A:=1+4(1-q),\qquad \zeta_A:=\frac{z_A-z_*}{1-q}=4-\frac{1}{2q}\in(3,4).
\]
We bound the probability that $Y(\zeta_A)$ lies outside a fixed interval
in $(-\infty,0)$ by an arbitrarily high inverse power of $N(1-q)^{3/2}$.
For this we compare the truncation $\psi_{z_A}$ from the proof of
Lemma~\ref{lem:soft-ward-derivative} with the resolvent at
$w_A:=z_A+i\theta(1-q)$, where $0<\theta\le2$.

For $q$ close to $1$, $1+2(1-q)-q^{-1}\ge(1-q)/2$.
By \eqref{eq:soft-free-right-tail}, for each fixed $j\ge1$,
\[
 \nu_{N,q}\bigl(y_N>1+2(1-q)\bigr)
 \le Ce^{-cN^{2/3}(1-q)}\le C_j[N(1-q)^{3/2}]^{-j}.
\]
On $\{y_N\le1+2(1-q)\}$, we have $z_A-y_i\ge2(1-q)$ and
\[
 \psi_{z_A}(y_i)\le\frac{1}{z_A-y_i}
 =\Re\frac{1}{w_A-y_i}
   +\frac{\theta(1-q)}{z_A-y_i}\left(-\Im\frac{1}{w_A-y_i}\right).
\]
Consequently $N^{-1}\sum_i\psi_{z_A}(y_i)\le\Re s(w_A)+\tfrac{\theta}{2}|\Im s(w_A)|$.
Now $B_q(w_A)=4q(1-q)(4q-1+iq\theta)/w_A$ has positive imaginary part,
$\Re B_q(w_A)\asymp1-q$ and $|B_q(w_A)|\le C(1-q)$ uniformly in $\theta$.
It follows that $\Re\sqrt{B_q(w_A)}\ge c\sqrt{1-q}$ and
$|\sqrt{B_q(w_A)}|\le C\sqrt{1-q}$. Fix $\theta$ with $C\theta/2<c/4$.
On the same event,
\[
 \frac1N\sum_i\psi_{z_A}(y_i)
 \le 2q-\tfrac{3c}{4}\sqrt{1-q}
      +2\left|s(w_A)-\bigl(2q-\sqrt{B_q(w_A)}\bigr)\right|.
\]
The upper tail of the average under $\mu_{N,q}$ is bounded by its upper
tail under $\nu_{N,q}$ by \eqref{eq:association-soft}. By Markov's
inequality at the threshold $c\sqrt{1-q}/8$ and
\eqref{eq:soft-free-resolvent} with $t=1-q$ and $r=j$,
\[
 \mu_{N,q}\bigl(s(z_A)>2q-\tfrac c2\sqrt{1-q}\bigr)
 \le C_j[N(1-q)^{3/2}]^{-j}.
\]

For the lower tail, \eqref{eq:association-soft} compares the same average
with its law under $\mu_{N,2-q}$. On $\mathcal E_1$ the average equals
$s(z_A)\ge\Re s(w_A)$, and $\nu_{N,2-q}(\mathcal E_1)\ge1/2$. Thus
\[
 \mu_{N,q}\bigl(s(z_A)<2q-C_1\sqrt{1-q}\bigr)
 \le2\nu_{N,2-q}\bigl(\Re s(w_A)<2q-C_1\sqrt{1-q}\bigr).
\]
Since $2(2-q)-\sqrt{B_{2-q}(w_A)}=2q+O(\sqrt{1-q})$, we can fix
$C_1$ so that the event on the right requires a deviation of at least
$C_1\sqrt{1-q}/2$ from this deterministic value. Markov's inequality and
\eqref{eq:soft-free-resolvent} with $h=2-q$, $t=1-q$ and $r=j$ bound this
probability by $C_j[N(1-q)^{3/2}]^{-j}$.
Since $\sqrt{d(z_A)}\asymp\sqrt{1-q}$, the two tail bounds imply that
there exist $K_1>c_1>0$ such that, for every fixed $j\ge1$,
\begin{equation}\label{eq:soft-anchor-sign}
 \mu_{N,q}\bigl\{Y(\zeta_A)\notin[-K_1,-c_1]\bigr\}
 \le\frac{C_j}{[N(1-q)^{3/2}]^j}.
\end{equation}

Take $D=[-1/8,4]+i[-1/8,K_1+1/8]$. It contains $\zeta_A$, the disk
$|\zeta|\le1/8$ and the closed $1/8$-neighborhood of $[0,iK_1]$.
Since $(z-1)/(1-q)=\zeta+1/(2q)$ and $1/(2q)\in(1/2,1)$, the
$z$-image of $D$ lies in $\Omega_{1-q}$ for a fixed compact rectangle
$\Omega\subset\{\Re\omega>0\}$. On $D$, $H'(\zeta)=Q'(z)/(1-q)$ and
$|\sqrt{d(z)}|\asymp\sqrt{1-q}$. By~\eqref{eq:soft-ward-derivative-bound}
with $t=1-q$,
\[
 \bigl\|\sup_D|H'|\bigr\|_{r,\mu_{N,q}}\le\frac{C_{r,D}}{N(1-q)^{3/2}},
 \qquad
 \bigl\|\sup_D|Y|\bigr\|_{r,\mu_{N,q}}\le C_{r,D}.
\]

Let $\varepsilon_0\le1$ be a positive threshold for Lemma~\ref{lem:inversion}
with this $D$, $K=K_1$ and $\rho_0=\rho=1/8$. On the event
$\{Y(\zeta_A)\in[-K_1,-c_1],\ \sup_D|H'|\le\varepsilon_0\}$,
integration along $[0,\zeta_A]$ gives
\[
 Y(0)^2\le Y(\zeta_A)^2-4q^2\zeta_A^2+\zeta_A\le K_1^2,
\]
since $4q^2\zeta_A>1$. Here $Y(0)$ is real and $Y(\zeta_A)/\zeta_A<0$.
By Lemma~\ref{lem:inversion} with $b=\zeta_A$,
$\sup_{|\zeta|\le1/8}|Y(\zeta)+2q\zeta|\le C\sup_D|H'|$ on this event.
By \eqref{eq:soft-anchor-sign} with $j=2r$ and Markov's inequality for
$(\sup_D|H'|)^{2r}$, the complementary event has probability at most
$C_r[N(1-q)^{3/2}]^{-2r}$. We bound its contribution by H\"older's inequality and the estimate on $\|\sup_D|Y|\|_{2r,\mu_{N,q}}$.
Combining the two estimates, we conclude that
\[
 \left\|\sup_{|\zeta|\le1/8}|Y(\zeta)+2q\zeta|\right\|_{r,\mu_{N,q}}
 \le \frac{C_r}{N(1-q)^{3/2}}.
\]
Because $S(z)-Nm_q(z)=(N(1-q)/\sqrt{d(z)})(Y(\zeta)+2q\zeta)$ and
$|\sqrt{d(z)}|\asymp\sqrt{1-q}$ on the disk, the claimed bound follows.
\end{proof}

\subsection{Mean, covariance, and expansion of the logarithmic derivative}

For $0<q<1$ define
\[
 \mathcal G_N(z):=\E_{\mu_{N,q}}S(z)-Nm_q(z),\qquad
 B(z,w):=\Cov_{\mu_{N,q}}(S(z),S(w)).
\]
Since $m_q(z)-2q=u_q(z)/\sqrt{d(z)}$,
\[
 S(z)-2Nq=S(z)-\E_{\mu_{N,q}}S(z)+\mathcal G_N(z)
           +\frac{Nu_q(z)}{\sqrt{d(z)}}.
\]
At the zero $z_*$ of $u_q$, the expectation in \eqref{eq:soft-pressure-from-resolvent}
therefore equals
\[
 \mathcal G_N(z_*)^2+B(z_*,z_*)-(2/\beta-1)
 \bigl(\mathcal G_N'(z_*)+Nm_q'(z_*)\bigr).
\]
The Ward identities for the mean and covariance hold throughout $0<q<1$.
For $q$ sufficiently close to $1$ and $N(1-q)^{3/2}$ sufficiently large,
we obtain the uniform estimates
\begin{align}
 \mathcal G_N(z_*)&=O\bigl([N(1-q)^{5/2}]^{-1}\bigr),\qquad
 \mathcal G_N'(z_*)=\frac{2-\beta}{16\beta d(z_*)^2}+O\bigl([N(1-q)^{7/2}]^{-1}\bigr),
 \label{eq:soft-mean-expansion}\\
 B(z_*,z_*)&=\frac{1}{8\beta d(z_*)^2}+O\bigl([N(1-q)^{7/2}]^{-1}\bigr).
 \label{eq:soft-var-expansion}
\end{align}
For $z,w$ in the disk $|z-z_*|\le(1-q)/8$, we have
$\mathcal G_N(z)=O((1-q)^{-1})$ and $B(z,w)=O((1-q)^{-2})$ by
Lemma~\ref{lem:soft-disk-resolvent}. The mixed third centered moments of
$S(z_1),S(z_2),S(z_3)$ are $O((1-q)^{-3})$ there by H\"older's inequality.
By Cauchy's formula,
each derivative introduces a factor $O((1-q)^{-1})$ on the disk of half
the radius.

Taking $F=1$ in \eqref{eq:common-ward}, we subtract \eqref{eq:soft-square}
at $z_*$ from the same identity at $z$ to eliminate $\E_{\mu_{N,q}}T$.
We expand the centered square and use $u_q(z)=-2q(z-z_*)$ and
$-d(z)m_q'(z)=2q\sqrt{d(z)}+u_q(z)d'(z)/(2\sqrt{d(z)})$.
The equation for $\mathcal G_N$ becomes
\begin{equation}\label{eq:soft-centered-mean}
 2Nu_q(z)\sqrt{d(z)}\,\bigl(\mathcal G_N(z)-g_q(z)\bigr)
 =-\Bigl[d(w)\bigl(\mathcal G_N(w)^2+B(w,w)-(2/\beta-1)\mathcal G_N'(w)\bigr)\Bigr]_{w=z_*}^{w=z},
\end{equation}
where
\[
 g_q(z):=(2/\beta-1)\left[
 \frac{1-\sqrt{d(z_*)}/\sqrt{d(z)}}{2(z-z_*)}-\frac{d'(z)}{4d(z)}\right].
\]
Expanding $g_q$ at $z_*$ via $d(z)=d(z_*)+d'(z_*)(z-z_*)+(z-z_*)^2$ and using
$d'(z_*)^2-4d(z_*)=1$ shows that $g_q$ has a removable singularity at $z_*$,
with
\[
 g_q(z_*)=0,\qquad g_q'(z_*)=\frac{2-\beta}{16\beta d(z_*)^2}.
\]
On $|z-z_*|=(1-q)/16$, the right-hand side of \eqref{eq:soft-centered-mean} is
$O((1-q)^{-1})$, while $|2Nu_q(z)\sqrt{d(z)}|\asymp N(1-q)^{3/2}$.
After division by $2Nu_q(z)\sqrt{d(z)}$ on this circle,
$\mathcal G_N(z)-g_q(z)=O([N(1-q)^{5/2}]^{-1})$.
Since $\mathcal G_N-g_q$ is holomorphic on $|z-z_*|\le(1-q)/16$,
the maximum principle extends this estimate to the disk.
Cauchy's formula then yields \eqref{eq:soft-mean-expansion}.

For the covariance, apply \eqref{eq:common-ward} to $f_z$ and
$F=S(z_*)-\E_{\mu_{N,q}}S(z_*)$, so that $\partial_{y_i}F=(z_*-y_i)^{-2}$.
We substitute \eqref{eq:soft-square} and subtract the identity at $z_*$
to eliminate $\Cov_{\mu_{N,q}}(T,S(z_*))$. The remaining terms satisfy
\[
 \begin{aligned}
 &2Nu_q(z)\sqrt{d(z)}\,B(z,z_*)
  -\frac{2}{\beta}\E_{\mu_{N,q}}\sum_i\frac{f_z(y_i)-f_{z_*}(y_i)}{(z_*-y_i)^2}\\
 &\qquad=-\Bigl[d(w)\Bigl(2\mathcal G_N(w)B(w,z_*)
          +\E_{\mu_{N,q}}\bigl[(S(w)-\E_{\mu_{N,q}}S(w))^2(S(z_*)-\E_{\mu_{N,q}}S(z_*))\bigr]\\
 &\qquad\qquad\qquad
          -(2/\beta-1)\partial_w B(w,z_*)\Bigr)\Bigr]_{w=z_*}^{w=z}.
 \end{aligned}
\]
On $|z-z_*|=(1-q)/16$, every term on the right-hand side is
$O((1-q)^{-2})$. We write $f_z(x)=x+z-1-d(z)/(z-x)$ and decompose
$f_z(x)/(z_*-x)^2$ into partial fractions. Then
\[
 \begin{aligned}
 \E_{\mu_{N,q}}\sum_i\frac{f_z(y_i)}{(z_*-y_i)^2}
 -N\int_0^1\frac{f_z(x)}{(z_*-x)^2}\,\rho_q(x)\,\dd x
 &=-(z+z_*-1)\mathcal G_N'(z_*)-\mathcal G_N(z_*)\\
 &\quad-d(z)\frac{\mathcal G_N(z)-\mathcal G_N(z_*)-(z-z_*)\mathcal G_N'(z_*)}{(z-z_*)^2}.
 \end{aligned}
\]
The second divided difference extends holomorphically to $z=z_*$.
By Cauchy's estimates, the right-hand side is $O((1-q)^{-2})$ throughout
$|z-z_*|\le(1-q)/16$. We subtract the value at $z_*$ from both sides
and substitute the difference into the preceding Ward identity.
On $|z-z_*|=(1-q)/16$ this reduces to
\begin{equation}\label{eq:soft-centered-cov}
 2Nu_q(z)\sqrt{d(z)}\,B(z,z_*)
 =\frac{2N}{\beta}\int_0^1\frac{f_z(x)-f_{z_*}(x)}{(z_*-x)^2}\,\rho_q(x)\,\dd x
  +O\bigl((1-q)^{-2}\bigr).
\end{equation}

On $|z-z_*|=(1-q)/16$ we divide \eqref{eq:soft-centered-cov} by
$2Nu_q(z)\sqrt{d(z)}$. Since
$f_z(x)-f_{z_*}(x)=-(z-z_*)x(1-x)/[(z-x)(z_*-x)]$ and
$u_q(z)=-2q(z-z_*)$, the factor $z-z_*$ cancels in the integral term.
The error bound extends to the disk by the maximum principle.
Evaluating at $z=z_*$, we obtain
\[
 B(z_*,z_*)
 =\frac{1}{2\beta q\sqrt{d(z_*)}}
  \int_0^1\frac{x(1-x)\rho_q(x)}{(z_*-x)^4}\,\dd x
  +O\bigl([N(1-q)^{7/2}]^{-1}\bigr).
\]
Since $x(1-x)\rho_q(x)=2q(z_*-x)\sqrt{x(1-x)}/\pi$ and
$\int_0^1\frac{\sqrt{x(1-x)}}{\pi(z-x)}\,\dd x=z-\tfrac12-\sqrt{d(z)}$,
\[
 \int_0^1\frac{x(1-x)\rho_q(x)}{(z_*-x)^4}\,\dd x
 =2q\int_0^1\frac{\sqrt{x(1-x)}}{\pi(z_*-x)^3}\,\dd x
 =q\,\frac{\dd^2}{\dd z^2}\bigl[z-\tfrac12-\sqrt{d(z)}\bigr]_{z=z_*}
 =\frac{q}{4d(z_*)^{3/2}},
\]
which establishes \eqref{eq:soft-var-expansion}.

\begin{proposition}\label{prop:soft-pressure}
For fixed $\beta>0$ there is a $q_0\in(1/2,1)$ such that,
uniformly for $q_0\le q<1$ with $N(1-q)^{3/2}$ sufficiently large,
\begin{equation}\label{eq:soft-pressure}
 \partial_q\log F_N(q)
 =\frac{\beta}{2}N^2\frac{(1-q)^2}{q}
  +\frac{2-\beta}{2}N\frac{\sqrt{1-q^2}}{q}
  -\frac{(\beta/2+2/\beta-3)q}{4(1-q^2)}
  +O\!\left(\frac{1}{N(1-q)^{5/2}}\right).
\end{equation}
\end{proposition}

\begin{proof}
Since $N(1-q)^{3/2}$ is bounded below, \eqref{eq:soft-mean-expansion}
implies $\mathcal G_N(z_*)^2=O([N(1-q)^{7/2}]^{-1})$, so we can absorb
this term into the remainder. By the derivative and covariance estimates,
the expectation in \eqref{eq:soft-pressure-from-resolvent} equals
\[
 -(2/\beta-1)Nm_q'(z_*)+\frac{3-\beta/2-2/\beta}{8\beta d(z_*)^2}
 +O\bigl([N(1-q)^{7/2}]^{-1}\bigr).
\]
Substituting this expression in \eqref{eq:soft-pressure-from-resolvent}
and using $d(z_*)=(1-q^2)/(4q^2)$ and
$-d(z_*)m_q'(z_*)=\sqrt{1-q^2}$ proves \eqref{eq:soft-pressure}.
\end{proof}

\subsection{Proof of the soft-edge gap asymptotics}

As in Deift, Its, and Krasovsky~\cite[\S\S~2 and~5]{DIKAiry} for $\beta=2$,
we fix $N$ and first evaluate $\lim_{r\downarrow0}r^{-D_N}F_N(r)$.
As $r\downarrow0$, the exponential weight in the integral tends to $1$
uniformly on $[0,1]^N$. By symmetry, the ordered integral times $N!$ equals
the integral over $[0,1]^N$. Thus \eqref{eq:selberg-laguerre} with $\alpha=0$
and \eqref{eq:selberg-unit} give
\begin{equation}\label{eq:soft-reference}
 \begin{aligned}
 K_{N,0}&:=\lim_{r\downarrow0}r^{-D_N}F_N(r)
      =\frac{(4N)^{D_N}}{Z_{N,0}}
       \int_{[0,1]^N}\prod_{1\le i<j\le N}|y_j-y_i|^\beta\,\dd\mathbf y\\
    &=(2\beta N)^{D_N}\prod_{j=0}^{N-1}
           \frac{\Gamma(1+j\beta/2)}{\Gamma(2+(N+j-1)\beta/2)} .
 \end{aligned}
\end{equation}
We subtract $D_N/r$ from \eqref{eq:soft-regularized-deriv} and integrate
from $0$ to $q$. The integration constant is $\log K_{N,0}$, so
\[
 \log F_N(q)=\log K_{N,0}+D_N\log q-2\beta N\int_0^q\E_{\mu_{N,r}}T\,\dd r .
\]

Let $q_0$ be as in Proposition~\ref{prop:soft-pressure}. The zero
$(1+r)/(2r)$ of $u_r$ tends to infinity as $r\downarrow0$.
For a remainder uniform down to $r=0$, we integrate the resolvent on a fixed
positively oriented contour enclosing $[0,1]$. Since $u_r(y)\ge1-q_0>0$
throughout $[0,1]$, both endpoints remain regular hard edges for the
potential $4ry$. By Borot and Guionnet~\cite[Proposition~1.1 and proof of
Corollary~5.1]{BGOneCut}, $\E_{\mu_{N,r}}S(z)$ has an expansion through
order $N^{-1}$ with continuous coefficients in $r$ and an $O(N^{-2})$
remainder uniform on the contour for $0\le r\le q_0$. The contour identity
\[
 \E_{\mu_{N,r}}T=\frac{1}{2\pi i}\oint z\,\E_{\mu_{N,r}}S(z)\,\dd z
\]
then shows that $-2\beta N\,\E_{\mu_{N,r}}T$ has an expansion in powers
$N^2,N,1$ with continuous coefficients and a uniform $O(N^{-1})$ remainder
on $[0,q_0]$.

To identify the coefficients, fix $0<r\le q_0$. For the law $\mu_{N,r}$,
the mean correction $\mathcal G_N$ and the covariance $B$ are $O_r(1)$ near
$(1+r)/(2r)>1$, and the mixed third centered moments are $O_r(N^{-1})$
by \cite[Proposition~1.1]{BGOneCut}. On a sufficiently small circle centered
there, the right-hand side of
\eqref{eq:soft-centered-mean} and the terms discarded in deriving
\eqref{eq:soft-centered-cov} are thus $O_r(1)$. Division by $2Nu_r(z)\sqrt{d(z)}$ on the circle and
Cauchy's formula give the leading terms in \eqref{eq:soft-mean-expansion}
and \eqref{eq:soft-var-expansion}, now with errors $O_r(N^{-1})$.
After substitution in \eqref{eq:soft-pressure-from-resolvent} and
subtraction of $D_N/r$, the terms of orders $N^2,N,1$ in
$-2\beta N\,\E_{\mu_{N,r}}T$ sum to
\[
 \frac{\beta}{2}N^2(r-2)-\frac{2-\beta}{2}N\frac{r}{1+\sqrt{1-r^2}}
 -\frac{(\beta/2+2/\beta-3)r}{4(1-r^2)} .
\]
By continuity, these expressions for the three coefficients remain valid at $r=0$.

For $q_0\le q<1$ with $N(1-q)^{3/2}$ sufficiently large, subtracting
$D_N/r$ from \eqref{eq:soft-pressure} at $r$ leaves the same three terms
on $[q_0,q]$, with error $O([N(1-r)^{5/2}]^{-1})$. Integrating from $0$
to $q$ and adding $\log K_{N,0}+D_N\log q$, we obtain
\begin{align}
 \log F_N(q)
 ={}&\log K_{N,0}+\frac{\beta}{2}N^2\left(\log q-2q+\frac{q^2}{2}\right)
 \notag\\
 &+\frac{2-\beta}{2}N
 \left(\log q+\sqrt{1-q^2}-1-\log\frac{1+\sqrt{1-q^2}}2\right)
 \notag\\
 &+\frac{\beta/2+2/\beta-3}{8}\log(1-q^2)+O\!\left(\frac{1}{N(1-q)^{3/2}}\right),
 \label{eq:soft-integrated}
\end{align}
since the integrated error is
$O(N^{-1})+O\bigl(N^{-1}\int_{q_0}^q(1-r)^{-5/2}\,\dd r\bigr)
=O([N(1-q)^{3/2}]^{-1})$.

With $\tau=2/\beta$, by repeated use of \eqref{eq:barnes-shift} in
\eqref{eq:soft-reference},
\[
 K_{N,0}=(4N)^{D_N}
    \frac{\Gamma_2(\tau\mid1,\tau)\Gamma_2(2N+2\tau-1\mid1,\tau)}
         {\Gamma_2(N+\tau\mid1,\tau)\Gamma_2(N+2\tau-1\mid1,\tau)} ,
\]
so by \eqref{eq:barnes-large},
\[
 \begin{aligned}
 \log K_{N,0}={}&\tfrac34\beta N^2+\tfrac{\beta-2}{2}N(\log 2-1)
                         +\frac{\beta/2+2/\beta-3}{12}\log N\\
            &+\log\Gamma_2(\tau\mid1,\tau)
           +\tfrac{27-13(\beta/2+2/\beta)}{12}\log 2+o_N(1).
 \end{aligned}
\]
As $q\uparrow1$, the coefficients of $\tfrac{\beta}{2}N^2$ and $\tfrac{2-\beta}{2}N$ in
\eqref{eq:soft-integrated} expand as
\[
 \begin{aligned}
 \log q-2q+\frac{q^2}{2}
 &=-\frac32-\frac{(1-q)^3}{3}+O\bigl((1-q)^4\bigr),\\
 \log q+\sqrt{1-q^2}-1-\log\frac{1+\sqrt{1-q^2}}{2}
 &=\log 2-1-\frac{2\sqrt2}{3}(1-q)^{3/2}+O\bigl((1-q)^{5/2}\bigr).
 \end{aligned}
\]

Fix $a$ sufficiently large and set $q=1-2^{-2/3}aN^{-2/3}$, so that the
wall is $4Nq=4N-2^{4/3}N^{1/3}a$ as in \eqref{eq:soft}. Then
\[
 N(1-q)^{3/2}=\frac{a^{3/2}}{2},\qquad
 1-q^2=2^{1/3}aN^{-2/3}\bigl(1+o_N(1)\bigr).
\]
When we substitute the expansion of $\log K_{N,0}$ and the preceding
formulas into \eqref{eq:soft-integrated}, the $N^2$, $N$, and $\log N$ terms
cancel. With $C_\beta$ as in \eqref{eq:constant-soft},
\[
 \log F_N(q)
 =-\frac{\beta}{24}a^3+\frac{\sqrt2}{6}(\beta-2)a^{3/2}
  +\frac{\beta/2+2/\beta-3}{8}\log a+\log C_\beta
  +O(a^{-3/2})+o_N(1).
\]
Letting $N\to\infty$ via \eqref{eq:soft} establishes \eqref{eq:tail-soft}
whenever $-a$ is a continuity point of $F_\beta$ with $a$ sufficiently large,
and monotonicity extends it to all large $a$.

\subsection{Fixed counts and conditional positions at the soft edge}\label{sec:soft-fixed-count}

Fix an integer $k\ge1$. For $n\ge1$ and $q\in(1/2,1)$, set $\delta:=1-q$ and
recall the $n$-particle law $\mu_{n,q}$ from \eqref{eq:def-mu-h}. As in
Subsection~\ref{sec:soft-log-deriv}, write
\[
 S(z):=\sum_{j=1}^n(z-y_j)^{-1},\qquad
 Q(z):=d(z)\bigl(S(z)/n-2q\bigr)^2-u_q(z)^2 .
\]
When we integrate out the $n$ particles below the wall, the density of the
$k$ remaining particles involves a moment of their interaction with the
first $n$. To evaluate this moment when all $k$ positions equal $v>1$, we
integrate its logarithmic derivative from infinity to $v$. We therefore
need a resolvent estimate along the path of integration, with integrable
decay at infinity.

\begin{Lemma}\label{lem:soft-fixed-path}
Fix $t_0\in(0,1/2)$, $R_0>3$, and a connected compact neighborhood $\mathcal U$ of
$[1+t_0,R_0]$ disjoint from $[0,1]$. For $q$ sufficiently close to $1$,
$n\delta^{3/2}$ sufficiently large, and every fixed $r\ge1$, we have, for
a sufficiently small fixed $c_0>0$,
\[
 \left\|\sup_{|z-1-t|\le c_0 t}|S(z)-nm_q(z)|\right\|_{r,\mu_{n,q}}
 \le\frac{C_r}{t},\qquad \frac{2\delta}{5}\le t\le t_0.
\]
Moreover,
\[
 \left\|\sup_{z\in\mathcal U}|S(z)-nm_q(z)|\right\|_{r,\mu_{n,q}}
 +\left\|\sup_{|z|\ge R_0}|z|^2|S(z)-nm_q(z)|\right\|_{r,\mu_{n,q}}\le C_r .
\]
\end{Lemma}

\begin{proof}
For $2\delta/5\le t\le z_*-1+\delta/16$, the disks $|z-1-t|\le c_0 t$ lie in
$|z-z_*|\le\delta/8$ for small $c_0$ and $q$ close to $1$.
The first estimate then follows from Lemma~\ref{lem:soft-disk-resolvent}
since $t\asymp\delta$.

For $z_*-1+\delta/16\le t\le t_0$, we integrate $Q'$ outwards from $z_*$,
where Lemma~\ref{lem:soft-disk-resolvent} bounds $Q$. To recover $S$ from
the square in $Q$, we determine the sign at $R_0$ and continue inwards.
Since $\max(t,\delta)\asymp t$, the disk $|z-1-t|\le c_0 t$ lies in
$1+\max(t,\delta)\Omega$ for a fixed compact rectangle
$\Omega\subset\{\Re\omega>0\}$. Choose a compact neighborhood $\Omega'$ of
$\mathcal U\cup\{|z|=R_0\}$ disjoint from $[0,1]$ in which every point of
this union can be joined to $1+t_0$ by a path of uniformly bounded length.
By Lemma~\ref{lem:soft-ward-derivative} with $n$ in place of $N$,
\[
 \left\|\sup_{|z-1-t|\le c_0 t}|Q'|\right\|_{r,\mu_{n,q}}\le\frac{C_r}{n\sqrt t},
 \qquad
 \left\|\sup_{\Omega'}|Q'|\right\|_{r,\mu_{n,q}}\le\frac{C_r}{n},
\]
and by Lemma~\ref{lem:soft-disk-resolvent} applied to
$Q(z_*)=d(z_*)(S(z_*)-nm_q(z_*))^2/n^2$,
\[
 \|Q(z_*)\|_{r,\mu_{n,q}}\le\frac{C_r}{n^2\delta}.
\]
For $x\in[z_*,1+t]$ we have $\|Q'(x)\|_{r,\mu_{n,q}}\le C_r/(n\sqrt{x-1})$
by the derivative bound at scale $\max(x-1,\delta)$. We integrate first to
$1+t$ and then along the radius to $z$. To reach
$\mathcal U\cup\{|z|=R_0\}$, we integrate to $1+t_0$ and continue along
the paths in $\Omega'$. Since $1/(n^2\delta)\le\sqrt\delta/n$,
\[
 \left\|\sup_{|z-1-t|\le c_0 t}|Q|\right\|_{r,\mu_{n,q}}\le\frac{C_r\sqrt t}{n},
 \qquad
 \left\|\sup_{\mathcal U\cup\{|z|=R_0\}}|Q|\right\|_{r,\mu_{n,q}}\le\frac{C_r}{n}.
\]

For $u_q(z)\ne0$, by the definition of $Q$,
\[
 \left(\frac{\sqrt{d(z)}\bigl(S(z)/n-2q\bigr)}{u_q(z)}\right)^2-1
 =\frac{Q(z)}{u_q(z)^2}.
\]
Where $|Q|<|u_q|^2/2$, the real part of
$\sqrt{d(z)}(S(z)/n-2q)/u_q(z)$ cannot vanish and thus has constant sign
on each connected component. At $z=R_0$ the ratio is positive, since
$S(R_0)/n\le1/(R_0-1)<2q$ and $u_q(R_0)<0$. Wherever the real part is
positive, $|1+\sqrt{d(z)}(S(z)/n-2q)/u_q(z)|\ge1$. In the factorization
of the difference of squares, the other factor is
$\sqrt{d(z)}(S(z)/n-m_q(z))/u_q(z)$ since
$m_q(z)=2q+u_q(z)/\sqrt{d(z)}$. Hence
\[
 |S(z)-nm_q(z)|\le\frac{n|Q(z)|}{|\sqrt{d(z)}\,u_q(z)|}.
\]

On $\mathcal U\cup\{|z|=R_0\}$, both $|u_q|\ge c>0$ and
$|\sqrt{d}\,u_q|\ge c>0$, while $|S-nm_q|\le Cn$ deterministically. Markov's
inequality gives
$\mu_{n,q}\bigl(\sup_{\mathcal U\cup\{|z|=R_0\}}|Q/u_q^2|\ge1/2\bigr)\le C_p n^{-p}$
for each fixed $p\ge1$. On the complementary event the sign is fixed by
$R_0$ throughout the union, which is connected. With $p=2r$, the
exceptional event contributes at most $C_r/n$ to the $L^r$ norm, so
\[
 \left\|\sup_{\mathcal U\cup\{|z|=R_0\}}|S-nm_q|\right\|_{r,\mu_{n,q}}
 \le Cn\left\|\sup_{\mathcal U\cup\{|z|=R_0\}}|Q|\right\|_{r,\mu_{n,q}}
     +C_r/n\le C_r.
\]
Since $S(z)$ and $nm_q(z)$ both equal $n/z+O(z^{-2})$ at infinity,
$z^2(S-nm_q)$ is holomorphic there. The maximum principle extends the
bound for this function from the circle $|z|=R_0$ to $|z|\ge R_0$.

For the disks closer to the wall, $t\ge z_*-1+\delta/16$ implies
$1+t-z_*\ge t/17$. Thus for sufficiently small $c_0$,
\[
 |u_q(z)|\ge ct,\qquad |\sqrt{d(z)}\,u_q(z)|\ge ct^{3/2},
 \qquad |z-1-t|\le c_0 t.
\]
We cover $[1+t,1+t_0]$ by a chain of overlapping disks
$|z-1-t'|\le c_0t'$ with $t\le t'\le t_0$, starting with $t'=t$ and using
a bounded number of disks at each dyadic scale $2^jt\le t'\le2^{j+1}t$.
Let $E_t$ be the event that $|Q/u_q^2|\ge1/2$ somewhere on these disks or
on $\mathcal U\cup\{|z|=R_0\}$. By Markov's inequality,
\[
 \mu_{n,q}(E_t)
 \le C_p n^{-p}
    +\sum_{j\ge0:\,2^j t\le t_0}C_p\left(\frac{\sqrt{2^j t}/n}{(2^j t)^2}\right)^p
 \le C_p(nt^{3/2})^{-p}.
\]
On $E_t^c$, $\Re\bigl[\sqrt{d(z)}(S(z)/n-2q)/u_q(z)\bigr]>0$ propagates down to
$|z-1-t|\le c_0 t$, where $|S-nm_q|\le Cn|Q|/t^{3/2}$. Moreover,
\eqref{eq:soft-ward-derivative-bound} at scale $\max(t,\delta)$ bounds the $L^{2r}(\mu_{n,q})$ norm of
$\sup_{|z-1-t|\le c_0t}|S(z)-2nq|$ by $C_r n\sqrt t$.
Since $m_q(z)-2q=O(\sqrt t)$ on this disk, we can apply Cauchy--Schwarz
on $E_t$ and take $p=2r$ in the probability estimate to obtain
\[
 \left\|\sup_{|z-1-t|\le c_0t}|S-nm_q|\right\|_{r,\mu_{n,q}}
 \le \frac{Cn}{t^{3/2}}\frac{C_r\sqrt t}{n}
      + C_r n\sqrt t\,\mu_{n,q}(E_t)^{1/(2r)}
 \le \frac{C_r}{t}.
\]
\end{proof}

For fixed positions $\mathbf v=(v_1,\ldots,v_k)\in(1,\infty)^k$ above the
wall, define
\[
 M_n(\mathbf v):=\E_{\mu_{n,q}}\prod_{i=1}^k\prod_{j=1}^n(v_i-y_j)^\beta,
 \qquad
 \frac{\dd\mu_{n,q,\mathbf v}}{\dd\mu_{n,q}}:=
 \frac{1}{M_n(\mathbf v)}\prod_{i=1}^k\prod_{j=1}^n(v_i-y_j)^\beta .
\]

\begin{Lemma}\label{lem:soft-weighted-comparison}
For $q$ sufficiently close to $1$, $n\delta^{3/2}$ sufficiently large,
and every fixed $r\ge1$, we have
\[
 \left\|\sup_{|z-1-t|\le c_0 t}|S(z)-nm_q(z)|\right\|_{r,\mu_{n,q,\mathbf v}}
 \le\frac{C_r}{t(1+t)}
\]
uniformly for $\mathbf v\in(1,\infty)^k$ and $t\ge\delta/2$. Here $c_0>0$
is sufficiently small, and the constants and thresholds may depend on $k$.
\end{Lemma}

\begin{proof}
Set $q':=nq/(n+k)$, so the $(n+k)$-particle law $\mu_{n+k,q'}$ and the
$n$-particle law $\mu_{n,q}$ have the same single-particle weight
$e^{-2\beta nqy}$. As each $v_i>1$, Lemma~\ref{lem:external-comparison}
applies on $(0,1)$. For every bounded coordinatewise nondecreasing
function $A$ on $0<y_1<\cdots<y_n<1$,
\[
 \E_{\mu_{n+k,q'}}A(y_1,\ldots,y_n)
 \le\E_{\mu_{n,q,\mathbf v}}A(y_1,\ldots,y_n)
 \le\E_{\mu_{n+k,q'}}A(y_{k+1},\ldots,y_{n+k}).
\]

For $a_0\in\R$, we apply the upper bound to $(A-a_0)_+^r$ and the lower
bound to $-(a_0-A)_+^r$. The two estimates together imply
\[
 \E_{\mu_{n,q,\mathbf v}}|A-a_0|^r
 \le\E_{\mu_{n+k,q'}}|A(y_{k+1},\ldots,y_{n+k})-a_0|^r
    +\E_{\mu_{n+k,q'}}|A(y_1,\ldots,y_n)-a_0|^r.
\]

Take $t_0=1/4$ and $R_0=4$ in Lemma~\ref{lem:soft-fixed-path}. Choose
$c_0\le1/40$ small enough for that lemma to apply with $2c_0$ in place of
$c_0$. For $t\ge\delta/2$ and $|z-1-t|\le2c_0t$, we have
\[
 |\partial_y(z-y)^{-1}|\le C_0\,\partial_y(1+t-y)^{-1},\qquad 0\le y\le1,
\]
with a fixed $C_0>0$. Thus $S(1+t)$, $C_0S(1+t)+\Re S(z)$ and
$C_0S(1+t)+\Im S(z)$ are coordinatewise nondecreasing. We apply the
comparison to each sum, taking $a_0$ to be the corresponding combination
of $nm_q(1+t)$ and the real or imaginary part of $nm_q(z)$.

For $w\in\{z,1+t\}$,
$(n+k)m_{q'}(w)=nm_q(w)+k/\sqrt{d(w)}$. Each of the $k$ omitted terms
therefore contributes a difference
\[
 \left|\frac{1}{w-y}-\frac{1}{\sqrt{d(w)}}\right|
 \le \frac{C}{t(1+t)},\qquad 0\le y\le1.
\]
Indeed, for $t\le1$ the two terms are $O(t^{-1})$ and $O(t^{-1/2})$,
respectively, and for $t\ge1$ both equal $1/w+O(t^{-2})$. It follows that
\[
 \|S(z)-nm_q(z)\|_{r,\mu_{n,q,\mathbf v}}
 \le C\sum_{w\in\{z,1+t\}}
 \left\|\sum_{j=1}^{n+k}\frac{1}{w-y_j}-(n+k)m_{q'}(w)\right\|_{r,\mu_{n+k,q'}}
 +\frac{C}{t(1+t)}.
\]

For $1/4\le t\le4$ the enlarged disks lie in a fixed compact neighborhood
of $[5/4,5]$ disjoint from $[0,1]$. For $t\ge4$ they lie in $|z|\ge4$
with $|z|\asymp1+t$. Thus Lemma~\ref{lem:soft-fixed-path} bounds the
right-hand side by $C_r/[t(1+t)]$ in both ranges.
If $n\delta^{3/2}$ is sufficiently large in terms of $k$, then
$n\delta\ge4k$, so
\[
 1-q'=\delta+\frac{kq}{n+k}\le\frac54\delta.
\]
For $\delta/2\le t\le1/4$, it follows that $t\ge2(1-q')/5$, so the disk
estimate of Lemma~\ref{lem:soft-fixed-path} applies to $\mu_{n+k,q'}$.
Cauchy's formula on $|z-1-t|=2c_0t$
and Minkowski's inequality give the supremum bound on the smaller disk.
\end{proof}

For $v>1$, define
\[
 \Phi_q(v):=\int_0^1\log(v-y)\,\rho_q(y)\,\dd y,\qquad
 \chi(v):=2v-1-2\sqrt{d(v)}\in(0,1),
\]
so that $\Phi_q'=m_q$ and $\Phi_q(v)-\log v\to0$ as $v\to\infty$.
When $v_1=\cdots=v_k=v$, write $\E_v$ and $\Cov_v$ for expectation and
covariance under $\mu_{n,q,v\mathbf1}$.

\begin{Lemma}\label{lem:soft-common-charge}
For $q$ sufficiently close to $1$ and $n\delta^{3/2}$ sufficiently large,
uniformly for $v\ge1+\delta/2$,
\[
 \begin{aligned}
 \log M_n(v\mathbf1)
 &=\beta kn\Phi_q(v)
  +k\bigl(1-\tfrac{\beta}{2}\bigr)\log\frac{(1-\chi(z_*)\chi(v))^2}{1-\chi(v)^2}\\
 &\quad-\beta k^2\log\bigl(1-\chi(v)^2\bigr)
  +O\bigl((n\delta^{3/2})^{-1}\bigr).
 \end{aligned}
\]
\end{Lemma}

\begin{proof}
For $v>1$, let $\mathcal G_v(z):=\E_v S(z)-nm_q(z)$. Since
$\partial_v\log M_n(v\mathbf1)=\beta k\,\E_v S(v)$ and $\Phi_q'=m_q$,
we integrate from infinity using $M_n(v\mathbf1)/v^{\beta nk}\to1$ as
$v\to\infty$ to obtain
\[
 \log M_n(v\mathbf1)-\beta kn\Phi_q(v)
 =\beta k\int_\infty^v\mathcal G_x(x)\,\dd x.
\]

Under $\mu_{n,q,v\mathbf1}$, the factor $\prod_{j=1}^n(v-y_j)^{\beta k}$
adds $-2k\sum_{j=1}^n f_z(y_j)/(v-y_j)$ to $2\mathcal D_{f_z}/\beta$ in
\eqref{eq:soft-square} with $N=n$. Since
\[
 \frac{f_z(y)}{v-y}
 =-1+\frac{1}{v-z}\left(\frac{d(v)}{v-y}-\frac{d(z)}{z-y}\right),
\]
we have
\[
 \E_v\sum_{j=1}^n\frac{f_z(y_j)}{v-y_j}
 =n\left(-1+\frac{d(v)m_q(v)-d(z)m_q(z)}{v-z}\right)
  +\frac{d(v)\mathcal G_v(v)-d(z)\mathcal G_v(z)}{v-z},
\]
where difference quotients at coinciding arguments denote derivatives. By
$d\,m_q=2qd+u_q\sqrt d$ and $u_q(v)=u_q(z)-2q(v-z)$,
\[
 \frac{d(v)m_q(v)-d(z)m_q(z)}{v-z}
 =2q(v+z-1)-2q\sqrt{d(v)}+u_q(z)\frac{\sqrt{d(v)}-\sqrt{d(z)}}{v-z}.
\]
Subtracting the value at $z_*$ and factoring out $u_q(z)=-2q(z-z_*)$,
we can write
\[
 \left[\frac{d(v)m_q(v)-d(w)m_q(w)}{v-w}\right]_{w=z_*}^{w=z}
 =-2u_q(z)\sqrt{d(z)}\,\kappa_v(z),
\]
where
\[
 \kappa_v(z):=\frac{1}{2\sqrt{d(z)}}
              \left(1-\frac{\sqrt{d(z)}-\sqrt{d(v)}}{z-v}\right).
\]
As in \eqref{eq:soft-centered-mean}, subtracting the mean Ward identity at
$z_*$ from that at $z$ eliminates $\E_v\sum_{j=1}^n y_j$ and yields
\[
 \mathcal G_v(z)=g_q(z)+2k\kappa_v(z)+\mathcal R_v(z),
\]
where
\[
 \begin{aligned}
 2nu_q(z)\sqrt{d(z)}\,\mathcal R_v(z)
 &=-\Bigl[d(w)\bigl(\mathcal G_v(w)^2+\Cov_v(S(w),S(w))
               -(2/\beta-1)\mathcal G_v'(w)\bigr)\Bigr]_{w=z_*}^{w=z}\\
 &\quad-2k\left[\frac{d(v)\mathcal G_v(v)-d(w)\mathcal G_v(w)}{v-w}
          \right]_{w=z_*}^{w=z}.
 \end{aligned}
\]
The difference quotient in $\kappa_v$ extends holomorphically to $z=v$, and $g_q$ has
a removable singularity at $z_*$. Hence
$\mathcal R_v=\mathcal G_v-g_q-2k\kappa_v$ is holomorphic off $[0,1]$.

Fix $c_0$ as in Lemma~\ref{lem:soft-weighted-comparison}. On every disk
$|z-1-s|\le c_0s$ with $s\ge\delta/2$, we have $|d(z)|\asymp s(1+s)$.
By the lemma, $|d\mathcal G_v|\le C$ on this disk. The same estimates,
together with Cauchy's formula on the disk of half the radius, imply
\[
 |(d\mathcal G_v)'|+
 \left|d\bigl(\mathcal G_v^2+\Cov_v(S,S)-(2/\beta-1)\mathcal G_v'\bigr)\right|
 \le C/s.
\]
Let $v=1+t$ with $t\ge\delta/2$. The segment joining $v$ to $z_*$ lies in
$[1+\delta/2,\infty)$, since $z_*-1=\delta/(2q)$. On this segment and on
$|z-z_*|\le r_0\delta$ with $r_0:=c_0/8$, the last bound is $O(\delta^{-1})$.
In particular, both $(d\mathcal G_v)'(v)$ and the difference quotient
of $d\mathcal G_v$ between $v$ and $z_*$ are $O(\delta^{-1})$.
For $v$ in the disk, the same bound holds for the difference quotient
between $v$ and any other point of the disk by integration along the
segment joining them.

For $|v-z_*|\le r_0\delta$, we cannot divide uniformly by $u_q(v)$.
We divide instead on $|z-z_*|=r_0\delta$, where
$|u_q(z)\sqrt{d(z)}|\asymp\delta^{3/2}$. By the maximum principle,
\[
 |\mathcal R_v(v)|\le\sup_{|z-z_*|=r_0\delta}|\mathcal R_v(z)|
 \le\frac{C}{n\delta^{5/2}}\le\frac{C}{n\delta t^{3/2}},
\]
where $t\asymp\delta$. If $|v-z_*|>r_0\delta$, then
$|v-z_*|\ge\max(r_0\delta,t-\delta)\ge r_0t/2$ and $\sqrt{d(v)}\ge\sqrt t$.
Dividing by $2nu_q(v)\sqrt{d(v)}$ at $z=v$ gives the same bound.
In particular,
\[
 \int_{1+\delta/2}^\infty|\mathcal R_x(x)|\,\dd x\le\frac{C}{n\delta^{3/2}}.
\]

For $z>1$, the substitution $\chi=\chi(z)$ satisfies
$\dd z=-(\sqrt{d(z)}/\chi)\,\dd\chi$ and $\sqrt{d(z)}=(\chi^{-1}-\chi)/4$, so
\[
 g_q(z)\,\dd z
 =(2/\beta-1)\left(\frac{\chi}{1-\chi^2}-\frac{\chi(z_*)}{1-\chi(z_*)\chi}\right)\dd\chi,
 \qquad
 \kappa_z(z)\,\dd z=\frac{\chi\,\dd\chi}{1-\chi^2},
\]
where $\kappa_z(z)=\bigl(1-d'(z)/(2\sqrt{d(z)})\bigr)/(2\sqrt{d(z)})$. Since
$\chi(z)\to0$ as $z\to\infty$,
\[
 \int_\infty^v g_q(z)\,\dd z
 =\frac{2-\beta}{2\beta}\log\frac{(1-\chi(z_*)\chi(v))^2}{1-\chi(v)^2},
 \qquad
 \int_\infty^v \kappa_z(z)\,\dd z=-\tfrac12\log\bigl(1-\chi(v)^2\bigr).
\]
Substitution in the integral for $\log M_n(v\mathbf1)-\beta kn\Phi_q(v)$
proves the lemma.
\end{proof}

To pass to the limit at a fixed threshold, we also need the following
continuity property.

\begin{Lemma}\label{lem:airy-no-atom}
For every fixed $\beta>0$ and $s\in\R$, the $\operatorname{Airy}_\beta$
point process almost surely has no point at $s$. In particular, $F_\beta$
is continuous on $\R$.
\end{Lemma}

\begin{proof}
By Baslingker, Krishnapur, and Madiman~\cite[Corollary~5(2)]{BKMAssociation},
the $m$ lowest eigenvalues of the stochastic Airy operator have a joint
density for every $m\ge1$. Their negatives are the $m$ largest points of
the $\operatorname{Airy}_\beta$ point process. Taking the countable union
over $m$ proves the claim.
\end{proof}

We now return to the $N$-particle Laguerre ensemble. Fix $a>0$ sufficiently
large and take $N>k$ sufficiently large in terms of $a$. Set
\[
 n:=N-k,\qquad \ell:=2^{4/3}N^{1/3},\qquad b:=4N-\ell a,\qquad
 q:=\frac{b}{4n},
\]
so that $\beta b/2=2\beta nq$, $q\to1$ and $n\delta^{3/2}\to a^{3/2}/2$
as $N\to\infty$ at fixed $a$.

On the event $\{\#\{i:\lambda_i>b\}=k\}$ under \eqref{eq:density} with
$\alpha=0$, list the $k$ eigenvalues above $b$ in uniformly random order as
$bv_1,\ldots,bv_k$ and the remaining $n$ eigenvalues in $(0,b]$ as
$by_1<\cdots<by_n$. In the coordinates of Theorem~\ref{thm:fixed-count},
the interior positions are
\[
 u_i:=\frac{(bv_i-4N)/\ell+a/2}{(a/2)^{1/4}}
      >-(a/2)^{3/4},\qquad 1\le i\le k.
\]
Setting $v_c:=1+\ell a/(2b)=z_*+2k/b$, we have
\[
 v_i=v_c+\frac{\ell(a/2)^{1/4}}{b}u_i.
\]
Without the interaction with the $k$ particles above $b$, the ordered
variables $y_1,\ldots,y_n$ have law $\mu_{n,q}$. Write
$\Delta(\mathbf u):=\prod_{1\le i<j\le k}(u_j-u_i)$. We integrate
out $(y_1,\ldots,y_n)$ in \eqref{eq:density} and divide the
sub-probability law of $\mathbf u=(u_1,\ldots,u_k)$ by $F_N(b/(4N))$.
The resulting measure on $(-(a/2)^{3/4},\infty)^k$ has density
$K_{N,a}\,R_{N,a}(\mathbf u)\,|\Delta(\mathbf u)|^\beta$, where
\begin{equation}\label{eq:soft-fixed-janossy}
 \begin{aligned}
 K_{N,a}
 &:=\frac{N!}{k!\,n!}\bigl(\ell(a/2)^{1/4}\bigr)^{k+\beta k(k-1)/2}
    \frac{Z_{n,0}F_n(q)}{Z_{N,0}F_N(b/(4N))}
    b^{\beta nk}e^{-2\beta nqkv_c}M_n(v_c\mathbf1),\\
 R_{N,a}(\mathbf u)
 &:=e^{-2\beta nq\sum_{i=1}^k(v_i-v_c)}
    \frac{M_n(\mathbf v)}{M_n(v_c\mathbf1)}.
 \end{aligned}
\end{equation}

Since $v_c-1=\delta/(2q)+2k/b>\delta/2$, Lemma~\ref{lem:soft-common-charge}
applies to $M_n(v_c\mathbf1)$. The arcsine integrals defining $\Phi_q$
evaluate to $\Phi_q(1)=-\log4+q$. Integrating
$m_q(1+t)-2q=(\delta-2qt)/\sqrt{t(1+t)}$ from $0$ to $t$ gives,
for $t\in(0,1)$,
\[
 \Phi_q(1+t)-2q(1+t)
 =-\log4-q+2\delta\sqrt t-\tfrac43 t^{3/2}+O(\delta t^{3/2}+t^{5/2}).
\]
Fix $a$ and set $t=\ell h/b$. Then $\log b=\log4+\log n+\log q$,
$n\delta=2^{-2/3}aN^{1/3}-k$ and $n(\log q-q+1)\to0$.
Since $t=2^{-2/3}hN^{-2/3}(1+o_N(1))$, the expansion becomes,
uniformly for $h$ in compact subsets of $(0,\infty)$,
\[
 n\bigl\{\log b+\Phi_q(1+t)-2q(1+t)\bigr\}
 =n(\log n-1)+\Psi_a(h)+o_N(1),\qquad
 \Psi_a(h):=a\sqrt h-\tfrac23 h^{3/2}.
\]
The maximum $\Psi_a(a/2)=(\sqrt2/3)a^{3/2}$ is attained at $h=a/2$,
corresponding to $1+t=v_c$.

As $(b-4N)/\ell=-a$, we have $F_N(b/(4N))\to F_\beta(-a)$ by
\eqref{eq:soft} and Lemma~\ref{lem:airy-no-atom}. For $F_n(q)$ the
rescaled threshold $(b-4n)/(2^{4/3}n^{1/3})$ tends to $-a$, so monotonicity
and continuity at $-a$ imply the same limit. This limit is positive for
large $a$ by \eqref{eq:tail-soft}, whence $F_n(q)/F_N(b/(4N))\to1$.
From \eqref{eq:selberg-laguerre},
\[
 \frac{Z_{n,0}}{Z_{n+k,0}}
 =\frac{(\beta/2)^{\beta nk+k+\beta k(k-1)/2}\Gamma(1+\beta/2)^k}
 {\prod_{j=1}^k\Gamma(1+(n+j)\beta/2)\Gamma(1+(n+j-1)\beta/2)},
\]
and Stirling's formula yields
\[
 e^{\beta kn(\log n-1)}\frac{Z_{n,0}}{Z_{n+k,0}}
 =n^{-k-\beta k^2/2}\left(\frac{\Gamma(1+\beta/2)}{2\pi(\beta/2)^{\beta/2}}\right)^k
  \bigl(1+o_N(1)\bigr).
\]
As $1-\chi(1+t)\sim2\sqrt t$ for $t\downarrow0$ and
$z_*-1\sim v_c-1\sim2^{-5/3}aN^{-2/3}$, both $1-\chi(z_*)\chi(v_c)$ and
$1-\chi(v_c)^2$ are asymptotic to $2^{5/3}\sqrt{a/2}\,N^{-1/3}$. Thus
\[
 \left(\frac{(1-\chi(z_*)\chi(v_c))^2}{1-\chi(v_c)^2}\right)^{k(1-\beta/2)}
 (1-\chi(v_c)^2)^{-\beta k^2}
 =\bigl(2^{5/3}\sqrt{a/2}\,N^{-1/3}\bigr)^{k(1-\beta/2)-\beta k^2}\bigl(1+o_N(1)\bigr).
\]
Using $N!/n!\sim N^k$ and $\ell(a/2)^{1/4}=2^{13/12}a^{1/4}N^{1/3}$,
we collect the powers in \eqref{eq:soft-fixed-janossy}. The identities
\[
 \begin{aligned}
 k+\tfrac{\beta}{2}k(k-1)-\bigl(k(1-\tfrac{\beta}{2})-\beta k^2\bigr)
 &=\tfrac32\beta k^2,\\
 k+\tfrac{\beta}{2}k(k-1)+2\bigl(k(1-\tfrac{\beta}{2})-\beta k^2\bigr)
 &=6p_k,
 \end{aligned}
\]
with $p_k$ as in Subsection~\ref{sec:notation}, show that the powers of $N$
cancel, while the powers of $2$ and $a$ together with
$(2\pi(\beta/2)^{\beta/2})^{-k}$ reduce to
$(\pi\beta^{\beta/2})^{-k}(4\sqrt2\,a^{3/2})^{p_k}$.
At fixed sufficiently large $a$, $n\delta^{3/2}\to a^{3/2}/2$ as
$N\to\infty$. The expansion at $h=a/2$ and
Lemma~\ref{lem:soft-common-charge} at $v=v_c$ therefore imply
\begin{equation}\label{eq:soft-fixed-peak}
 \begin{aligned}
 K_{N,a}
 &=K_a\bigl(1+O(a^{-3/2})+o_N(1)\bigr),\\
 K_a&:=\frac{1}{k!}\left(\frac{\Gamma(1+\beta/2)}{\pi\beta^{\beta/2}}\right)^k
       (4\sqrt2\,a^{3/2})^{p_k}
       e^{(\sqrt2/3)\beta k a^{3/2}}.
 \end{aligned}
\end{equation}

We next expand $R_{N,a}(\mathbf u)$ in \eqref{eq:soft-fixed-janossy} near
$\mathbf u=\mathbf 0$. Fix $c_0$ as in Lemma~\ref{lem:soft-weighted-comparison}
and $0<c_1<\min(c_0/4,1/8)$. For general $\mathbf v$, write
$\mathcal G_{\mathbf v}(z):=\E_{\mu_{n,q,\mathbf v}}S(z)-nm_q(z)$.
Since $v_c-1>\delta/2$, the disk $|z-v_c|\le2c_1\delta$ lies in the disk
of that lemma with $t=v_c-1$. For $|z-v_c|,\max_i|v_i-v_c|\le c_1\delta$,
we use Cauchy's formula for the $z$-derivative and the Cauchy--Schwarz
inequality for the covariance to obtain
\[
 \begin{aligned}
 |\mathcal G_{\mathbf v}(z)|&\le\frac{C}{\delta},\qquad
 |\partial_z\mathcal G_{\mathbf v}(z)|\le\frac{C}{\delta^2},\\
 \partial_{v_j}\mathcal G_{\mathbf v}(z)
 &=\beta\Cov_{\mu_{n,q,\mathbf v}}\bigl(S(z),S(v_j)\bigr)=O(\delta^{-2}).
 \end{aligned}
\]

Choose $\varepsilon>0$ with $2^{-1/4}\varepsilon<c_1$. Then
$\mathcal B_a:=[-\varepsilon a^{3/4},\varepsilon a^{3/4}]^k$ lies in
$(-(a/2)^{3/4},\infty)^k$. At fixed $a$,
$\ell(a/2)^{1/4}/(b\delta)\to 2^{-1/4}a^{-3/4}$ as $N\to\infty$, so for
$\mathbf u\in\mathcal B_a$ and large $N$ the segment
$\mathbf v(\theta):=v_c\mathbf1+\theta(\mathbf v-v_c\mathbf1)$,
$\theta\in[0,1]$, satisfies $\max_i|v_i(\theta)-v_c|\le c_1\delta$.
In the coordinates $\mathbf v$, the ratio $R_{N,a}$ defined
by~\eqref{eq:soft-fixed-janossy} satisfies
\[
 \partial_{v_i}\log R_{N,a}
 =\beta\bigl[n\bigl(m_q(v_i)-2q\bigr)+\mathcal G_{\mathbf v}(v_i)\bigr].
\]
Integrating over $\theta\in[0,1]$ yields
\[
 \log R_{N,a}(\mathbf u)
 =\beta n\sum_{i=1}^k\bigl[\Phi_q(v)-2qv\bigr]_{v_c}^{v_i}
  +\frac{\beta\ell(a/2)^{1/4}}{b}\sum_{i=1}^k u_i
   \int_0^1\mathcal G_{\mathbf v(\theta)}\bigl(v_i(\theta)\bigr)\,\dd\theta.
\]
By the derivative bounds on $\mathcal G_{\mathbf v}$ and
$\ell(a/2)^{1/4}/(b\delta)=O(a^{-3/4})$,
\[
 \frac{\beta\ell(a/2)^{1/4}}{b}\sum_{i=1}^k u_i
 \int_0^1\mathcal G_{\mathbf v(\theta)}\bigl(v_i(\theta)\bigr)\,\dd\theta
 =\gamma_N\sum_{i=1}^k u_i+O(a^{-3/2}|\mathbf u|^2),
\]
where $\gamma_N:=\bigl(\beta\ell(a/2)^{1/4}/b\bigr)\mathcal G_{v_c\mathbf1}(v_c)$
satisfies $\gamma_N=O(a^{-3/4})$.

For each $i$, the equilibrium term satisfies
$\beta n[\Phi_q(v)-2qv]_{v_c}^{v_i}
=\beta\bigl[\Psi_a\bigl(\tfrac a2+(a/2)^{1/4}u_i\bigr)-\Psi_a\bigl(\tfrac a2\bigr)\bigr]+o_N(1)$
uniformly on $\mathcal B_a$. At $h=a/2$,
\[
 \Psi_a'(a/2)=0,\qquad
 \Psi_a''(a/2)=-(a/2)^{-1/2},\qquad
 \Psi_a'''(a/2)=(a/2)^{-3/2},
\]
and $\Psi_a^{(4)}(h)=O(a^{-5/2})$ on $[3a/8,5a/8]$, which contains
$h=a/2+\theta(a/2)^{1/4}u_i$ for $0\le\theta\le1$ and $\mathbf u\in\mathcal B_a$.
Taylor's formula gives
\[
 \Psi_a\bigl(\tfrac a2+(a/2)^{1/4}u_i\bigr)-\Psi_a\bigl(\tfrac a2\bigr)
 =-\tfrac12 u_i^2+\tfrac16(a/2)^{-3/4}u_i^3+O(a^{-3/2}u_i^4).
\]
Set $r_N(\mathbf u):=\log R_{N,a}(\mathbf u)+\tfrac{\beta}{2}|\mathbf u|^2$.
Then, uniformly for $\mathbf u\in\mathcal B_a$,
\[
 r_N(\mathbf u)
 =\gamma_N\sum_{i=1}^k u_i+\frac{\beta}{6}(a/2)^{-3/4}\sum_{i=1}^k u_i^3
  +O\bigl(a^{-3/2}(|\mathbf u|^2+|\mathbf u|^4)\bigr)+o_N(1).
\]
The linear and cubic terms contribute to the $L^1$ error but integrate to
zero against the even Gaussian ensemble density on $\mathcal B_a$. To use
this cancellation for the total mass, we first control the tails.

For $0<y_1<\cdots<y_n<1$ and $v_1,\ldots,v_k>1$, each $\log(y_l-y_j)$ with
$j<l$ and each $\log(v_i-y_j)$ is jointly concave in $(\mathbf v,\mathbf y)$.
The exponential factors in $R_{N,a}$ and $\mu_{n,q}$ are log-affine.
By Pr\'ekopa's theorem~\cite[Theorem~6]{Prekopa}, integration over
$\mathbf y$ preserves log-concavity, so $R_{N,a}$ is log-concave on
$(-(a/2)^{3/4},\infty)^k$.
For large $a$ and then large $N$, the local expansion shows that
$\log R_{N,a}$ is bounded above uniformly on $|\mathbf u|\le1$ and
that $\log R_{N,a}(\mathbf u)\le-\beta/4$ on $|\mathbf u|=1$. Since
$\log R_{N,a}(\mathbf 0)=0$, concavity along rays yields
\[
 \log R_{N,a}(\mathbf u)
 \le|\mathbf u|\log R_{N,a}(\mathbf u/|\mathbf u|)
 \le-\frac{\beta}{4}|\mathbf u|
\]
for $|\mathbf u|\ge1$ in $(-(a/2)^{3/4},\infty)^k$. We extend $R_{N,a}$
by zero outside $(-(a/2)^{3/4},\infty)^k$. Then
\begin{equation}\label{eq:fixed-count-gaussian-envelope}
 R_{N,a}(\mathbf u)\le C e^{-\beta|\mathbf u|/4},\qquad \mathbf u\in\R^k .
\end{equation}

Define $\varphi(\mathbf u):=|\Delta(\mathbf u)|^\beta e^{-\beta|\mathbf u|^2/2}$.
By \eqref{eq:fixed-count-gaussian-envelope}, for large $a$ and $N$,
\[
 \int_{\R^k\setminus\mathcal B_a}|\Delta(\mathbf u)|^\beta
 \bigl(R_{N,a}(\mathbf u)+e^{-\beta|\mathbf u|^2/2}\bigr)\,\dd\mathbf u
 =O\bigl(e^{-\beta\varepsilon a^{3/4}/8}\bigr).
\]
On $\mathcal B_a$ we have $|\Delta|^\beta R_{N,a}=e^{r_N}\varphi$ and
$|r_N(\mathbf u)|\le C a^{-3/4}(|\mathbf u|+|\mathbf u|^3)+o_N(1)$.
By $0\le e^x-1-x\le\tfrac12x^2(e^x+1)$ for $x\in\R$ and
\eqref{eq:fixed-count-gaussian-envelope},
\[
 0\le |\Delta(\mathbf u)|^\beta R_{N,a}(\mathbf u)
       -(1+r_N(\mathbf u))\varphi(\mathbf u)
 \le C r_N(\mathbf u)^2|\Delta(\mathbf u)|^\beta e^{-\beta|\mathbf u|/4}.
\]
The integral of the right-hand side over $\mathcal B_a$ is
$O(a^{-3/2})+o_N(1)$. For the term linear in $r_N$,
\[
 \int_{\mathcal B_a}|r_N(\mathbf u)|\varphi(\mathbf u)\,\dd\mathbf u
 =O(a^{-3/4})+o_N(1),\qquad
 \int_{\mathcal B_a}r_N(\mathbf u)\varphi(\mathbf u)\,\dd\mathbf u
 =O(a^{-3/2})+o_N(1),
\]
where the second estimate uses the cancellation of the linear and cubic
terms in $r_N$ under $\mathbf u\mapsto-\mathbf u$.
Adding the tails outside $\mathcal B_a$, we obtain
\[
 \begin{aligned}
 \int_{\R^k}\Bigl||\Delta(\mathbf u)|^\beta R_{N,a}(\mathbf u)-\varphi(\mathbf u)\Bigr|\,\dd\mathbf u
 &=O(a^{-3/4})+o_N(1),\\
 \int_{\R^k}|\Delta(\mathbf u)|^\beta R_{N,a}(\mathbf u)\,\dd\mathbf u
 &=Z_{\mathrm G}+O(a^{-3/2})+o_N(1),
 \end{aligned}
\]
where, by the Gaussian Selberg integral~\cite{ForresterBook},
\begin{equation}\label{eq:fixed-count-gaussian-selberg}
 Z_{\mathrm G}:=\int_{\R^k}\varphi(\mathbf u)\,\dd\mathbf u
 =(2\pi)^{k/2}\beta^{-k/2-\beta k(k-1)/4}
 \prod_{j=1}^k\frac{\Gamma(1+j\beta/2)}{\Gamma(1+\beta/2)} .
\end{equation}

By \eqref{eq:soft-fixed-janossy}, the sub-probability law of $\mathbf u$
on $\{\#\{i:\lambda_i>b\}=k\}$, divided by $F_N(b/(4N))K_a$, has density
$f_{N,a}$ on $\R^k$, where
\[
 f_{N,a}(\mathbf u)
 :=\frac{K_{N,a}}{K_a}\,R_{N,a}(\mathbf u)\,|\Delta(\mathbf u)|^\beta,
 \qquad
 \int_{\R^k}f_{N,a}(\mathbf u)\,\dd\mathbf u
 =\frac{\Prob(\#\{i:\lambda_i>b\}=k)}{F_N(b/(4N))K_a}.
\]
By \eqref{eq:soft-fixed-peak}, $K_{N,a}/K_a=1+O(a^{-3/2})+o_N(1)$.
Thus the $L^1$ error and mass estimates above hold with $f_{N,a}$ in
place of $|\Delta|^\beta R_{N,a}$.

On the event that $(-a,\infty)$ contains $k$ $\operatorname{Airy}_\beta$
points, rescale them by $x\mapsto(x+a/2)/(a/2)^{1/4}$ and list them in
uniformly random order. Let $\mu_a$ be their sub-probability law divided
by $F_\beta(-a)K_a$. At fixed large $a$, joint convergence of the top $k+1$
eigenvalues~\cite[Theorems~1.1 and~1.4]{RRV} and Lemma~\ref{lem:airy-no-atom}
give $\Prob(\#\{i:\lambda_i>b\}=k)\to F_{\beta,k}(-a)$.
Since $F_N(b/(4N))\to F_\beta(-a)>0$, the measures
$f_{N,a}(\mathbf u)\,\dd\mathbf u$ converge weakly to $\mu_a$ by the
continuous mapping theorem. In particular,
\[
 \mu_a(\R^k)
 =\lim_{N\to\infty}\int_{\R^k}f_{N,a}(\mathbf u)\,\dd\mathbf u
 =\frac{F_{\beta,k}(-a)}{F_\beta(-a)K_a}
 =Z_{\mathrm G}+O(a^{-3/2}).
\]
Define the Gaussian
$\beta$-ensemble law $\Prob_{\mathrm G}$ on $\R^k$ by
\[
 \dd\Prob_{\mathrm G}(\mathbf u)
 :=Z_{\mathrm G}^{-1}\varphi(\mathbf u)\,\dd\mathbf u.
\]
As in \eqref{eq:fixed-count-tv-limit},
\[
 \|\mu_a-Z_{\mathrm G}\Prob_{\mathrm G}\|_{\mathrm{TV}}
 \le\liminf_{N\to\infty}
    \int_{\R^k}|f_{N,a}(\mathbf u)-\varphi(\mathbf u)|\,\dd\mathbf u
 =O(a^{-3/4}).
\]
The conditional law of the rescaled positions of the $k$
$\operatorname{Airy}_\beta$ points in $(-a,\infty)$ is $\mu_a/\mu_a(\R^k)$,
and normalizing $\mu_a$ shows that
$\|\mu_a/\mu_a(\R^k)-\Prob_{\mathrm G}\|_{\mathrm{TV}}=O(a^{-3/4})$.

Finally, we multiply $K_a$ in \eqref{eq:soft-fixed-peak} by the
Gaussian integral \eqref{eq:fixed-count-gaussian-selberg}.
Since $\tfrac k2+\tfrac{\beta}{4}k(k-1)+\tfrac{\beta}{2}k=k-p_k$,
\[
 \begin{aligned}
 \frac{F_{\beta,k}(-a)}{F_\beta(-a)}
 &=K_a Z_{\mathrm G}\bigl(1+O(a^{-3/2})\bigr)\\
 &=\left(\frac{1}{k!}\prod_{j=1}^k\frac{2\Gamma(1+j\beta/2)}{\sqrt{2\pi}}\right)
   \beta^{-(k-p_k)}
   (4\sqrt2\,a^{3/2})^{p_k}e^{(\sqrt2/3)\beta k a^{3/2}}
   \bigl(1+O(a^{-3/2})\bigr)\\
 &=A_k\,(4\sqrt2\,\beta a^{3/2})^{p_k}
   e^{(\sqrt2/3)\beta k a^{3/2}}\bigl(1+O(a^{-3/2})\bigr),
 \end{aligned}
\]
proving the soft-edge part of Theorem~\ref{thm:fixed-count}.

\section{Large-gap asymptotics in the bulk}\label{sec:circular-bulk}
\subsection{Circular arc probability and its logarithmic derivative}

For $N$ particles $t_j=e^{i\theta_j}$ on the unit circle with angles
$\theta_1,\ldots,\theta_N\in[0,2\pi)$, the circular $\beta$-ensemble has joint
angular density proportional to $\prod_{1\le j<l\le N}|t_j-t_l|^\beta$. For
$0<\phi<\pi$, write $P_N(\phi)$ for the probability that all angles lie in
$[\phi,2\pi-\phi]$ and $\Prob_\phi$ for the corresponding conditional law.

Define $c_\phi:=\cos(\phi/2)$, $s_\phi:=\sin(\phi/2)$, $w:=4s_\phi^2$, and
\[
 W(z):=(z-e^{i\phi})(z-e^{-i\phi})=(z-1)^2+wz,
\]
so that $W(1)=w$. For $z$ distinct from the particles, define
\[
 S(z):=\sum_{j=1}^N\frac1{z-t_j},\qquad s(z):=\frac{S(z)}{N},\qquad
 T:=\sum_{j=1}^N t_j .
\]
For $z\ne0$ off the allowed arc $\{e^{i\theta}:\phi\le\theta\le2\pi-\phi\}$,
the test function $f_z(t):=W(t)/(z-t)=W(z)/(z-t)-t-(z-2+w)$ vanishes at
$e^{\pm i\phi}$. By \eqref{eq:circular-divergence}, the angular
divergences of the functions $1$ and $t$ are $0$ and
$(i\beta/2)(N+2/\beta-1)T$, respectively.
For $(z-t)^{-1}$ the angular divergence is $(i\beta/2)$ times
\[
 \begin{aligned}
 &z\bigl(S(z)^2+S'(z)\bigr)-(N-1)S(z)-\frac{2}{\beta}\bigl(zS(z)\bigr)'\\
 &\qquad=\frac{(2zS(z)-N)^2-N^2}{4z}-(2/\beta-1)\bigl(zS(z)\bigr)',
 \end{aligned}
\]
so by linearity
\begin{equation}\label{eq:circular-ward-square}
 \frac{2\mathcal D_{f_z}}{i\beta}
 =\frac{W(z)}{4z}\bigl[(2zS(z)-N)^2-N^2\bigr]
   -(2/\beta-1)W(z)(zS(z))'-(N+2/\beta-1)T .
\end{equation}
For $\psi\equiv1$ and $f(t)=e^{-i\phi}-t$, we have $Z(\phi)=P_N(\phi)$
and $f(e^{i\phi})=-2i\sin\phi$. Hence \eqref{eq:circular-boundary} of
Lemma~\ref{lem:circular-ward} becomes
\[
 \partial_\phi\log P_N(\phi)=\frac{\beta(N+2/\beta-1)}{2\sin\phi}\,\E_\phi T .
\]
By Lemma~\ref{lem:circular-ward}(ii) with $\psi\equiv1$ and $F=1$,
$\E_\phi\mathcal D_{f_z}=0$. Taking expectations in
\eqref{eq:circular-ward-square} at $z=1$ eliminates $\E_\phi T$ and yields
\begin{equation}\label{eq:circular-pressure-identity}
 \partial_\phi\log P_N(\phi)
 =\frac{\beta w}{2\sin\phi}
  \left[-\frac{N^2}{4}+\E_\phi\bigl(S(1)-N/2\bigr)^2
                      -(2/\beta-1)\E_\phi\bigl(S(1)+S'(1)\bigr)\right].
\end{equation}
Here $\E_\phi S(1)=N/2$ by reflection symmetry, since
$(1-t)^{-1}+(1-\bar t)^{-1}=1$.

\subsection{Moment estimates for a small excluded arc}

\begin{Lemma}\label{lem:circular-coarse}
For fixed $\beta>0$ and all $0<\phi\le1/2$ with $N\phi\ge1$,
\begin{equation}\label{eq:circular-gap-lower}
 P_N(\phi)\ge e^{-C(N\phi)^2}.
\end{equation}
Fix $K_1\ge0$ and $r\ge1$. If $0<\phi\le(2K_1+2)^{-1}$ and
$N\phi\ge1$, then for every $z=1+\phi\zeta$ with
$|\Re\zeta|\le K_1$ and $|\Im\zeta|\le1/3$,
\begin{equation}\label{eq:circular-coarse}
 \|s(z)\|_{r,\phi}\le C_{r,K_1},\qquad
 \left\|\frac1N\sum_{j=1}^N|z-t_j|^{-2}\right\|_{r,\phi}\le\frac{C_{r,K_1}}{\phi}.
\end{equation}
Both estimates in \eqref{eq:circular-coarse} also hold at $z=1$ for
$0<\phi\le1/2$, $N\phi\ge1$, and $r=2\lceil(N\phi)^2\rceil$, with constants
independent of $N$ and $\phi$.
\end{Lemma}

\begin{proof}
Define $z_0:=1-\phi$, so $z_0\ge1/2$ for $\phi\le1/2$. Set
$Q:=z_0s(z_0)^2-s(z_0)$. With $f(t)=(z_0-t)^{-1}$, we have
$2\mathcal D_f/(i\beta)=N^2Q-(2/\beta-1)\left.(zS(z))'\right|_{z=z_0}$. For
real $0<z<1$, the Poisson kernel identity reads
\begin{equation}\label{eq:circular-poisson}
 1-2z\Re s(z)=\frac{1-z^2}{N}\sum_j |z-t_j|^{-2}>0 .
\end{equation}
Since $z_0\ge1/2$ and $1-z_0^2\asymp\phi$, the definition of $Q$ and
\eqref{eq:circular-poisson} give
\[
 |s(z_0)|\le C(1+|Q|)^{1/2},
 \qquad
 \frac1N\sum_{j=1}^N|z_0-t_j|^{-2}
 =\frac{1-2z_0\Re s(z_0)}{1-z_0^2}
 \le\frac{C}{\phi}(1+|Q|)^{1/2},
\]
and hence, using $\left.(zS(z))'\right|_{z=z_0}=-\sum_j t_j/(z_0-t_j)^2$,
\[
 \frac{1}{N^2}\bigl|\left.(zS(z))'\right|_{z=z_0}\bigr|
 \le\frac{1}{N^2}\sum_{j=1}^N|z_0-t_j|^{-2}
 \le\frac{C}{N\phi}(1+|Q|)^{1/2}.
\]
Since $\partial_{\theta_j}Q=(2z_0s(z_0)-1)it_j/[N(z_0-t_j)^2]$ and
$|z_0-t_j|\ge\phi$,
\[
 \sum_{j=1}^N\left|\frac{\partial_{\theta_j}Q}{z_0-t_j}\right|
 \le\frac{|2z_0s(z_0)-1|}{N\phi}\sum_{j=1}^N|z_0-t_j|^{-2}
 \le\frac{C}{\phi^2}(1+|Q|).
\]
For any integer $k\ge1$, we apply \eqref{eq:circular-ward} under the
unrestricted law with $F=\overline Q|Q|^{2k-2}$. In this proof, $\|\cdot\|_r$
denotes the unrestricted $L^r$ norm. By the preceding bounds and
$|\partial_{\theta_j}F|\le(2k-1)|Q|^{2k-2}|\partial_{\theta_j}Q|$,
\[
 \E|Q|^{2k}
 \le\frac{C}{N\phi}\E\bigl[|Q|^{2k-1}(1+|Q|)^{1/2}\bigr]
    +\frac{Ck}{(N\phi)^2}\E\bigl[|Q|^{2k-2}(1+|Q|)\bigr].
\]
We apply H\"older's inequality and, when $\|Q\|_{2k}>0$, divide by
$\|Q\|_{2k}^{2k-2}$ to obtain
\[
 \|Q\|_{2k}^2\le\frac C{N\phi}\bigl(\|Q\|_{2k}+\|Q\|_{2k}^{3/2}\bigr)
   +\frac{Ck}{(N\phi)^2}\bigl(1+\|Q\|_{2k}\bigr).
\]
Young's inequality then implies, with $C$ depending only on $\beta$,
\begin{equation}\label{eq:circular-free-moments}
 \|Q\|_{2k}\le C\left(\frac{1+\sqrt k}{N\phi}+\frac{k}{(N\phi)^2}\right).
\end{equation}
Hence $\|s(z_0)\|_{2k}\le C(1+\|Q\|_{2k})^{1/2}$ is uniformly bounded whenever
$k/(N\phi)^2$ is bounded.

For \eqref{eq:circular-gap-lower}, view angles in $(-\pi,\pi]$, define
$I:=[-2\phi,2\phi]$, and let $n_I$ be the number of particles with
$\theta_j\in I$. Each such particle satisfies $|z_0-t_j|\le3\phi$,
whence $n_I\le CN\phi(1+|s(z_0)|)$ by \eqref{eq:circular-poisson}. Since
$\|s(z_0)\|_2\le C$ by \eqref{eq:circular-free-moments}, Markov's inequality
implies that $|s(z_0)|$ is bounded by a fixed constant on an event of
probability at least $1/2$. On this event, $n_I\le CN\phi$.
For $\theta_j\notin I$ we have $|1-t_j|\ge c|z_0-t_j|$, so on the same event
$\sum_{\theta_j\notin I}|1-t_j|^{-2}\le CN/\phi$ by
\eqref{eq:circular-poisson}. Using
$|z_0-t_j|\ge\phi$ and the identity
$(1-t_j)^{-1}=(z_0-t_j)^{-1}-\phi/[(1-t_j)(z_0-t_j)]$, we obtain
\[
 \begin{aligned}
 \left|\sum_{\theta_j\notin I}\frac{1}{1-t_j}\right|
 &=\left|S(z_0)-\sum_{\theta_j\in I}\frac{1}{z_0-t_j}
         -\phi\sum_{\theta_j\notin I}\frac{1}{(1-t_j)(z_0-t_j)}\right|\\
 &\le N|s(z_0)|+\frac{n_I}{\phi}
      +\phi\sum_{\theta_j\notin I}\frac{1}{|1-t_j|\,|z_0-t_j|}
  \le CN.
 \end{aligned}
\]
Hence the event
\begin{equation}\label{eq:circular-outside}
 n_I\le CN\phi,\qquad
 \left|\sum_{\theta_j\notin I}(1-t_j)^{-1}\right|\le CN,\qquad
 \sum_{\theta_j\notin I}|1-t_j|^{-2}\le\frac{CN}{\phi}
\end{equation}
has probability at least $1/2$ and depends only on $n_I$ and the angles
outside $I$. On the event \eqref{eq:circular-outside}, condition on $n_I$ and
the exterior angles, and define the exterior log-potential on $I$ by
$\ell(\theta):=\beta\sum_{\theta_j\notin I}\log|e^{i\theta}-t_j|$. Then
\[
 \ell''(\theta)=-\frac{\beta}{4}\sum_{\theta_j\notin I}
   \sin^{-2}\!\left(\frac{\theta-\theta_j}{2}\right)\le0 ,
\]
so $\ell$ is concave on $I$. By the second bound in \eqref{eq:circular-outside},
\[
 \ell'(0)=\frac{\beta}{2}\sum_{\theta_j\notin I}\cot(-\theta_j/2)
 =\frac{i\beta}{2}\sum_{\theta_j\notin I}\left(\frac{2}{1-t_j}-1\right)=O(N).
\]
For $\theta\in[-3\phi/2,3\phi/2]$ and $\theta_j\notin I$, the circular
distance from $\theta$ to $\theta_j$ is at least $|\theta_j|/4$. The third
bound in \eqref{eq:circular-outside} therefore implies
$0\le-\ell''(\theta)\le CN/\phi$. Concavity on $I$ and Taylor's formula at $0$
on $[-3\phi/2,3\phi/2]$ give
\[
 \begin{aligned}
 \ell(\theta)&\le\ell(0)+\ell'(0)\theta\le\ell(0)+CN\phi, && \theta\in I,\\
 \ell(\theta)&\ge\ell(0)+\ell'(0)\theta
               -\frac{\theta^2}{2}\sup_{[-3\phi/2,3\phi/2]}|\ell''|
              \ge\ell(0)-CN\phi, && \theta\in[-3\phi/2,3\phi/2].
 \end{aligned}
\]
By symmetry, relabel the $n_I$ angles in $I$ as
$\theta_1,\ldots,\theta_{n_I}$. Now map $I=[-2\phi,2\phi]$ affinely onto
$[5\phi/4,3\phi/2]\subset I\setminus(-\phi,\phi)$ via
$\tilde\theta_l:=\tfrac{11}{8}\phi+\tfrac{1}{16}\theta_l$, with Jacobian
$16^{-n_I}$. We compare the chord lengths using $\sin x/x\asymp 1$
on $(0,2\phi]$ and the weights using the bounds on $\ell$ above. Thus
\[
 |e^{i\tilde\theta_l}-e^{i\tilde\theta_m}|\ge c|e^{i\theta_l}-e^{i\theta_m}|,
 \qquad
 e^{\ell(\tilde\theta_l)-\ell(\theta_l)}\ge e^{-CN\phi}.
\]
We write the conditional probability that all $n_I$ interior angles lie in
$[5\phi/4,3\phi/2]$ as a ratio of integrals and make this change of
variables in its numerator; then
\[
 \frac{\displaystyle\int_{[5\phi/4,3\phi/2]^{n_I}}
       \prod_{l<m}|e^{i\tilde\theta_l}-e^{i\tilde\theta_m}|^\beta
       \prod_{l=1}^{n_I}e^{\ell(\tilde\theta_l)}\,\dd\tilde\theta_l}
      {\displaystyle\int_{I^{n_I}}
       \prod_{l<m}|e^{i\theta_l}-e^{i\theta_m}|^\beta
       \prod_{l=1}^{n_I}e^{\ell(\theta_l)}\,\dd\theta_l}
 \ge 16^{-n_I}\,c^{\beta\binom{n_I}{2}}\,e^{-CN\phi n_I}
 \ge e^{-C(n_I+n_I^2+N\phi n_I)}.
\]
Since $n_I\le CN\phi$ on the event \eqref{eq:circular-outside} of probability
at least $1/2$, taking expectations proves \eqref{eq:circular-gap-lower}.

For $1\le r\le 2k$, H\"older's inequality gives
\[
 \|s(z_0)\|_{r,\phi}\le\|s(z_0)\|_{2k}P_N(\phi)^{-1/(2k)}.
\]
Take $k=\lceil(N\phi)^2+r/2\rceil$ in this inequality. By
\eqref{eq:circular-free-moments} and \eqref{eq:circular-gap-lower},
$\|s(z_0)\|_{r,\phi}\le C_r$ for every fixed $r$, and
$\|s(z_0)\|_{r,\phi}\le C$ at $r=2\lceil(N\phi)^2\rceil$.

For $0<\phi\le(2K_1+2)^{-1}$, we have $\phi\le1/2$ and
$\Re z=1+\phi\Re\zeta\ge1/2$ on $|\Re\zeta|\le K_1$, $|\Im\zeta|\le1/3$. For
any $t=e^{i\theta}$ with $\theta\in(-\pi,\pi]$ on the allowed arc,
\[
 |z-t|\ge
 \begin{cases}
  |\Im t|-|\Im z|\ge\dfrac{2\phi}{\pi}-\dfrac{\phi}{3}, & |\theta|\le\pi/2,\\[8pt]
  \Re z-\Re t>\dfrac12, & |\theta|>\pi/2.
 \end{cases}
\]
Since $|z-t_j|\ge c\phi$ and $|z-z_0|\le C_{K_1}\phi$, we have
$|z_0-t_j|\le C_{K_1}|z-t_j|$ by the triangle inequality.
With this comparison, the resolvent identity and \eqref{eq:circular-poisson}
imply
\[
 \begin{aligned}
 |s(z)-s(z_0)|
 &\le\frac{|z-z_0|}{N}\sum_{j=1}^N\frac{1}{|z-t_j|\,|z_0-t_j|}
  \le\frac{C_{K_1}\phi}{N}\sum_{j=1}^N|z_0-t_j|^{-2}
  \le C_{K_1}\bigl(1+|s(z_0)|\bigr),\\
 \frac1N\sum_{j=1}^N|z-t_j|^{-2}
 &\le\frac{C_{K_1}}{N}\sum_{j=1}^N|z_0-t_j|^{-2}
  \le\frac{C_{K_1}}{\phi}\bigl(1+|s(z_0)|\bigr).
 \end{aligned}
\]
Taking $\|\cdot\|_{r,\phi}$ norms proves \eqref{eq:circular-coarse}.
With $K_1=0$ the same argument applies at $z=1$ for
$r=2\lceil(N\phi)^2\rceil$.
\end{proof}

\subsection{Conditioned resolvent near the gap midpoint}

Lemma~\ref{lem:circular-coarse} bounds the moments of the normalized
resolvent $s(z)$ near the midpoint of a small gap. To expand the
logarithmic derivative in~\eqref{eq:circular-pressure-identity}, we
estimate the difference between $s(z)$ and the Stieltjes transform of
the equilibrium measure on the allowed arc.

For $z$ off the allowed arc $\{e^{i\theta}:\phi\le\theta\le2\pi-\phi\}$,
choose the holomorphic square root $\sqrt{W(z)}$ that is positive on
$(0,\infty)$. Let $\sigma_\phi$ be the equilibrium probability measure on this
arc under which $x=\cos(\theta/2)$ has the arcsine law on $[-c_\phi,c_\phi]$
for $t=e^{i\theta}$. For real $0<z<1$, reflection symmetry and the arcsine
integral give
\[
 \int\frac{z+t}{z-t}\,\dd\sigma_\phi(t)
 =-(1-z^2)\int\frac{\dd\sigma_\phi(t)}{(1+z)^2-4zx^2}
 =\frac{z-1}{\sqrt{W(z)}}.
\]
By analytic continuation, the Stieltjes transform of $\sigma_\phi$ off the
allowed arc is
\begin{equation}\label{eq:circular-equilibrium}
 m_\phi(z):=\int\frac{\dd\sigma_\phi(t)}{z-t}
 =\frac1{2z}\left(1+\frac{z-1}{\sqrt{W(z)}}\right),
\end{equation}
with a removable singularity at $z=0$.

\begin{Lemma}\label{lem:circular-resolvent}
There exist fixed constants $\phi_0\in(0,1/2]$ and $r_1>0$ such that,
with $h:=\phi$ for $\phi\le\phi_0$ and $h:=1$ for $\phi>\phi_0$, for
every fixed $r\ge1$, all sufficiently large $N$, and all $\phi\in[1/N,\pi)$,
we have
\[
 \left\|\sup_{|z-1|\le r_1h}|S(z)-Nm_\phi(z)|\right\|_{r,\phi}
 \le\frac{C_r}{h}.
\]
\end{Lemma}

\begin{proof}
At $z=1$, each $(1+t_j)/(1-t_j)$ is purely imaginary and
$2s(1)-1=N^{-1}\sum_{j=1}^N(1+t_j)/(1-t_j)$. By Lemma~\ref{lem:circular-coarse},
for $0<\phi\le1/2$ and $N\phi\ge1$, we have
$\|2s(1)-1\|_{2\lceil(N\phi)^2\rceil,\phi}\le C_0$ with $C_0$ independent of $N$
and $\phi$. Define
$K_0:=\max(2,eC_0)$.

For any $h>0$, the conformal coordinate
\[
 \xi(z):=\frac{z-1}{h\sqrt z},\qquad \Re z>0,\ \sqrt1=1,
\]
maps $\{\Re z>0\}$ biholomorphically onto its image. Its restriction to
$(0,\infty)$ is strictly increasing with range $(-\infty,\infty)$.
The inverse map and the derivative of $\xi$ are
\[
 z(\xi)=\left(\frac{h\xi+\sqrt{h^2\xi^2+4}}{2}\right)^2,\qquad
 \xi'(z)=\frac{z+1}{2hz^{3/2}}.
\]

When $h=\phi$, $z(\xi)=1+\phi\xi+O(\phi^2\xi^2)$ uniformly on
$[-K_0-\tfrac32,\tfrac32]\times[-1/4,1/4]$. Fix $\phi_0\in(0,(2K_0+6)^{-1}]$
so small that, for every $0<\phi\le\phi_0$ and
$\xi\in[-K_0-\tfrac32,\tfrac32]\times[-1/4,1/4]$,
\[
 \{u:|u-z(\xi)|\le\phi/24\}
 \subset\{1+\phi\zeta:|\Re\zeta|\le K_0+2,\ |\Im\zeta|\le1/3\}
 \subset\{\Re u\ge1/2\}.
\]
Now let $h$ be as in the statement. When $\phi>\phi_0$, $z(\xi)$ maps
$[-K_0-\tfrac32,\tfrac32]$ onto a compact subsegment of $(0,\infty)$ uniformly
separated from $\{e^{i\theta}:\phi_0\le\theta\le2\pi-\phi_0\}$. Fix sufficiently
small $r_0\in(0,1/8]$ and $c_1\in(0,1/24]$, and define the nested rectangles
\[
 D:=[-K_0-1,1]\times[-r_0,r_0]
 \subset\widetilde D:=[-K_0-\tfrac32,\tfrac32]\times[-2r_0,2r_0].
\]
Then for all $\phi\in[1/N,\pi)$ and all $\xi\in\widetilde D$, every $u$ in the
disk $|u-z(\xi)|\le c_1 h$ satisfies
\[
 \Re u>0,\qquad
 \operatorname{dist}\bigl(u,\{e^{i\theta}:\phi\le\theta\le2\pi-\phi\}\bigr)\ge c_1 h,\qquad
 |W(u)|\asymp h^2,
\]
and both bounds of \eqref{eq:circular-coarse} hold on this disk with $h$ in
place of $\phi$, deterministically when $\phi>\phi_0$.

With $z=z(\xi)$, define
\[
 Y(\xi):=\frac{\sqrt{W(z)}}{h\sqrt z}\bigl(2zs(z)-1\bigr),\qquad
 H(\xi):=Y(\xi)^2-\xi^2,
\]
so that, by \eqref{eq:circular-equilibrium},
$Y(\xi)-\xi=\bigl(2\sqrt{zW(z)}/(Nh)\bigr)(S(z)-Nm_\phi(z))$. At $\xi=0$,
where $z=1$, $Y(0)=(\sqrt w/h)(2s(1)-1)$ is purely imaginary. For
$\phi\le\phi_0$, we have $h=\phi$ and $\sqrt w\le\phi$. Since $K_0\ge eC_0$,
Markov's inequality with exponent $2\lceil(N\phi)^2\rceil$ gives
\[
 \Prob_\phi(|Y(0)|>K_0)\le\left(\frac{C_0}{K_0}\right)^{2\lceil(N\phi)^2\rceil}
 \le e^{-2(N\phi)^2}.
\]
When $\phi>\phi_0$, we have $h=1$, and every $t_j$ on the allowed arc
satisfies $|1-t_j|=2\sin(\theta_j/2)\ge\sqrt w$ and $|1+t_j|\le2$, whence
$|Y(0)|=(\sqrt w/N)\bigl|\sum_{j=1}^N(1+t_j)/(1-t_j)\bigr|\le2\le K_0$
deterministically.

Because $W(z)/z=h^2\xi(z)^2+w$, \eqref{eq:circular-ward-square} reads
\[
 \frac{2\mathcal D_{f_z}}{i\beta}
 =\frac{N^2h^2}{4}H(\xi)-\frac{N^2w}{4}
   -(2/\beta-1)W(z)(zS(z))'-(N+2/\beta-1)T.
\]
Differentiating in $z$ gives
\[
 \frac{2\mathcal D_{\partial_z f_z}}{i\beta}
 =\frac{N^2h^2}{4}\xi'(z)H'(\xi)-(2/\beta-1)\partial_z\bigl[W(z)(zS(z))'\bigr].
\]
Throughout $\widetilde D$,
\[
 |z|\asymp1,\qquad
 |\xi'(z)|\asymp h^{-1},\qquad
 |W(z)|\asymp h^2,\qquad
 |W'(z)|=O(h),\qquad
 |z-t_j|\ge c_1 h.
\]
By \eqref{eq:circular-coarse} and Cauchy's formula on the disk
$|u-z|\le c_1 h$,
\[
 \|S'(z)\|_{r,\phi}=O_r(N/h),\qquad
 \|S''(z)\|_{r,\phi}=O_r(N/h^2),\qquad
 \bigl\|\partial_z\bigl[W(z)(zS(z))'\bigr]\bigr\|_{r,\phi}\le C_r N.
\]
The derivative $\partial_z f_z(t)=-W(t)/(z-t)^2$ vanishes at $e^{\pm i\phi}$
and satisfies $|\partial_z f_z(t_j)|\le C$. Indeed,
$|t_j-e^{\pm i\phi}|\le C|z-t_j|$ by the triangle inequality, since
$|z-e^{\pm i\phi}|\le Ch$ and $|z-t_j|\ge c_1 h$. Moreover,
the preceding bounds imply $\|Y(\xi)\|_{r,\phi}+\|Y'(\xi)\|_{r,\phi}\le C_r$
on $\widetilde D$ for every fixed $r\ge1$. The angular derivatives are
$\partial_{\theta_j}s(z)=it_j/[N(z-t_j)^2]$ and
$\partial_{\theta_j}s'(z)=-2it_j/[N(z-t_j)^3]$. In $\partial_{\theta_j}Y'$
the factor $|\xi'(z)|^{-1}=O(h)$ compensates for the extra denominator
since $|z-t_j|\ge c_1 h$. Recalling $H'(\xi)=2Y(\xi)Y'(\xi)-2\xi$, we obtain
\[
 \begin{aligned}
 |\partial_{\theta_j}Y(\xi)|+|\partial_{\theta_j}Y'(\xi)|
 &\le\frac{C}{N|z-t_j|^2},\\
 \sum_{j=1}^N\bigl|\partial_z f_z(t_j)\,\partial_{\theta_j}H'(\xi)\bigr|
 &\le C\bigl(|Y(\xi)|+|Y'(\xi)|\bigr)\frac1N\sum_{j=1}^N|z-t_j|^{-2}.
 \end{aligned}
\]
By \eqref{eq:circular-coarse} and Cauchy--Schwarz, the
$\|\cdot\|_{r,\phi}$ norm of this sum is at most $C_r/h$. For an integer
$k\ge1$, take $\psi\equiv1$, $f=\partial_z f_z$, and
$F=\overline{H'(\xi)}|H'(\xi)|^{2k-2}$. Then \eqref{eq:circular-ward}
of Lemma~\ref{lem:circular-ward}(ii) reads
\[
 \frac{N^2h^2\xi'(z)}{4}\E_\phi|H'(\xi)|^{2k}
 =(2/\beta-1)\E_\phi\bigl[F\,\partial_z\bigl(W(z)(zS(z))'\bigr)\bigr]
  -\frac{2}{i\beta}\E_\phi\sum_{j=1}^N\partial_z f_z(t_j)\,\partial_{\theta_j}F.
\]
We divide by $\tfrac14 N^2h^2\xi'(z)$, which has modulus $\asymp N^2h$, and
apply H\"older's inequality to obtain
\[
 \|H'(\xi)\|_{2k,\phi}^{2k}
 \le\frac{C_k}{Nh}\|H'(\xi)\|_{2k,\phi}^{2k-1}
   +\frac{C_k}{(Nh)^2}\|H'(\xi)\|_{2k,\phi}^{2k-2},
\]
so $\|H'(\xi)\|_{2k,\phi}\le C_k/(Nh)$ for all $\xi\in\widetilde D$.
For $2k\ge r$, Cauchy's formula on $\partial\widetilde D$ and
H\"older's inequality imply
\begin{equation}\label{eq:circular-differentiated}
 \left\|\sup_D|H'|\right\|_{r,\phi}\le\frac{C_r}{Nh},\qquad
 \left\|\sup_D|Y|\right\|_{r,\phi}\le C_r.
\end{equation}

Set $\varepsilon:=\sup_D|H'|$ and
$\widetilde Y(\zeta):=iY(i\zeta)$ on $-iD=[-r_0,r_0]\times[-1,K_0+1]$.
This rectangle contains the closed $r_0$-neighborhood of $[0,iK_0]$.
On $\{|Y(0)|\le K_0\}$ we have $\widetilde Y(0)\in[-K_0,K_0]$, and
$\widetilde Y(\zeta)^2-\zeta^2=-H(i\zeta)$. Since $0<z<1$ at
$\xi=-r_0$, \eqref{eq:circular-poisson} gives $\Re(2zs(z)-1)<0$. Since
$\sqrt{W(z)}$ and $\sqrt z$ are positive there,
\[
 \Re\frac{\widetilde Y(ir_0)}{ir_0}
 =\frac{\Re Y(-r_0)}{r_0}<0 .
\]
We can therefore apply Lemma~\ref{lem:inversion} to $\widetilde Y$ on
$-iD$ with $q=1/2$, $K=K_0$, $\rho_0=\rho=r_0$, and evaluation point
$ir_0$. For some fixed $\varepsilon_0>0$, on the event
$\{|Y(0)|\le K_0,\ \varepsilon\le\varepsilon_0\}$ we have
\[
 \sup_{|\xi|\le r_0}|Y(\xi)-\xi|
 =\sup_{|\zeta|\le r_0}|\widetilde Y(\zeta)+\zeta|
 \le C\varepsilon .
\]

By \eqref{eq:circular-differentiated} and Markov's inequality,
$\Prob_\phi(\varepsilon>\varepsilon_0)\le C_r(Nh)^{-2r}$, while
$\Prob_\phi(|Y(0)|>K_0)$ vanishes for $\phi>\phi_0$ and is at most
$e^{-2(N\phi)^2}$ for $\phi\le\phi_0$. The Cauchy--Schwarz inequality and
the $L^{2r}$ bound on $\sup_D|Y|$ in \eqref{eq:circular-differentiated} then
give
\[
 \begin{aligned}
 \left\|\sup_{|\xi|\le r_0}|Y(\xi)-\xi|\right\|_{r,\phi}
 &\le C\|\varepsilon\|_{r,\phi}
    +\left\|\sup_D|Y|+r_0\right\|_{2r,\phi}
   \Prob_\phi\bigl(\{|Y(0)|>K_0\}\cup\{\varepsilon>\varepsilon_0\}\bigr)^{1/(2r)}\\
 &\le\frac{C_r}{Nh}.
 \end{aligned}
\]
Since $S-Nm_\phi=\bigl(Nh/(2\sqrt{zW(z)})\bigr)(Y-\xi)$ and
$|\sqrt{zW(z)}|\asymp h$ on $|\xi|\le r_0$, choosing $r_1\in(0,1/2]$ small
enough that $|z-1|\le r_1 h$ implies $|\xi(z)|\le r_0$ completes the proof.
\end{proof}

\subsection{Uniform expansion of the logarithmic derivative}

\begin{Lemma}\label{lem:circular-mean-cov}
Let $h$ be as in Lemma~\ref{lem:circular-resolvent}, and define
\[
 \mathcal G_N(z):=\E_\phi S(z)-Nm_\phi(z),\qquad
 B(z,u):=\Cov_\phi(S(z),S(u)).
\]
Uniformly for all sufficiently large $N$ and all $\phi\in[1/N,\pi)$, we have
\begin{align}
 \mathcal G_N'(1)&=(2/\beta-1)\left(\frac1{16}-\frac1{4w}\right)+O\bigl((Nh^3)^{-1}\bigr),
 \label{eq:circular-mean-derivative}\\
 B(1,1)&=-\frac{c_\phi^2}{2\beta w}+O\bigl((Nh^3)^{-1}\bigr).
 \label{eq:circular-covariance}
\end{align}
\end{Lemma}

\begin{proof}
For $|z-1|,|u-1|\le r_1h$, Lemma~\ref{lem:circular-resolvent} implies
\[
 \mathcal G_N(z)=O(h^{-1}),\quad
 B(z,u)=O(h^{-2}),\quad
 \E_\phi\bigl[(S(z)-\E_\phi S(z))^2(S(u)-\E_\phi S(u))\bigr]=O(h^{-3}).
\]
For $|z-1|,|u-1|\le r_1h/2$, Cauchy's formula adds a factor
$h^{-1}$ for each derivative in $z$ or $u$. By reflection symmetry,
$\mathcal G_N(1)=\E_\phi S(1)-Nm_\phi(1)=0$.

We take expectations in \eqref{eq:circular-ward-square} and use
$2zm_\phi(z)-1=(z-1)/\sqrt{W(z)}$, $(z-1)^2-W(z)=-wz$, and
$W(z)(zm_\phi(z))'=w(z+1)/(4\sqrt{W(z)})$.
The equation for the mean correction $\mathcal G_N$ is
\[
 \begin{aligned}
 0={}&-\frac{N^2w}{4}+N(z-1)\sqrt{W(z)}\,\mathcal G_N(z)
    -(2/\beta-1)\frac{Nw(z+1)}{4\sqrt{W(z)}}
    -(N+2/\beta-1)\E_\phi T\\
 &+W(z)\Bigl[z\bigl(\mathcal G_N(z)^2+B(z,z)\bigr)
          -(2/\beta-1)\bigl(z\mathcal G_N'(z)+\mathcal G_N(z)\bigr)\Bigr].
 \end{aligned}
\]
We subtract the same identity at $z=1$ to cancel both $-N^2w/4$ and $\E_\phi T$,
finding
\[
 \begin{aligned}
 &N(z-1)\sqrt{W(z)}\bigl(\mathcal G_N(z)-g_\phi(z)\bigr)\\
 &\qquad=-\Bigl[W(u)\Bigl(u\bigl(\mathcal G_N(u)^2+B(u,u)\bigr)
          -(2/\beta-1)\bigl(u\mathcal G_N'(u)+\mathcal G_N(u)\bigr)\Bigr)\Bigr]_{u=1}^{u=z},
 \end{aligned}
\]
where
\[
 g_\phi(z):=\frac{(2-\beta)w}{4\beta(z-1)\sqrt{W(z)}}
       \left(\frac{z+1}{\sqrt{W(z)}}-\frac{2}{\sqrt w}\right).
\]
From $W(z)=w\bigl(1+(z-1)+(z-1)^2/w\bigr)$ near $z=1$, we expand
\[
 \frac{z+1}{\sqrt{W(z)}}-\frac{2}{\sqrt w}
 =\frac{1}{\sqrt w}\left(\frac14-\frac1w\right)(z-1)^2+O_\phi\bigl((z-1)^3\bigr).
\]
Thus $g_\phi$ has a removable singularity at $z=1$, with
\[
 g_\phi(1)=0,\qquad g_\phi'(1)=(2/\beta-1)\left(\frac1{16}-\frac1{4w}\right).
\]
Since $W(u)=O(h^2)$, the difference of the bracketed terms at $u=z$ and
$u=1$ is $O(1)$ for $|z-1|\le r_1h/2$. On the circle $|z-1|=r_1h/2$
we may divide by $N(z-1)\sqrt{W(z)}$, so
$\mathcal G_N(z)-g_\phi(z)=O((Nh^2)^{-1})$ there. Since
$\mathcal G_N-g_\phi$ is holomorphic on $|z-1|\le r_1h/2$, Cauchy's formula yields
\eqref{eq:circular-mean-derivative}.

For \eqref{eq:circular-covariance}, apply the conditioned form of
\eqref{eq:circular-ward} from Lemma~\ref{lem:circular-ward}(ii) to $f_z$ and
$F=S(1)-\E_\phi S(1)$, where $\partial_{\theta_j}F=it_j/(1-t_j)^2$.
We substitute \eqref{eq:circular-ward-square} for $2\mathcal D_{f_z}/(i\beta)$
and subtract the identity at $z=1$. The term $\Cov_\phi(T,S(1))$ cancels,
leaving
\[
 \begin{aligned}
 &N(z-1)\sqrt{W(z)}\,B(z,1)
  +\frac{2}{\beta}\E_\phi\sum_{j=1}^N\bigl(f_z(t_j)-f_1(t_j)\bigr)
   \frac{t_j}{(1-t_j)^2}\\
 &\qquad=-\Bigl[W(u)\Bigl(2u\mathcal G_N(u)B(u,1)
          +u\E_\phi\bigl[(S(u)-\E_\phi S(u))^2(S(1)-\E_\phi S(1))\bigr]\\
 &\qquad\qquad\qquad
          -(2/\beta-1)\bigl(B(u,1)+u\partial_1 B(u,1)\bigr)\Bigr)\Bigr]_{u=1}^{u=z},
 \end{aligned}
\]
where $\partial_1$ denotes differentiation in the first argument. On
$|z-1|\le r_1h/2$, every term on the right-hand side is $O(h^{-1})$.
Using $f_z(t)=W(z)/(z-t)-(z-1+w)+(1-t)$, we decompose
$f_z(t)t/(1-t)^2$ into partial fractions. Since $\mathcal G_N(1)=0$,
\[
 \begin{aligned}
 &\E_\phi\sum_{j=1}^N f_z(t_j)\frac{t_j}{(1-t_j)^2}
   -N\int f_z(t)\frac{t}{(1-t)^2}\,\dd\sigma_\phi(t)\\
 &\qquad=W(z)\left[\frac{\mathcal G_N(z)-\mathcal G_N(1)-(z-1)\mathcal G_N'(1)}{(z-1)^2}
            +\frac{\mathcal G_N(z)-\mathcal G_N(1)}{z-1}\right]
         +(z-1+w)\mathcal G_N'(1).
 \end{aligned}
\]
On $|z-1|\le r_1h/2$, the two bracketed quotients extend holomorphically to
$z=1$ and are $O(h^{-3})$ and $O(h^{-2})$ by Cauchy's formula, while
$W(z)=O(h^2)$ and $(z-1+w)\mathcal G_N'(1)=O(h^{-1})$.
We subtract the last identity at $z=1$ from the one at $z$ and
substitute the difference into the covariance identity. Thus, for
$|z-1|\le r_1h/2$,
\begin{equation}\label{eq:circular-cov-ward}
 N(z-1)\sqrt{W(z)}\,B(z,1)
 =-\frac{2N}{\beta}\int\bigl(f_z(t)-f_1(t)\bigr)\frac{t}{(1-t)^2}\,\dd\sigma_\phi(t)
  +O(h^{-1}).
\end{equation}

We divide \eqref{eq:circular-cov-ward} by $N(z-1)\sqrt{W(z)}$ on
$|z-1|=r_1h/2$. The difference quotient of $f_z(t)$ extends holomorphically
to $z=1$, so the maximum principle extends the error bound to the disk.
At $z=1$ we use $\partial_z f_z(t)=-W(t)/(z-t)^2$ to obtain
\[
 \begin{aligned}
 B(1,1)
 &=-\frac{2}{\beta\sqrt w}\int\bigl.\partial_z f_z(t)\bigr|_{z=1}\frac{t}{(1-t)^2}\,\dd\sigma_\phi(t)
   +O\bigl((Nh^3)^{-1}\bigr)\\
 &=\frac{2}{\beta\sqrt w}\int\frac{W(t)t}{(1-t)^4}\,\dd\sigma_\phi(t)
   +O\bigl((Nh^3)^{-1}\bigr).
 \end{aligned}
\]
In the variable $x=\cos(\theta/2)$, with $t=e^{i\theta}$,
\[
 \frac{W(t)t}{(1-t)^4}
 =\frac{s_\phi^2-\sin^2(\theta/2)}{4\sin^4(\theta/2)}
 =\frac{1}{4}\left(\frac{s_\phi^2}{(1-x^2)^2}-\frac{1}{1-x^2}\right).
\]
Under the arcsine law of $x$ on $[-c_\phi,c_\phi]$,
$\int(v-x^2)^{-1}\,\dd\sigma_\phi(t)=(v(v-c_\phi^2))^{-1/2}$ for
$v>c_\phi^2$. We evaluate this identity and its negative $v$-derivative
at $v=1$ to obtain
\[
 \int\frac{\dd\sigma_\phi(t)}{1-x^2}=\frac{1}{s_\phi},
 \qquad
 \int\frac{\dd\sigma_\phi(t)}{(1-x^2)^2}
 =-\left.\frac{\dd}{\dd v}\bigl(v(v-c_\phi^2)\bigr)^{-1/2}\right|_{v=1}
 =\frac{1+s_\phi^2}{2s_\phi^3}.
\]
With these two integrals and $\sqrt w=2s_\phi$,
\[
 \frac{2}{\beta\sqrt w}\int\frac{W(t)t}{(1-t)^4}\,\dd\sigma_\phi(t)
 =\frac{1}{4\beta s_\phi}
  \left(\frac{1+s_\phi^2}{2s_\phi}-\frac{1}{s_\phi}\right)
 =-\frac{c_\phi^2}{2\beta w}.
\]
This proves \eqref{eq:circular-covariance}; the negative sign reflects the fact
that $S(1)-N/2$ is purely imaginary.
\end{proof}

To integrate \eqref{eq:circular-pressure-identity}, we need bounds on
the error in the expansion of the logarithmic derivative both when the
excluded arc is short and when the allowed arc is short.

\begin{proposition}\label{prop:circular-pressure}
Let $\phi_0$ be as in Lemma~\ref{lem:circular-resolvent}. For fixed $\beta>0$,
there is a constant $C>0$ such that, for all sufficiently large $N$,
\begin{equation}\label{eq:circular-pressure-expansion}
 \partial_\phi\log P_N(\phi)
 =-\frac{\beta N^2}{4}\tan(\phi/2)
   +\frac{(\beta-2)N}{4\cos(\phi/2)}
   +\frac{\beta/2+2/\beta-3}{8}\cot(\phi/2)+R_N(\phi),
\end{equation}
where $|R_N(\phi)|\le C/(N\phi^2)$ for $1/N\le\phi\le\phi_0$, and
$|R_N(\phi)|\le C/[N(\pi-\phi)]$ for $\phi_0\le\phi<\pi$.
\end{proposition}

\begin{proof}
In \eqref{eq:circular-pressure-identity}, reflection symmetry and
$\left.(zm_\phi(z))'\right|_{z=1}=1/(2\sqrt w)$ give
\[
 \E_\phi\bigl(S(1)-N/2\bigr)^2=B(1,1),\qquad
 \E_\phi\bigl(S(1)+S'(1)\bigr)=\frac{N}{2\sqrt w}+\mathcal G_N'(1).
\]
We substitute \eqref{eq:circular-mean-derivative} and
\eqref{eq:circular-covariance} into \eqref{eq:circular-pressure-identity}.
With $1/16-1/(4w)=-c_\phi^2/(4w)$,
\[
 \begin{aligned}
 \partial_\phi\log P_N(\phi)
 &=\frac{\beta w}{2\sin\phi}\left[
   -\frac{N^2}{4}-\frac{c_\phi^2}{2\beta w}
   -(2/\beta-1)\left(\frac{N}{2\sqrt w}
   -\frac{(2-\beta)c_\phi^2}{4\beta w}\right)
   +O\bigl((Nh^3)^{-1}\bigr)\right]\\
 &=-\frac{\beta N^2}{4}\tan(\phi/2)
   +\frac{(\beta-2)N}{4\cos(\phi/2)}
   +\frac{\beta/2+2/\beta-3}{8}\cot(\phi/2)
   +O\!\left(\frac{w}{Nh^3\sin\phi}\right).
 \end{aligned}
\]
The remainder is $O(1/(N\phi^2))$ for $1/N\le\phi\le\phi_0$ and
$O(1/[N(\pi-\phi)])$ for $\phi_0\le\phi<\pi$, as asserted in
\eqref{eq:circular-pressure-expansion}.
\end{proof}

\subsection{Proof of the bulk gap asymptotics}

To fix the constant of integration in \eqref{eq:circular-pressure-expansion},
we evaluate $\log P_N(\pi-\varepsilon)$ for $\varepsilon\in(0,1/2]$.
The allowed arc $[\pi-\varepsilon,\pi+\varepsilon]$ then has length
$2\varepsilon$. Under the affine change of variables
$\theta_i=\pi-\varepsilon+2\varepsilon x_i$ with $x_i\in[0,1]$, each pairwise
chord length satisfies
\[
 \frac{|e^{i\theta_i}-e^{i\theta_j}|}{2\varepsilon|x_i-x_j|}
 =\left|\frac{\sin(\varepsilon(x_i-x_j))}{\varepsilon(x_i-x_j)}\right|
 =1+O(\varepsilon^2)
\]
uniformly for $x_i\ne x_j$. The normalizing factor is the ratio of
\eqref{eq:selberg-unit} with $n=N$ to Dyson's full-circle
integral~\cite[(5.14.7)]{DLMF},
$(2\pi)^N\Gamma(1+N\beta/2)/\Gamma(1+\beta/2)^N$.
Thus, with $D_N=N+\tfrac{\beta}{2}N(N-1)$,
\begin{equation}\label{eq:circular-selberg}
 \log P_N(\pi-\varepsilon)
    =D_N\log(2\varepsilon)+\log K_N+O(N^2\varepsilon^2),
\end{equation}
where
\[
 K_N:=(2\pi)^{-N}\prod_{j=0}^{N-1}
       \frac{\Gamma(1+j\beta/2)^3}{\Gamma(2+(N+j-1)\beta/2)} .
\]
An antiderivative of the three main terms in
\eqref{eq:circular-pressure-expansion} is
\[
 G_N(\phi):=\frac{\beta}{2}N^2\log c_\phi
       +\frac{\beta-2}{2}N\log\frac{1+s_\phi}{c_\phi}
       +\frac{\beta/2+2/\beta-3}{4}\log s_\phi .
\]
Because $1/(\pi-\phi)$ is not integrable at $\pi$, we integrate from
$\pi-N^{-2}$. At this point, \eqref{eq:circular-selberg} has error
$O(N^{-2})$ and
\[
 G_N(\pi-N^{-2})=-D_N\log(2N^2)+\frac{\beta-2}{2}N\log 2+O(N^{-2}).
\]
Hence, by \eqref{eq:circular-selberg} with $\varepsilon=N^{-2}$,
\[
 \log P_N(\pi-N^{-2})-G_N(\pi-N^{-2})
 =\log K_N+\bigl[2D_N+(1-\beta/2)N\bigr]\log 2
  +O(N^{-2}).
\]
For $\phi\in[1/N,\phi_0]$, the integrated remainder satisfies
\[
 \int_\phi^{\pi-N^{-2}}|R_N(r)|\,\dd r
 \le\int_\phi^{\phi_0}\frac{C\,\dd r}{Nr^2}
    +\int_{\phi_0}^{\pi-N^{-2}}\frac{C\,\dd r}{N(\pi-r)}
 \le\frac{C}{N\phi}+\frac{C(2\log N+\log\pi)}{N}.
\]
We integrate \eqref{eq:circular-pressure-expansion} over
$[\phi,\pi-N^{-2}]$ and use the two estimates above to obtain
\begin{equation}\label{eq:circular-integrated}
 \begin{aligned}
 \log P_N(\phi)={}&G_N(\phi)+\log K_N
         +\bigl[\beta N^2+\tfrac32(2-\beta)N\bigr]\log2\\
       &+O\!\left(\frac{\log N}{N}+\frac1{N\phi}\right).
 \end{aligned}
\end{equation}

By repeated use of \eqref{eq:barnes-shift} in the definition of $K_N$,
\[
 K_N
 =\frac{\Gamma_2(\tau\mid1,\tau)^3\Gamma_2(2N+2\tau-1\mid1,\tau)}
       {\Gamma_2(N+\tau\mid1,\tau)^3\Gamma_2(N+2\tau-1\mid1,\tau)},
\]
and \eqref{eq:barnes-large} yields
\[
 \begin{aligned}
 \log K_N={}&-\bigl[\beta N^2+\tfrac32(2-\beta)N\bigr]\log2
              +\frac{\beta/2+2/\beta-3}{4}\log N\\
            &+\left(\frac94-\frac{13}{12}(\beta/2+2/\beta)\right)\log2
              +3\log\Gamma_2(\tau\mid1,\tau)+O(N^{-1}).
 \end{aligned}
\]
For fixed $L\ge2$ and $\phi=L/(2N)$,
\[
 G_N\!\left(\frac{L}{2N}\right)
 =-\frac{\beta L^2}{64}+\frac{\beta-2}{8}L
  +\frac{\beta/2+2/\beta-3}{4}\log\frac{L}{4N}+o_N(1).
\]
When we substitute the expansions of $G_N(L/(2N))$ and $\log K_N$ into
\eqref{eq:circular-integrated}, the $N^2$, $N$, and $\log N$ terms cancel.
Thus, with $\mathcal C_\beta$ as in \eqref{eq:constant-bulk}, for each
fixed $L\ge2$,
\begin{equation}\label{eq:circular-fixed-L}
 \log P_N\!\left(\frac{L}{2N}\right)
 =-\frac{\beta L^2}{64}+\frac{\beta-2}{8}L
  +\frac{\beta/2+2/\beta-3}{4}\log L+\log\mathcal C_\beta
  +O(L^{-1})+o_N(1),
\end{equation}
where the implied constant in $O(L^{-1})$ does not depend on $L$ or $N$.

The circular eigenangles scaled by $N$ converge to the stationary
$\operatorname{Sine}_\beta$ process of intensity
$1/(2\pi)$~\cite[Theorem~1 and Corollary~2]{CircularLimit}, which almost
surely has no points at $\pm L/2$. By stationarity, the void probability of
$(-L/2,L/2)$ equals $E_\beta(L)$, so $\lim_{N\to\infty}P_N(L/(2N))=E_\beta(L)$.
Passing to this limit in \eqref{eq:circular-fixed-L} proves
\eqref{eq:tail-bulk} as $L\to\infty$.

\subsection{Fixed counts and conditional positions in the bulk}\label{sec:bulk-fixed-count}

Fix an integer $k\ge1$ and $\phi\in(0,\pi)$. For each $m\ge1$, let
$\E_{m,\phi}$ denote expectation for the uncharged $m$-particle circular
$\beta$-ensemble conditioned to have all angles in $[\phi,2\pi-\phi]$.
For $n$ exterior angles $\theta_1,\ldots,\theta_n\in[\phi,2\pi-\phi]$ and
$k$ fixed interior angles $\boldsymbol\eta=(\eta_1,\ldots,\eta_k)\in(-\phi,\phi)^k$,
define
\[
 M_n(\boldsymbol\eta;\phi):=\E_{n,\phi}
     \prod_{i=1}^k\prod_{j=1}^n |e^{i\eta_i}-e^{i\theta_j}|^\beta .
\]
Define the expectation $\E_{\boldsymbol\eta}$ under the charged exterior
law by
\[
 \E_{\boldsymbol\eta}[F]
 :=\frac{1}{M_n(\boldsymbol\eta;\phi)}\,
   \E_{n,\phi}\!\left[F\prod_{i=1}^k\prod_{j=1}^n |e^{i\eta_i}-e^{i\theta_j}|^\beta\right],
\]
where $\boldsymbol\eta=\mathbf 0$ places all $k$ charges at $1$.
Throughout this subsection, $S(z):=\sum_{j=1}^n(z-e^{i\theta_j})^{-1}$,
$T:=\sum_{j=1}^n e^{i\theta_j}$, and $\mathcal D_f$ refer to the $n$
exterior particles. Write
\[
 \mathcal G_{\boldsymbol\eta}(z):=\E_{\boldsymbol\eta}S(z)-nm_\phi(z).
\]

We first transfer Lemma~\ref{lem:circular-resolvent} to the charged exterior
law via Lemma~\ref{lem:external-comparison}.

\begin{Lemma}\label{lem:bulk-charged-resolvent}
Let $\phi_0$, $r_1$, and $h$ be as in Lemma~\ref{lem:circular-resolvent}. There
is a fixed $r_2\in(0,r_1/2]$ such that, for every fixed $r\ge1$, all
sufficiently large $n$, and all $\phi\in[1/n,\pi)$, the charged law satisfies,
uniformly in $\boldsymbol\eta\in(-\phi,\phi)^k$,
\begin{equation}\label{eq:bulk-fixed-resolvent}
 \left\|\sup_{|z-1|\le r_2 h}|S(z)-nm_\phi(z)|\right\|_{r,\boldsymbol\eta}
 \le\frac{C_r}{h}.
\end{equation}
\end{Lemma}

\begin{proof}
Order the exterior angles as $\theta_1<\cdots<\theta_n$, and write
$\tilde\theta_1<\cdots<\tilde\theta_{n+k}$ for the ordered angles of the
uncharged $(n+k)$-particle ensemble on $[\phi,2\pi-\phi]$. The increasing
map $y=-\cot(\theta/2)$ sends $(\phi,2\pi-\phi)$ onto
$J:=(-\cot(\phi/2),\cot(\phi/2))$, with
\[
 |e^{i\theta_i}-e^{i\theta_j}|=\frac{2|y_i-y_j|}{\sqrt{(1+y_i^2)(1+y_j^2)}},
 \qquad
 \dd\theta_j=\frac{2\,\dd y_j}{1+y_j^2}.
\]
Each $\eta_i\ne0$ maps to $-\cot(\eta_i/2)\notin\overline J$, and for
$\eta_i=0$ we have $|1-e^{i\theta_j}|=2/\sqrt{1+y_j^2}$.
The uncharged $(n+k)$-particle law on $J$ has one-body weight
$(1+y^2)^{-1-\beta(n+k-1)/2}$. For the charged $n$-particle law this weight
is multiplied by $\prod_{i:\eta_i\ne0}|y+\cot(\eta_i/2)|^\beta$.
In angular coordinates, the comparison in Lemma~\ref{lem:external-comparison}
holds for every bounded coordinatewise nondecreasing function $A$ on
$\phi<\theta_1<\cdots<\theta_n<2\pi-\phi$. It takes the form
\[
 \E_{n+k,\phi}A(\tilde\theta_1,\ldots,\tilde\theta_n)
 \le\E_{\boldsymbol\eta}A(\theta_1,\ldots,\theta_n)
 \le\E_{n+k,\phi}A(\tilde\theta_{k+1},\ldots,\tilde\theta_{n+k}).
\]

For any nonincreasing function $g$ on $[\phi,2\pi-\phi]$ with $|g|\le C_1/h$,
define $A_g(\theta_1,\ldots,\theta_n):=\sum_{j=1}^n g(\theta_j)$ and
$a_0:=n\int g\,\dd\sigma_\phi$. Because $-(A_g-a_0)_+^r$ and $(A_g-a_0)_-^r$
are bounded and coordinatewise nondecreasing, the stochastic bounds imply
\[
 \E_{\boldsymbol\eta}|A_g-a_0|^r
 \le\E_{n+k,\phi}\bigl|A_g(\tilde\theta_1,\ldots,\tilde\theta_n)-a_0\bigr|^r
   +\E_{n+k,\phi}\bigl|A_g(\tilde\theta_{k+1},\ldots,\tilde\theta_{n+k})-a_0\bigr|^r.
\]
Omitting $k$ particles and replacing $n$ by $n+k$ in the integral each change
the centered sum by at most $C_1 k/h$, so
\[
 \left\|\sum_{j=1}^n g(\theta_j)-n\int g\,\dd\sigma_\phi\right\|_{r,\boldsymbol\eta}
 \le 2\left(\E_{n+k,\phi}\left|\sum_{j=1}^{n+k}g(\tilde\theta_j)
           -(n+k)\int g\,\dd\sigma_\phi\right|^r\right)^{1/r}
     +\frac{4C_1 k}{h}.
\]

Fix $r_2\in(0,r_1/2]$ so small that $2r_2\le\min(1/\pi,\sin(\phi_0/2))$. Then
$|z-1|\le\tfrac12|1-e^{i\theta}|$, and hence
$|z-e^{i\theta}|\ge\tfrac12|1-e^{i\theta}|$, whenever $|z-1|\le 2r_2 h$ and
$\theta\in[\phi,2\pi-\phi]$. For a fixed $z$ with $|z-1|\le 2r_2 h$, let
$f(\theta)$ be either the real or imaginary part of $(z-e^{i\theta})^{-1}$,
and define $g_0(\theta):=\cot(\theta/2)=2\Im(1-e^{i\theta})^{-1}$. Then
\[
 |f'(\theta)|\le|z-e^{i\theta}|^{-2}\le 4|1-e^{i\theta}|^{-2}=-2g_0'(\theta),
\]
so $f+2g_0$ and $2g_0$ are both nonincreasing on $[\phi,2\pi-\phi]$ with
modulus $O(h^{-1})$. We write $f=(f+2g_0)-2g_0$ and apply the preceding
bound to the two nonincreasing functions separately. Combining the estimates
for the real and imaginary parts, we obtain
\[
 \begin{aligned}
 \|S(z)-nm_\phi(z)\|_{r,\boldsymbol\eta}
 &\le C\left(\E_{n+k,\phi}\left|\sum_{j=1}^{n+k}\frac{1}{z-e^{i\tilde\theta_j}}
             -(n+k)m_\phi(z)\right|^r\right)^{1/r}\\
 &\quad+C\left(\E_{n+k,\phi}\left|\sum_{j=1}^{n+k}\frac{1}{1-e^{i\tilde\theta_j}}
               -(n+k)m_\phi(1)\right|^r\right)^{1/r}
       +\frac{C}{h}.
 \end{aligned}
\]
Since $2r_2\le r_1$ and $(n+k)\phi\ge n\phi\ge1$, both uncharged norms on the
right-hand side are at most $C_r/h$ by Lemma~\ref{lem:circular-resolvent}.
Cauchy's formula on the circle $|u-1|=2r_2 h$ then proves
\eqref{eq:bulk-fixed-resolvent}.
\end{proof}

At $\boldsymbol\eta=\mathbf 0$, reflection symmetry allows us to apply
Lemma~\ref{lem:circular-ward}(ii) both with and without the charges at $1$.
We use Lemmas~\ref{lem:circular-mean-cov} and~\ref{lem:bulk-charged-resolvent}
to estimate the difference of the two logarithmic derivatives and integrate
from $\pi-n^{-2}$ to recover $\log M_n(\mathbf 0;\phi)$.

\begin{Lemma}\label{lem:bulk-fixed-center}
Let $\phi_0$ be as in Lemma~\ref{lem:circular-resolvent}. For fixed $\beta>0$
and $k\ge1$, uniformly for all sufficiently large $n$ and all
$1/n\le\phi\le\phi_0$,
\[
 \begin{aligned}
 \log M_n(\mathbf 0;\phi)
   ={}&\beta kn\log(1+s_\phi)-\tfrac{\beta}{2}k^2\log s_\phi
      +\bigl(\beta k^2+(\beta/2-1)k\bigr)\log\frac{1+s_\phi}{2}\\
      &+O\!\left(\frac1{n\phi}+\frac{\log n}{n}\right).
 \end{aligned}
\]
\end{Lemma}

\begin{proof}
With $h$ and $r_2$ as in Lemma~\ref{lem:bulk-charged-resolvent}, we first
derive the mean, covariance, and logarithmic-derivative estimates for all
sufficiently large $n$ and all $\phi\in[1/n,\pi)$. In this proof,
$\mathcal G_n$ and $B$ denote the uncharged quantities of
Lemma~\ref{lem:circular-mean-cov} with $N=n$. By reflection symmetry,
$\E_{\mathbf 0}S(1)=n/2$, so $\mathcal G_{\mathbf 0}(1)=0$.

The $k$ charges at $1$ multiply the exterior density by
$\prod_{j=1}^n\psi(e^{i\theta_j})$, a reflection-symmetric weight with
\[
 \psi(t):=|1-t|^{\beta k},\qquad
 \partial_{\theta_j}\log\psi(e^{i\theta_j})
 =\frac{i\beta k}{2}\,\frac{e^{i\theta_j}+1}{e^{i\theta_j}-1}.
\]
In Lemma~\ref{lem:circular-ward}(ii), this weight adds $k\mathcal K_z$ to
$2\mathcal D_{f_z}/(i\beta)$, where
\[
 \begin{aligned}
 \mathcal K_z
 &:=\frac{2}{i\beta k}\sum_{j=1}^n f_z(e^{i\theta_j})\,\partial_{\theta_j}\log\psi(e^{i\theta_j})
  =\sum_{j=1}^n f_z(e^{i\theta_j})\frac{e^{i\theta_j}+1}{e^{i\theta_j}-1}\\
 &=W(z)\left[S(z)+2\frac{S(z)-S(1)}{z-1}\right]
   +2(z-1+w)S(1)-(z+w)n-T,
 \end{aligned}
\]
with the quotient defined by differentiation at $z=1$.

As in the proof of Lemma~\ref{lem:circular-mean-cov}, we subtract the charged
mean Ward identity at $z=1$ from that at $z$, apply
Lemma~\ref{lem:bulk-charged-resolvent}, and subtract the uncharged case $k=0$
to cancel $g_\phi$. Thus, on $|z-1|\le r_2 h/2$,
\[
 n(z-1)\sqrt{W(z)}\bigl(\mathcal G_{\mathbf 0}(z)-\mathcal G_n(z)\bigr)
 =-k\,\E_{\mathbf 0}(\mathcal K_z-\mathcal K_1)+O(1).
\]
Since $\E_{\mathbf 0}S(1)=n/2$, we have $2(z-1+w)\E_{\mathbf 0}S(1)-(z+w)n=-n$.
By \eqref{eq:circular-equilibrium},
\[
 \begin{aligned}
 W(z)\left[m_\phi(z)+2\frac{m_\phi(z)-m_\phi(1)}{z-1}\right]
 &=W(z)\,\frac{(z+1)m_\phi(z)-1}{z-1}\\
 &=\frac{(z+1)\sqrt{W(z)}-W(z)}{2z}.
 \end{aligned}
\]
Since $\mathcal G_{\mathbf 0}(1)=0$,
\[
 \begin{aligned}
 \E_{\mathbf 0}(\mathcal K_z-\mathcal K_1)
 ={}&n\left[\frac{(u+1)\sqrt{W(u)}-W(u)}{2u}\right]_{u=1}^{u=z}\\
 &+W(z)\left(1+\frac{2}{z-1}\right)\mathcal G_{\mathbf 0}(z)
     -2w\mathcal G_{\mathbf 0}'(1).
 \end{aligned}
\]
The second line is $O(1)$ on $|z-1|=r_2h/2$ by
Lemma~\ref{lem:bulk-charged-resolvent} and Cauchy's formula. On this circle,
\[
 \mathcal G_{\mathbf 0}(z)-\mathcal G_n(z)
 =-\frac{k}{(z-1)\sqrt{W(z)}}
   \left[\frac{(u+1)\sqrt{W(u)}-W(u)}{2u}\right]_{u=1}^{u=z}
   +O\bigl((nh^2)^{-1}\bigr).
\]
By the identity $W(z)=w\bigl(1+(z-1)+(z-1)^2/w\bigr)$, the bracketed
expression has the expansion
\[
 \left[\frac{(u+1)\sqrt{W(u)}-W(u)}{2u}\right]_{u=1}^{u=z}
 =\frac{(s_\phi-1)^2}{4s_\phi}(z-1)^2+O_\phi\bigl((z-1)^3\bigr).
\]
The quotient therefore extends holomorphically to $1$. By Cauchy's
formula for the derivative at $1$, with $\sqrt w=2s_\phi$,
$\mathcal G_{\mathbf 0}'(1)-\mathcal G_n'(1)=-k(s_\phi-1)^2/(2w)+O\bigl((nh^3)^{-1}\bigr)$.
For the uncharged term $\mathcal G_n'(1)$ we use
\eqref{eq:circular-mean-derivative} with $N=n$. Thus
\begin{equation}\label{eq:bulk-fixed-mean}
 \mathcal G_{\mathbf 0}'(1)=(2/\beta-1)\left(\frac1{16}-\frac1{4w}\right)
                    -k\,\frac{(s_\phi-1)^2}{2w}
                    +O\bigl((nh^3)^{-1}\bigr).
\end{equation}

Next, since $r_2\le r_1/2$, we take $F=S(1)-\E_{\mathbf 0}S(1)$ in the charged
Ward identity and repeat the derivation of \eqref{eq:circular-cov-ward} using
Lemma~\ref{lem:bulk-charged-resolvent} in place of
Lemma~\ref{lem:circular-resolvent}. Subtracting \eqref{eq:circular-cov-ward}
for $n$ particles then gives, on $|z-1|\le r_2 h/2$,
\[
 \begin{aligned}
 &n(z-1)\sqrt{W(z)}\bigl(\Cov_{\mathbf 0}(S(z),S(1))-B(z,1)\bigr)\\
 &\qquad=-k\Cov_{\mathbf 0}(\mathcal K_z-\mathcal K_1,S(1))+O(h^{-1}).
 \end{aligned}
\]
Lemma~\ref{lem:bulk-charged-resolvent} bounds
$\Cov_{\mathbf 0}(S(z),S(1))$ by $C/h^2$ in modulus, and Cauchy's formula
bounds its $z$-derivative by $C/h^3$ on this disk. Hence
\[
 \begin{aligned}
 \Cov_{\mathbf 0}(\mathcal K_z-\mathcal K_1,S(1))
 ={}& W(z)\Cov_{\mathbf 0}\!\left(S(z)+2\frac{S(z)-S(1)}{z-1},S(1)\right)\\
    &-w\Cov_{\mathbf 0}\bigl(S(1)+2S'(1),S(1)\bigr)
       +2(z-1)\Cov_{\mathbf 0}(S(1),S(1))\\
 ={}& O(h^{-1}).
 \end{aligned}
\]
On $|z-1|=r_2 h/2$, division by $n(z-1)\sqrt{W(z)}$ leaves
$\Cov_{\mathbf 0}(S(z),S(1))-B(z,1)=O((nh^3)^{-1})$.
The maximum principle extends this estimate to the disk. In particular,
$\Cov_{\mathbf 0}(S(1),S(1))-B(1,1)=O((nh^3)^{-1})$.

For $\psi(t)=|1-t|^{\beta k}$, the normalizing integral $Z(\phi)$ of
Lemma~\ref{lem:circular-ward}(ii) equals $P_n(\phi)M_n(\mathbf 0;\phi)$.
Take $f(t)=e^{-i\phi}-t$. By reflection symmetry,
$\E_{\mathbf 0}\sum_{j=1}^n(e^{i\theta_j}+1)/(e^{i\theta_j}-1)=0$, so the
weight contribution is
\[
 \begin{aligned}
 &\frac{2}{i\beta}\E_{\mathbf 0}\sum_{j=1}^n f(e^{i\theta_j})\,
       \partial_{\theta_j}\log\psi(e^{i\theta_j})\\
 &\qquad=k\,\E_{\mathbf 0}\sum_{j=1}^n\left[-(e^{i\theta_j}+1)
        +(e^{-i\phi}-1)\frac{e^{i\theta_j}+1}{e^{i\theta_j}-1}\right]
 =-k(\E_{\mathbf 0}T+n).
 \end{aligned}
\]
By \eqref{eq:circular-boundary} and the definition of $\mathcal K_z$ at $z=1$,
\[
 \begin{aligned}
 \partial_\phi\log\bigl[P_n(\phi)M_n(\mathbf 0;\phi)\bigr]
 &=\frac{\beta}{2\sin\phi}\bigl[(n+k+2/\beta-1)\E_{\mathbf 0}T+kn\bigr],\\
 \E_{\mathbf 0}\mathcal K_1
 &=w\bigl(n/2+2\E_{\mathbf 0}S'(1)\bigr)-n-\E_{\mathbf 0}T.
 \end{aligned}
\]
Eliminating $\E_{\mathbf 0}T$ via the charged mean Ward identity at $z=1$ yields
\[
 \begin{aligned}
 &\partial_\phi\log\bigl[P_n(\phi)M_n(\mathbf 0;\phi)\bigr]\\
 &\quad=\frac{\beta w}{2\sin\phi}\biggl[-\frac{n^2}{4}+\Cov_{\mathbf 0}(S(1),S(1))
       -(2/\beta-1)\bigl(n/2+\E_{\mathbf 0}S'(1)\bigr)\\
 &\hspace{12em}{}+k\bigl(n/2+2\E_{\mathbf 0}S'(1)\bigr)\biggr].
 \end{aligned}
\]

We subtract \eqref{eq:circular-pressure-identity} with $N=n$. The difference
of the covariances is $O((nh^3)^{-1})$, and
\[
 \E_{\mathbf 0}S'(1)=nm_\phi'(1)+\mathcal G_{\mathbf 0}'(1),\qquad
 m_\phi'(1)=\frac{1}{4s_\phi}-\frac12.
\]
We substitute \eqref{eq:bulk-fixed-mean} and use the identities
\[
 \frac1{16}-\frac1{4w}=-\frac{c_\phi^2}{4w},\qquad
 (1-s_\phi)^2-c_\phi^2=-2s_\phi(1-s_\phi).
\]
Then
\[
 \partial_\phi\log M_n(\mathbf 0;\phi)
 =\frac{\beta w}{2\sin\phi}\left[
   kn\,\frac{1-s_\phi}{2s_\phi}
   -k(2/\beta-1)\frac{s_\phi(1-s_\phi)}{w}
   -k^2\,\frac{(1-s_\phi)^2}{w}
   +O\bigl((nh^3)^{-1}\bigr)\right].
\]
Using $w/\sin\phi=2s_\phi/c_\phi$ together with the trigonometric identities
\[
 \frac{1-s_\phi}{2c_\phi}=\partial_\phi\log(1+s_\phi),
 \qquad
 \frac{(1-s_\phi)^2}{2s_\phi c_\phi}
 =\partial_\phi\log s_\phi-2\partial_\phi\log(1+s_\phi),
\]
we rewrite this as
\[
 \begin{aligned}
 \dd\log M_n(\mathbf 0;\phi)
 ={}&\beta kn\,\dd\log(1+s_\phi)-\tfrac{\beta}{2}k^2\,\dd\log s_\phi\\
    &+\bigl(\beta k^2+(\beta/2-1)k\bigr)\,\dd\log(1+s_\phi)
     +O\!\left(\frac{w}{nh^3\sin\phi}\right)\dd\phi .
 \end{aligned}
\]

At $\phi=\pi-n^{-2}$, each exterior angle lies within $n^{-2}$ of $\pi$ and
$s_\phi=1+O(n^{-4})$, so
$\log M_n(\mathbf 0;\pi-n^{-2})=\beta kn\log2+O(n^{-3})$, matching the main
terms of Lemma~\ref{lem:bulk-fixed-center} up to $O(n^{-3})$. Integrating
over $[\phi,\pi-n^{-2}]$ for $\phi\in[1/n,\phi_0]$ and splitting the integral
at $\phi_0$ as in \eqref{eq:circular-integrated} completes the proof.
\end{proof}

Now take $n=N-k$ and $\phi=L/(2N)$ with $L>2$ fixed and $N$ large, so that
$1/n\le\phi\le\phi_0$ and $h=\phi$. Under $x=L/2+N\eta$, the interior arc
$(-\phi,\phi)$ corresponds to $(0,L)$. Thus the rescaled positions
$u_i=(x_i-L/2)/\sqrt L$ of Theorem~\ref{thm:fixed-count} satisfy
$\eta_i=(\sqrt L/N)u_i$. For $\mathbf u=(u_1,\ldots,u_k)\in(-\sqrt L/2,\sqrt L/2)^k$,
define
\[
 R_{N,L}(\mathbf u):=\frac{M_n(\boldsymbol\eta;\phi)}{M_n(\mathbf 0;\phi)}.
\]

Fix $\varepsilon\in(0,r_2/2]$. On $|\mathbf u|\le\varepsilon\sqrt L/2$,
we have $|\eta_i|\le\varepsilon\phi$ and $|e^{i\eta_i}-1|\le r_2\phi/2$ for
each $i$. Differentiating under the integral sign gives
\[
 \begin{aligned}
 \partial_{u_i}\log R_{N,L}(\mathbf u)
 &=\frac{i\beta\sqrt L}{2N}
      \bigl(2e^{i\eta_i}\E_{\boldsymbol\eta}S(e^{i\eta_i})-n\bigr),\\
 \partial_{u_j}\mathcal G_{\boldsymbol\eta}(z)
 &=\frac{i\beta\sqrt L}{N}\,e^{i\eta_j}\Cov_{\boldsymbol\eta}
       \bigl(S(z),S(e^{i\eta_j})\bigr).
 \end{aligned}
\]
For $|z-1|\le r_2\phi/2$, we estimate the covariance by
Lemma~\ref{lem:bulk-charged-resolvent} and the $z$-derivative by
Cauchy's formula. Since $\sqrt L/N=2\phi/\sqrt L$,
\[
 |\partial_{u_j}\mathcal G_{\boldsymbol\eta}(z)|\le \frac{C}{\phi\sqrt L},
 \qquad
 |\partial_z\mathcal G_{\boldsymbol\eta}(z)|\le \frac{C}{\phi^2}.
\]
Since $\mathcal G_{\mathbf 0}(1)=0$ and $|e^{i\eta_i}-1|\le|\eta_i|$,
\[
 \begin{aligned}
 |\mathcal G_{\boldsymbol\eta}(e^{i\eta_i})|
 &\le|\mathcal G_{\boldsymbol\eta}(e^{i\eta_i})-\mathcal G_{\boldsymbol\eta}(1)|
       +|\mathcal G_{\boldsymbol\eta}(1)-\mathcal G_{\mathbf 0}(1)|\\
 &\le C\frac{|\eta_i|}{\phi^2}+\frac{C|\mathbf u|}{\phi\sqrt L}
  \le\frac{C|\mathbf u|}{\phi\sqrt L}.
 \end{aligned}
\]
For the equilibrium term, \eqref{eq:circular-equilibrium} with the
branch of $\sqrt W$ positive at $1$ reads
\[
 2e^{i\eta_i}m_\phi(e^{i\eta_i})-1
 =\frac{e^{i\eta_i}-1}{\sqrt{W(e^{i\eta_i})}}
 =\frac{i\sin(\eta_i/2)}{\sqrt{\sin^2(\phi/2)-\sin^2(\eta_i/2)}}.
\]
Since $\eta_i/\phi=2u_i/\sqrt L$, this equals
$2iu_i/(\sqrt L\sqrt{1-4u_i^2/L})+o_N(1)$ uniformly on
$|\mathbf u|\le\varepsilon\sqrt L/2$ at fixed $L$. With
$\E_{\boldsymbol\eta}S=nm_\phi+\mathcal G_{\boldsymbol\eta}$ and $n/N\to1$,
\[
 \partial_{u_i}\log R_{N,L}(\mathbf u)
 =-\frac{\beta u_i}{\sqrt{1-4u_i^2/L}}+O\!\left(\frac{|\mathbf u|}{L}\right)+o_N(1).
\]
Integrating along the segment from $\mathbf 0$ to $\mathbf u$ gives
\[
 \log R_{N,L}(\mathbf u)
 =\frac{\beta L}{4}\sum_{i=1}^k\bigl(\sqrt{1-4u_i^2/L}-1\bigr)
  +O\!\left(\frac{|\mathbf u|^2}{L}\right)+o_N(1).
\]
By Taylor's formula for the square root, uniformly for
$|\mathbf u|\le\varepsilon\sqrt L/2$ as $N\to\infty$ at fixed large $L$,
\begin{equation}\label{eq:bulk-local-gaussian}
 \bigl|\log R_{N,L}(\mathbf u)+\tfrac{\beta}{2}|\mathbf u|^2\bigr|
 \le\frac{C}{L}\bigl(|\mathbf u|^2+|\mathbf u|^4\bigr)+o_N(1).
\end{equation}

On $\phi<\theta_1<\cdots<\theta_n<2\pi-\phi$, every $\theta_j-\theta_\ell$
with $j>\ell$ and every $\theta_j-\eta_i$ lies in $(0,2\pi)$, where
$t\mapsto\log\sin(t/2)$ is concave, so $M_n(\boldsymbol\eta;\phi)$ is log-concave in
$\boldsymbol\eta\in(-\phi,\phi)^k$ by Pr\'ekopa's theorem~\cite[Theorem~6]{Prekopa}, and
hence $R_{N,L}(\mathbf u)$ is log-concave on $(-\sqrt L/2,\sqrt L/2)^k$.
For large $L$ and then large $N$, \eqref{eq:bulk-local-gaussian} implies
$\log R_{N,L}(\mathbf u)\le C$ on $|\mathbf u|\le1$ and
$\log R_{N,L}(\mathbf u)\le-\beta/4$ on $|\mathbf u|=1$.
Since $\log R_{N,L}(\mathbf 0)=0$, concavity along rays implies
$\log R_{N,L}(\mathbf u)\le-(\beta/4)|\mathbf u|$ for $|\mathbf u|\ge1$.
As in the proof of \eqref{eq:fixed-count-gaussian-envelope},
\begin{equation}\label{eq:bulk-global-envelope}
 R_{N,L}(\mathbf u)\le C e^{-\beta|\mathbf u|/4},
 \qquad \mathbf u\in(-\sqrt L/2,\sqrt L/2)^k.
\end{equation}

For $m\ge1$, let $Z_m$ denote the full-circle partition function for $m$
labeled particles with respect to $\dd\theta_1\cdots\dd\theta_m$.
For the interior chords,
\[
 \frac{N|e^{i\eta_i}-e^{i\eta_j}|}{\sqrt L\,|u_i-u_j|}
 =\left|\frac{\sin((\eta_i-\eta_j)/2)}{(\eta_i-\eta_j)/2}\right|
 =1+O\!\left(\frac{L^2}{N^2}\right)\le1
\]
uniformly on $(-\sqrt L/2,\sqrt L/2)^k$ for $u_i\ne u_j$, with continuous
extension $1$ on the diagonals. On the event of having $k$ particles in
$(-\phi,\phi)$, list their rescaled positions $\mathbf u$ in uniformly
random order. We integrate out the $n$ exterior angles over
$[\phi,2\pi-\phi]^n$ and divide the sub-probability law of $\mathbf u$
by $P_N(\phi)$. The resulting measure on $(-\sqrt L/2,\sqrt L/2)^k$ has density
\[
 K_{N,L}\,R_{N,L}(\mathbf u)
        \prod_{i<j}\left|\frac{N(e^{i\eta_i}-e^{i\eta_j})}{\sqrt L}\right|^\beta ,
\]
where
\[
 K_{N,L}:=
 \frac{N!}{k!\,n!\,N^k}\frac{Z_n}{Z_N}\frac{P_n(\phi)}{P_N(\phi)}
 \frac{L^{k/2+\beta k(k-1)/4}}{N^{\beta k(k-1)/2}} M_n(\mathbf 0;\phi).
\]
By Dyson's integral~\cite[(5.14.7)]{DLMF},
\[
 \frac{Z_n}{Z_N}=
 \left(\frac{\Gamma(1+\beta/2)}{2\pi}\right)^k
 \frac{\Gamma(1+\beta n/2)}{\Gamma(1+\beta N/2)}
 \sim\left(\frac{\Gamma(1+\beta/2)}{2\pi}\right)^k(\beta N/2)^{-\beta k/2}.
\]
The scaled circular eigenangles converge to the stationary
$\operatorname{Sine}_\beta$
process~\cite[Theorem~1 and Corollary~2]{CircularLimit}, which almost surely
has no points at $\pm L/2$. Here $P_N(\phi)\to E_\beta(L)$ since $2N\phi=L$.
For $P_n(\phi)$ the rescaled arc length $2n\phi$ tends to $L$, so
monotonicity implies the same limit.
By \eqref{eq:tail-bulk},
$E_\beta(L)>0$ for large $L$, so $P_n(\phi)/P_N(\phi)\to1$. Since
$s_\phi\sim L/(4N)$ and $n\log(1+s_\phi)\to L/4$,
Lemma~\ref{lem:bulk-fixed-center} gives
\[
 M_n(\mathbf 0;\phi)
 =e^{\beta kL/4}\,2^{(1-\beta/2)k}N^{\beta k^2/2}L^{-\beta k^2/2}
  \bigl(1+O(L^{-1})+o_N(1)\bigr).
\]
Substituting the preceding asymptotics for $Z_n/Z_N$, $P_n(\phi)/P_N(\phi)$,
and $M_n(\mathbf 0;\phi)$ into $K_{N,L}$ cancels all powers of $N$.
The remaining power of $L$ has exponent
$k/2+\beta k(k-1)/4-\beta k^2/2=p_k$, with $p_k=p_{\beta,k}$ as in
Subsection~\ref{sec:notation}. Thus
\[
 \begin{aligned}
 K_{N,L}
 &=\frac{1}{k!}\left(\frac{\Gamma(1+\beta/2)}{2\pi(\beta/2)^{\beta/2}}\right)^k
   \frac{L^{k/2+\beta k(k-1)/4}}{N^{\beta k^2/2}}\,M_n(\mathbf 0;\phi)\bigl(1+o_N(1)\bigr)\\
 &=K_L\bigl(1+O(L^{-1})+o_N(1)\bigr),
 \end{aligned}
\]
where
\[
 K_L:=\frac{1}{k!}\left(\frac{2^{1-\beta/2}\Gamma(1+\beta/2)}
                             {2\pi(\beta/2)^{\beta/2}}\right)^k
       L^{p_k}e^{\beta kL/4}.
\]

We divide the sub-probability law of the $k$ rescaled interior positions by
$P_N(\phi)K_L$. For $\mathbf u\in(-\sqrt L/2,\sqrt L/2)^k$, the resulting
measure has density
\[
 f_{N,L}(\mathbf u)
 :=\frac{K_{N,L}}{K_L}\,R_{N,L}(\mathbf u)
   \prod_{i<j}\left|\frac{N(e^{i\eta_i}-e^{i\eta_j})}{\sqrt L}\right|^\beta.
\]
Extend $f_{N,L}$ by zero outside this cube.
With $\Delta(\mathbf u)=\prod_{i<j}(u_j-u_i)$ and
$\varphi(\mathbf u)=|\Delta(\mathbf u)|^\beta e^{-\beta|\mathbf u|^2/2}$,
it follows from \eqref{eq:bulk-global-envelope},
$N|e^{i\eta_i}-e^{i\eta_j}|\le\sqrt L\,|u_i-u_j|$, and
$K_{N,L}/K_L=1+O(L^{-1})+o_N(1)$ that for large $L$ and sufficiently
large $N$,
\[
 f_{N,L}(\mathbf u)+\varphi(\mathbf u)
 \le C|\Delta(\mathbf u)|^\beta e^{-\beta|\mathbf u|/4},
 \qquad \mathbf u\in\R^k .
\]

On the ball $|\mathbf u|\le\varepsilon\sqrt L/2$,
\[
 \bigl|R_{N,L}(\mathbf u)-e^{-\beta|\mathbf u|^2/2}\bigr|
 \le\bigl|\log R_{N,L}(\mathbf u)+\tfrac{\beta}{2}|\mathbf u|^2\bigr|
    \bigl(R_{N,L}(\mathbf u)+e^{-\beta|\mathbf u|^2/2}\bigr)
\]
by the mean value theorem. Together with \eqref{eq:bulk-local-gaussian},
$K_{N,L}/K_L=1+O(L^{-1})+o_N(1)$ and the chord-ratio error
$O(L^2/N^2)$, this implies
\[
 |f_{N,L}(\mathbf u)-\varphi(\mathbf u)|
 \le\left[\frac{C}{L}\bigl(1+|\mathbf u|^2+|\mathbf u|^4\bigr)
          +o_N(1)\right]
    |\Delta(\mathbf u)|^\beta e^{-\beta|\mathbf u|/4}.
\]
The integral of this bound over $|\mathbf u|\le\varepsilon\sqrt L/2$
is $O(L^{-1})+o_N(1)$. Outside the ball, the estimate on
$f_{N,L}+\varphi$ implies
\[
 \int_{|\mathbf u|>\varepsilon\sqrt L/2}|f_{N,L}(\mathbf u)-\varphi(\mathbf u)|\,\dd\mathbf u
 \le C\int_{|\mathbf u|>\varepsilon\sqrt L/2}|\Delta(\mathbf u)|^\beta e^{-\beta|\mathbf u|/4}\,\dd\mathbf u
 =O\bigl(e^{-\beta\varepsilon\sqrt L/16}\bigr).
\]
Thus for all sufficiently large $L$,
\[
 \limsup_{N\to\infty}\int_{\R^k}|f_{N,L}(\mathbf u)-\varphi(\mathbf u)|\,\dd\mathbf u
 \le\frac{C}{L}.
\]

At fixed $L$, the circular eigenangles rescaled by $x=L/2+N\eta$
converge to the stationary $\operatorname{Sine}_\beta$ process~\cite{CircularLimit}.
The count and ordered positions in $(0,L)$ are continuous at every simple
configuration with no point at $0$ or $L$, a condition satisfied almost
surely by this process.
On the event that $(0,L)$ contains $k$ $\operatorname{Sine}_\beta$ points,
list their rescaled positions in uniformly random order. Let $\mu_L$ be
their sub-probability law on $\R^k$ divided by $E_\beta(L)K_L$.
Since $P_N(\phi)\to E_\beta(L)>0$, we conclude from the continuous
mapping theorem, after averaging over the $k!$ permutations, that
$f_{N,L}(\mathbf u)\,\dd\mathbf u$ converges weakly to $\mu_L$.
In particular,
\[
 \mu_L(\R^k)=\frac{E_{\beta,k}(L)}{E_\beta(L)K_L}.
\]

Recall from Subsection~\ref{sec:soft-fixed-count} that the Gaussian
$\beta$-ensemble law $\Prob_{\mathrm G}$ has unnormalized density
$\varphi(\mathbf u)$ and normalizing constant $Z_{\mathrm G}$ in
\eqref{eq:fixed-count-gaussian-selberg}. For all sufficiently large $L$, lower
semicontinuity as in \eqref{eq:fixed-count-tv-limit} gives
\[
 \|\mu_L-Z_{\mathrm G}\Prob_{\mathrm G}\|_{\mathrm{TV}}
 \le\frac{C}{L}.
\]
In particular, $\mu_L(\R^k)=Z_{\mathrm G}+O(L^{-1})$. The conditional
law of the rescaled interior positions is $\mu_L/\mu_L(\R^k)$, and
$\|\mu_L/\mu_L(\R^k)-\Prob_{\mathrm G}\|_{\mathrm{TV}}=O(L^{-1})$.

Finally, by the definition of $K_L$ and
\eqref{eq:fixed-count-gaussian-selberg}, with $A_k=A_{\beta,k}$ as in
Theorem~\ref{thm:fixed-count},
\[
 \begin{aligned}
 \frac{E_{\beta,k}(L)}{E_\beta(L)}
 &=K_L Z_{\mathrm G}\bigl(1+O(L^{-1})\bigr)\\
 &=\left(\frac{1}{k!}\prod_{j=1}^k\frac{\Gamma(1+j\beta/2)}{\sqrt{2\pi}}\right)
   (\beta/2)^{p_k-k}(2L)^{p_k}e^{\beta kL/4}
   \bigl(1+O(L^{-1})\bigr)\\
 &=A_k(\beta L)^{p_k}e^{\beta kL/4}
   \bigl(1+O(L^{-1})\bigr),
 \end{aligned}
\]
proving the bulk part of Theorem~\ref{thm:fixed-count}.

\section{Nearest exterior particle at the gap boundary}\label{sec:boundary-particle}

\begin{proof}[Proof of Corollary~\ref{cor:boundary-particle}]
Let $I$ be the interval $(-a,\infty)$ at the soft edge, $(0,s]$ at the hard
edge, or $(0,L)$ in the bulk. For fixed $t,t_-,t_+\ge0$, let $I'$ be the
corresponding enlarged interval $(-(a+t/a^2),\infty)$, $(0,s+t]$, or
$(-4t_-/L,\,L+4t_+/L)$. Write
$\mathcal E_I^{(k)}$ and $\mathcal E_{I'}^{(k)}$ for the events that $I$ and
$I'$ contain $k$ particles, respectively. By Theorems~\ref{thm:tails}
and~\ref{thm:fixed-count}, $\Prob(\mathcal E_I^{(k)})>0$ for all sufficiently
large gaps, where in the bulk stationarity of $\operatorname{Sine}_\beta$
ensures that the count probabilities depend only on the interval length.
For fixed $k\ge1$, Theorem~\ref{thm:fixed-count} shows that enlarging $I$
to $I'$ changes the ratio of the $k$-particle probability to the
empty-interval probability by a factor $1+o(1)$. In
Theorem~\ref{thm:tails}, the subleading, logarithmic, and constant terms of
$\log\Prob(\mathcal E_I^{(0)})$ change by $o(1)$ under $I\mapsto I'$ and
the remainders vanish, so for each fixed $k\ge0$ the ratio
$\Prob(\mathcal E_{I'}^{(k)})/\Prob(\mathcal E_I^{(k)})$ converges to
$e^{-\beta t/8}$ at each edge and to $e^{-\beta(t_-+t_+)/8}$ in the bulk as
$a$, $s$, and $L$ tend to infinity, respectively. Because the limiting
point processes are locally finite and $\Prob(\mathcal E_{I'}^{(k)})\to0$ as
$t$, $t_-$, or $t_+$ tends to infinity at fixed gap size, the exterior
particles in Corollary~\ref{cor:boundary-particle} exist almost surely on
$\mathcal E_I^{(k)}$. These are $y_-$ at the soft edge, $y_+$ at the hard
edge, and both $y_-$ and $y_+$ in the bulk. On
$\mathcal E_I^{(k)}$, the event $\mathcal B$ that $I'\setminus I$ contains no
particles coincides almost surely with $\{Z_{\mathrm{ext}}\ge t\}$ at the soft
edge, $\{Z_{\mathrm{ext}}>t\}$ at the hard edge, and
$\{Z_-\ge t_-,\,Z_+\ge t_+\}$ in the bulk.

For $k=0$, $\mathcal E_I^{(0)}\cap\mathcal B=\mathcal E_{I'}^{(0)}$, so
$\Prob(\mathcal B\mid\mathcal E_I^{(0)})$ converges to $e^{-\beta t/8}$ at
each edge and to $e^{-\beta(t_-+t_+)/8}$ in the bulk. For $k\ge1$, let
$\mu_{\lim}$ denote the limiting $k$-particle
probability law of Theorem~\ref{thm:fixed-count} on $D$, where $D:=\R^k$ at
the soft edge and in the bulk and $D:=(0,\infty)^k$ at the hard edge, and fix
a continuous function $g$ with compact support in $D$. List the $k$ particles
in $I$ on $\mathcal E_I^{(k)}$ and in $I'$ on $\mathcal E_{I'}^{(k)}$ in
increasing order. Apply the same uniform random permutation to both lists,
independently of the point process. Write $\mathbf u$ and $\mathbf u'$ for the resulting positions
rescaled as in Theorem~\ref{thm:fixed-count} for $I$ and $I'$, respectively.
In the bulk, the midpoint and scale for $I'$ are $L/2+2(t_+-t_-)/L$ and
$\sqrt{L+4(t_-+t_+)/L}$. Let $\Phi$ map the coordinates for $I'$ to those for
$I$. This affine bijection of $D$ tends to the identity as the gap grows.

For sufficiently large gaps, every configuration with
$\Phi(\mathbf u')\in\operatorname{supp}(g)$ has all $k$ particles in $I$.
Since the same permutation orders them in both intervals, we have
$g(\mathbf u)\mathbf 1_{\mathcal E_I^{(k)}\cap\mathcal B}
=g(\Phi(\mathbf u'))\mathbf 1_{\mathcal E_{I'}^{(k)}}$ and hence
\[
 \E\bigl[g(\mathbf u)\mathbf 1_{\mathcal B}\mid\mathcal E_I^{(k)}\bigr]
 =\frac{\Prob(\mathcal E_{I'}^{(k)})}{\Prob(\mathcal E_I^{(k)})}\,
  \E\bigl[g(\Phi(\mathbf u'))\mid\mathcal E_{I'}^{(k)}\bigr].
\]
Since $\Phi$ and $\Phi^{-1}$ tend to the identity uniformly on compact
sets and $g$ is continuous with compact support in $D$,
$\sup_{\mathbf w\in D}|g(\Phi(\mathbf w))-g(\mathbf w)|\to0$. By
Theorem~\ref{thm:fixed-count} and stationarity of $\operatorname{Sine}_\beta$
in the bulk,
$\E[g(\mathbf u')\mid\mathcal E_{I'}^{(k)}]\to\int_D g\,\dd\mu_{\lim}$, so
\[
 \E\bigl[g(\mathbf u)\mathbf 1_{\mathcal B}\mid\mathcal E_I^{(k)}\bigr]
 \to\left(\int_D g\,\dd\mu_{\lim}\right)e^{-\beta t/8}
\]
at each edge, with $e^{-\beta(t_-+t_+)/8}$ in place of $e^{-\beta t/8}$ in
the bulk.

Let $\nu_{\mathrm{ext}}$ be the exponential law of rate $\beta/8$ on
$\Omega:=(0,\infty)$ at each edge and its two-fold product on
$\Omega:=(0,\infty)^2$ in the bulk. On $\mathcal E_I^{(k)}$, differences
of $\mathbf 1_{\mathcal B}$ at $0<t_1<t_2$ coincide almost surely with
$h(Z_{\mathrm{ext}})$ for the indicator $h$ of $[t_1,t_2)$ at the soft edge
and of $(t_1,t_2]$ at the hard edge, while in the bulk taking differences
also in the second coordinate at $0<\tilde t_1<\tilde t_2$ gives
$h(Z_-,Z_+)$ for the indicator $h$ of
$[t_1,t_2)\times[\tilde t_1,\tilde t_2)$. Thus the limit
\[
 \E\bigl[g(\mathbf u)f(Z_{\mathrm{ext}})\mid\mathcal E_I^{(k)}\bigr]
 \to\left(\int_D g\,\dd\mu_{\lim}\right)\left(\int_\Omega f\,\dd\nu_{\mathrm{ext}}\right)
\]
at each edge, with $f(Z_-,Z_+)$ in place of $f(Z_{\mathrm{ext}})$ in the
bulk and $g$ omitted when $k=0$, holds whenever $f$ is such an indicator.
Every continuous function $f$ with compact support in $\Omega$, extended by
zero outside $\Omega$, can be uniformly approximated on $[0,\infty)$ or
$[0,\infty)^2$ by finite linear combinations of these indicators; since $g$
is bounded, the same limit holds for every such $f$. By the Stone--Weierstrass theorem, finite sums of products
$(\mathbf w,z)\mapsto g(\mathbf w)f(z)$ are uniformly dense in the space
$C_0(D\times\Omega)$ of continuous functions vanishing at infinity on
$D\times\Omega$, and compactly supported continuous functions are likewise dense
in $C_0(\Omega)$. With functions in $C_0(D\times\Omega)$ and
$C_0(\Omega)$ extended by zero outside $D\times\Omega$ and $\Omega$,
respectively, convergence of expectations for all functions in these
spaces follows by uniform approximation. Since the limiting probability
law assigns mass $1$ to $D\times\Omega$ for $k\ge1$ and to $\Omega$ for
$k=0$, this proves weak convergence.
\end{proof}

\section*{AI disclosure}

Artificial intelligence tools were used to assist with calculations in the
proofs and language editing of the manuscript. The authors also had
extensive discussions with these tools in the course of this research.
The authors take full
responsibility for the content of the paper.

\newpage
\appendix

\numberwithin{equation}{section}
\section{Barnes double gamma and the Selberg constants}\label{sec:barnes-normalization}
\subsection{Barnes double gamma identities and Selberg integrals}

Recall that $\tau=2/\beta$. We use the recurrence and the one-period
formula of Ruijsenaars~\cite[(3.18), (3.20), and (3.27)]{RuijsenaarsBarnes}
with periods $(\tau,1)$. By symmetry in the periods, for $z>0$,
\begin{equation}\label{eq:barnes-shift}
 \frac{\Gamma_2(z+1\mid1,\tau)}{\Gamma_2(z\mid1,\tau)}
 =\frac{\sqrt{2\pi}\,\tau^{1/2-z/\tau}}{\Gamma(z/\tau)} .
\end{equation}

For fixed $v\in\R$, we use the expansion
in~\cite[(3.5) and (3.13)--(3.15)]{RuijsenaarsBarnes} with argument $y+v$,
periods $(1,\tau)$, and Ruijsenaars' parameters $N=M=2$. Substituting
$\log(y+v)=\log y+v/y-v^2/(2y^2)+O(y^{-3})$ and collecting terms as
$y\to\infty$, we obtain
\begin{equation}\label{eq:barnes-large}
 \begin{aligned}
 \log\Gamma_2(y+v\mid1,\tau)
 &=-\frac{\beta y^2}{4}\left(\log y-\frac32\right)
   +\left(\frac{\beta+2}{4}-\frac{\beta v}{2}\right)y(\log y-1)\\
 &\quad+\left(-\frac{\beta v^2}{4}+\frac{\beta+2}{4}v
             -\frac{\beta/2+2/\beta+3}{12}\right)\log y+O(y^{-1}).
 \end{aligned}
\end{equation}

We use Selberg's formula~\cite{SelbergIntegral} and its Laguerre
limit~\cite[(5.14.5)]{DLMF} for $n$ labeled particles; see
also~\cite[\S\S~7.2.3--7.2.4]{BGMultiCut}. For $\alpha>-1$,
\begin{equation}\label{eq:selberg-laguerre}
 \begin{aligned}
 Z_{n,\alpha}
 &=\int_{(0,\infty)^n}\prod_{i<j}|\lambda_i-\lambda_j|^\beta
                \prod_{i=1}^n \lambda_i^\alpha e^{-\beta\lambda_i/2}\,\dd\boldsymbol{\lambda}\\
 &=(\beta/2)^{-n(1+\alpha)-\beta n(n-1)/2}
   \prod_{j=0}^{n-1}\frac{\Gamma(1+\alpha+j\beta/2)\Gamma(1+(j+1)\beta/2)}
                         {\Gamma(1+\beta/2)},
 \end{aligned}
\end{equation}
and
\begin{equation}\label{eq:selberg-unit}
 \int_{[0,1]^n}\prod_{i<j}|x_i-x_j|^\beta\,\dd\mathbf x
 =\prod_{j=0}^{n-1}
   \frac{\Gamma(1+j\beta/2)^2\Gamma(1+(j+1)\beta/2)}
        {\Gamma(1+\beta/2)\Gamma(2+(n+j-1)\beta/2)} .
\end{equation}

For $\tau=1$, grouping the double zeta series by $j+m$ gives
\[
 \zeta_2(w,z\mid1,1)=\zeta(w-1,z)+(1-z)\zeta(w,z),
\]
where $\zeta(w,z)$ is the Hurwitz zeta function. Write
$\zeta(w):=\zeta(w,1)$ for the Riemann zeta function and let primes denote differentiation in the first
argument. For the Barnes $G$-function with $G(1)=1$, by the Gosper--Vardi
identity~\cite[(3)]{AdamchikBarnes} and $G(z+1)=\Gamma(z)G(z)$, for
$z>0$,
\[
 \zeta'(-1,z)=\zeta'(-1)+(z-1)\log\Gamma(z)-\log G(z).
\]
Differentiating the double zeta identity at $w=0$ and using
$\zeta'(0,z)=\log\Gamma(z)-\tfrac12\log(2\pi)$~\cite[(25.11.18)]{DLMF}
yields
\begin{equation}\label{eq:gamma2-unit}
 \Gamma_2(z\mid1,1)
 =\frac{e^{\zeta'(-1)}(2\pi)^{(z-1)/2}}{G(z)}.
\end{equation}

\subsection{Comparison of the large-gap constants}\label{sec:constant-comparison}

At the soft edge, the Stirling modular form $\rho_2(1,\tau)$ in
Forrester's formula~\cite[(2-17)--(2-20)]{ForresterBulk} satisfies
$\Gamma_2(\tau\mid1,\tau)=\sqrt{2\pi}/\rho_2(1,\tau)$ in our zeta
normalization. With this conversion, Forrester's expression for the
constant predicted by Borot, Eynard, Majumdar, and Nadal~\cite[\S~5.6.2]{BEMN}
agrees with \eqref{eq:constant-soft}.

At the hard edge, the rescaled eigenvalues $4N\lambda_i$ in \eqref{eq:hard}
match the Bessel-kernel normalization at $\beta=2$ and correspond to $4$
times the eigenvalues of the stochastic Bessel operator of Ram\'irez and
Rider~\cite[Theorem~1]{RR} with parameter $2(\alpha+1)/\beta-1$.
Substituting $\lambda=s/4$ and $\gamma=\alpha$ into~\cite[Theorem~1]{RRZ}
yields \eqref{eq:prior-hard}. Setting $\beta a/2=\alpha$ in Forrester's
formulas~\cite[(4.16) and (4.20)]{ForresterHard} recovers
\eqref{eq:constant-hard}, since the normalization of $\Gamma_2$ cancels
in the ratio.

In the bulk, an interval of length $L$ at intensity $1/(2\pi)$ has length
$L/(2\pi)$ at unit intensity.
Forrester~\cite[Conjecture~13]{ForresterBulk} writes this interval as
$(0,s/\pi)$ at unit intensity, or equivalently $(0,s)$ at density $1/\pi$.
Thus $s=L/2$, and the power of $s$ contributes
$2^{-(\beta/2+2/\beta-3)/4}$ in the conversion to \eqref{eq:constant-bulk}.

At $\beta=2$ we have $\tau=1$, so substitution of \eqref{eq:gamma2-unit}
with $G(1)=1$ into \eqref{eq:constant-soft}--\eqref{eq:constant-bulk} gives
\[
 C_2=2^{1/24}e^{\zeta'(-1)},\qquad
 C_{2,\alpha}=\frac{G(1+\alpha)}{(2\pi)^{\alpha/2}},\qquad
 \mathcal C_2=2^{7/12}e^{3\zeta'(-1)}.
\]
Here $C_2$ and $C_{2,\alpha}$ agree with the classical
Airy-kernel~\cite{BBD,DIKAiry} and
Bessel-kernel~\cite{DKV,EhrhardtBessel,TracyWidomBessel} constants,
respectively.
For the sine kernel of density $1/\pi$,
Krasovsky~\cite[Theorem~1]{KrasovskySine} and
Ehrhardt~\cite[Theorem~5.8]{EhrhardtSine} use an interval of length $2t$.
In our normalization $2t=L/2$, so $t=L/4$ and
$2^{1/12}e^{3\zeta'(-1)}t^{-1/4}=\mathcal C_2 L^{-1/4}$.

\end{document}